\documentclass[12pt,a4paper,leqno] 
 {article}
\usepackage{graphicx,float}
\usepackage{amsmath,amssymb}
\usepackage{amsthm}
\usepackage{enumitem}
\usepackage{geometry}
\usepackage{hyperref}
\usepackage{extarrows}
\usepackage{wasysym}
\usepackage{slashed}
\usepackage{mathtools}
\usepackage{color}
\usepackage{placeins}
\numberwithin{equation}{section}
\newtheorem{theorem}{Theorem}[section]

\newtheorem{lemma}[theorem]{Lemma}
\newtheorem{prop}[theorem]{Proposition}
\newtheorem{remark}[theorem]{Remark}
\newtheorem{corollary}[theorem]{Corollary}

\newcommand{\PP}{\mathbb{P}}
\newcommand{\dist}{\mathrm{dist}}

\newcommand{\Gcap}{\mathrm{Gcap}}

\newcommand{\diam}{\operatorname{diam}}
\newcommand{\supp}{\operatorname{supp}}
\newcommand{\Prob}{\mathcal P}

\newcommand{\longleftrightarrows}{%
  \mathrel{\vcenter{\offinterlineskip
    \hbox{$\longleftarrow$}
    \kern-1.5pt
    \hbox{$\longrightarrow$}
  }}}

\definecolor{revorange}{RGB}{230,110,0}

\newcommand{\DEL}[2]{{\color{revorange}\footnotesize\textsf{[deleted\if\relax\detokenize{#1}\relax\else: #1\fi]}}}
\definecolor{revblue}{RGB}{0,85,210}

\newcommand{\DELb}[2]{{\color{revblue}\footnotesize\textsf{[deleted\if\relax\detokenize{#1}\relax\else: #1\fi]}}}
\title{Capacity for critical level-set percolation of the metric-graph Gaussian
free field}
\author{Zhenhao Cai\thanks{Faculty of Mathematics and Computer Science, Weizmann Institute of Science. \href{mailto:zhenhao.cai@weizmann.ac.il}{zhenhao.cai@weizmann.ac.il}} \and Huankun Guo\thanks{School of Mathematical Sciences, Peking University. \href{mailto:mikaguo@stu.pku.edu.cn}{mikaguo@stu.pku.edu.cn}} \and Xinyi Li\thanks{Beijing International Center for Mathematical Research, Peking University. \href{mailto:xinyili@bicmr.pku.edu.cn}{xinyili@bicmr.pku.edu.cn}} \and Yinfei Zeng\thanks{School of Mathematical Sciences, Peking University. \href{mailto:zyf123456@stu.pku.edu.cn}{zyf123456@stu.pku.edu.cn}}}
\begin{document}
\maketitle
\begin{abstract}
In this paper, we introduce a notion of capacity for compact sets associated with the critical level-set (i.e., the  positive sign clusters) of the Gaussian free field (GFF) on the metric graph $\widetilde{\mathbb Z}^d$ ($d\ge 3$), inspired by the recent work \cite{Asselah2025capacity} which develops a similar notion  for high-dimensional critical Bernoulli percolation. This GFF capacity measures the asymptotic probability that a set is connected to a distant point through critical clusters. 

We derive an explicit formula for the GFF capacity. We also give three more equivalent definitions, show that this capacity gives the exact normalized incipient infinite cluster (IIC) hitting probability, and relate it to the Bessel--Riesz capacity, up to constants for all $d\geq 3,\,d\neq 6$.

In the appendix, we also prove the existence of the corresponding capacity for critical FK-Ising on $\mathbb Z^d$, $d\ge 3$, planar FK with $q\in [1,4]$ and high-dimensional Bernoulli and spread-out percolation, and give an alternative comparison with the Bessel-–Riesz capacity up to a logarithmic factor in the Bernoulli and spread-out cases.

\end{abstract}
\medskip


\section{Introduction}
In the study of random geometric models, capacity is a classical potential-theoretic quantity that measures how ``visible'' a set is from far away in the model under consideration. Beyond random walks, capacity-type objects have recently proved useful in describing hitting probabilities and large-scale connectivity of critical random clusters. For the critical branching random walk, Zhu \cite{zhu2016critical} introduced the notion of branching capacity and showed that it governs the asymptotic probability that a distant critical branching random walk visits a fixed finite set. This provides a tree-indexed prototype for a potential theory of critical clusters. A closely related development was made by Asselah, Schapira and Sousi \cite{Asselah2025capacity,Asselah2025derivative} and by Schapira \cite{schapira2026highdimensionalcriticalpercolationcritical} in high-dimensional critical Bernoulli and spread-out percolation. Motivated by the analogy between high dimensional percolation clusters and branching random walks, they introduced the notion of p-capacity of a finite set and proved that it describes the asymptotic probability that the critical cluster of a distant point intersects the set. Their work also relates this capacity to the incipient infinite cluster and to Bessel--Riesz type capacities, thereby showing that capacity is a natural object for studying mean-field critical percolation.

The motivation of this paper is to develop an analogous notion of capacity for a model that has received a great amount of attention recently: the level-set percolation of the Gaussian free field (GFF) on the metric graph $\widetilde{\mathbb Z}^d$, for  $d\ge 3$ (which includes the  {\it non-mean-field} cases $d=3,4,5$), and to study its basic properties. This model  differs from Bernoulli percolation in that the connectivity structure is strongly correlated through the Gaussian free field. Nevertheless, the critical level set has rich integrability properties, and a handful of tools are available (see, e.g. \cite{CaiDing2024incipient,cai2024high,DingCai2026quasi,drewitz2023arm,drewitz2022cluster,drewitz2023critical}).
%Our goal is to define for the model at criticality, a GFF capacity for compact target sets and to show that it plays the same role as branching capacity and p-capacity in the models above and thanks to integrability results one can prove much more
%Informally, this quantity measures the asymptotic strength with which a compact set is connected to a distant point through the non-negative level set. 
In particular, in this paper, we define for the model at critical level a GFF capacity for compact sets and prove that it governs natural connectivity events, including connections between distant sets and hitting probabilities for the incipient infinite cluster.
We also establish relations of this capacity to the Bessel--Riesz capacity in classical potential theory. 

\medskip

We briefly introduce the setting. Unless otherwise specified, we always assume $d\geq 3$. The metric graph
$\widetilde{\mathbb Z}^d$ is obtained from $\mathbb Z^d$ by replacing every nearest-neighbor edge by a compact interval (the precise construction is given in Section \ref{subsec:Notation}). We denote the
GFF on this metric graph by $\{\varphi_v\}_{v\in\widetilde{\mathbb Z}^d}$ with the law $\mathbb{P}$. For two subsets $A_1,A_2\subset \widetilde{\mathbb Z}^d$, we write $A_1 \overset{\ge h}{\longleftrightarrow} A_2$ if they are connected through the level set $E^{\ge h}:=\{v\in\widetilde{\mathbb Z}^d:\varphi_v\ge h\}$. Lupu~\cite{lupu2016loop} proved that the critical level $h_{\star}=0$. At this level, the two-point function $\mathbb P\bigl(x \overset{\ge 0}{\longleftrightarrow} 0\bigr)$ satisfies an explicit formula (see \eqref{eq:killed-two-point}), which is of order $\|x\|^{2-d}$, where $\|\cdot\|$ denotes the Euclidean norm on $\mathbb R^d$. 

Our first main result is the existence of the following GFF capacity, which we refer to as the {\it G-capacity}. 
\begin{theorem}\label{thm:g-cap}
Let $A$ be a compact set of $\widetilde{\mathbb{Z}}^d$ and $z\in\widetilde{\mathbb Z}^d$. The following limit exists: 
\begin{equation}\label{eq:g-cap}
{\rm Gcap}(A) := \lim_{\|z\| \to \infty} \frac{\mathbb{P}(z \overset{\ge 0}{\longleftrightarrow} A)}{\mathbb{P}(z \overset{\ge 0}{\longleftrightarrow} 0)}.
\end{equation}
Moreover, there is an explicit formula for  G-capacity:
\begin{equation}\label{eq:gcap form}
    \mathrm{Gcap}(A)=\sqrt{2\pi {G}(0,0)}\cdot \mathbb E\left[\sum_{x\in \partial_{\mathrm{ext}} \mathcal{C}_{A}^{-} }e_{\mathcal{C}_{A}^{-}}(x)\,{\varphi}_x\right].
    \end{equation}
Here ${G}(0,0)$ stands for Green's function at the origin, $\partial_{\mathrm{ext}}D$ and $e_D(\cdot)$ for the external boundary and equilibrium measure, respectively, of a compact set $D\subset\widetilde{\mathbb{Z}}^d$, and $\mathcal{C}_{A}^{-}$ for the negative hull of $A$; see Section \ref{sec:Pre}, \eqref{eq:Green}, \eqref{eq:equil} and \eqref{eq:expcluster} for definitions.
\end{theorem}

\begin{figure}[H]
    \centering
    \includegraphics[width=.48\linewidth]{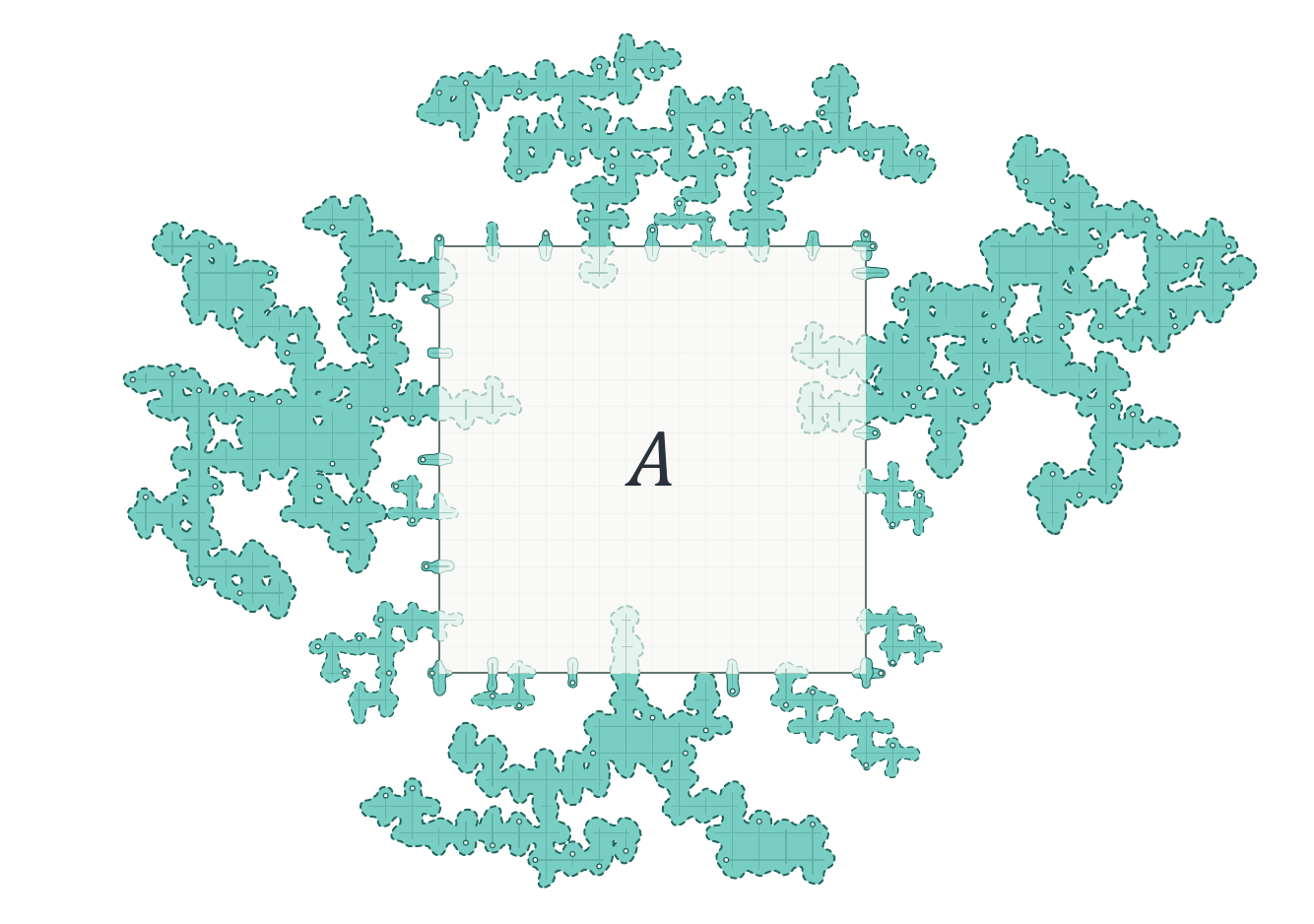}
    \caption{A schematic exploration from the shaded box \(A=\mathbf B(R)\). The nonpositive clusters meeting \(A\) may stop within a single cable or branch across several lattice vertices. Their teal portions outside the box, together with \(A\), form the negative hull \(\mathcal C_A^-\). }
    \label{fig:gff-negative-hull}
\end{figure}

In \eqref{eq:gcap form}, only points of \(A\) on the external boundary
can contribute, since the field vanishes on the remaining boundary.
Figure~\ref{fig:gff-negative-hull} illustrates this in a box.

As a direct corollary of \eqref{eq:gcap form}, the G-capacity of a compact set is bounded above by its usual capacity (i.e., Brownian capacity on the metric graph; see  \eqref{eq:cap} for definition) up to a dimension-dependent constant; see Remark \ref{rem:naiveupperbound} for the derivation.

We refer to \eqref{eq:g-cap} as the ``set-to-point'' type definition (for G-capacity). By definition, G-capacity satisfies monotonicity
\begin{equation}
    {\rm Gcap}(A)\leq {\rm Gcap}(A'),\mbox{ if }A\subset A',
\end{equation}
and a strong subadditivity
\begin{equation}\label{eq:Gcap subadd}
      {\rm Gcap}(A\cup B)\leq {\rm Gcap}(A)+{\rm Gcap}(B)- {\rm Gcap}(A\cap B).
\end{equation}
Indeed, \eqref{eq:Gcap subadd} follows directly from inclusion–exclusion, since the connection to $A\cap B$ implies the connection to both $A$ and $B$.

For two compact sets separated by a large lattice translation $z$, their connection probability is asymptotically the product of their G-capacities times the two-point function, which is of order $\|z\|^{2-d}$. % the probability that two distant sets are connected is also controlled by their G-capacities:

\begin{prop}\label{twosets}
Let $A, B$ be two compact sets of $\widetilde{\mathbb{Z}}^d$ and $z\in\mathbb Z^d$ be a lattice point. Then, 
\begin{equation}
\lim_{\|z\| \to \infty}\frac {\mathbb{P}(A \overset{\ge 0}{\longleftrightarrow} z+B)}{\mathbb{P}(0 \overset{\ge 0}{\longleftrightarrow} z)}={\rm Gcap}(A){\rm Gcap}(B).  
\end{equation}
\end{prop}

For a percolation model on a graph, an {\it incipient infinite cluster} is a probability
measure obtained as a weak (local) limit of the critical cluster containing a marked point ``conditioned to be large'', or sometimes as a supercritical limit of the cluster conditioned to be infinite. For metric-graph GFF on $\widetilde{\mathbb{Z}}^d$, $d\ne 6$, Cai and Ding~\cite{CaiDing2024incipient}  gave four equivalent IIC constructions. The exclusion of $d=6$ in that work was related to the absence (at that time) of sharp one-arm estimates in the critical dimension; see the discussion at the end of this section. 

Benefiting from these constructions, we are able to give three further equivalent definitions of the G-capacity, when $d\ne6$. We colloquially refer to them as the ``set-to-boundary'', ``supercritical'' and ``capacity-tail'' types of definition, respectively. Below we write
    $\mathrm{cap}(\cdot)$ for the usual capacity, and $\mathcal C_A^+$ (resp. $\mathcal C_0^+$) for the union of positive clusters meeting $A$ (resp. the origin $0$); see \eqref{eq:expcluster} for the definition.

\begin{theorem}\label{thm:g-cap-2}
Let $A$ be a compact set of $\widetilde{\mathbb{Z}}^d$, $d\neq 6$. Then, %following three limits exist, and are all equivalent to ${\rm Gcap}(A)$. 
\begin{equation}\label{eq:g-cap-2}
\begin{aligned}
\mathrm{Gcap}(A)
=\lim_{N\to\infty}
\frac{\mathbb P(A\xleftrightarrow{\ge0}\partial\mathbf B(N))}
     {\mathbb P(0\xleftrightarrow{\ge0}\partial\mathbf B(N))}=\lim_{h\uparrow0}
\frac{\mathbb P(A\xleftrightarrow{\ge h}\infty)}
     {\mathbb P(0\xleftrightarrow{\ge h}\infty)}
=\lim_{T\to\infty}
\frac{\mathbb P(\mathrm{cap}(\mathcal C_A^+)\ge T)}
     {\mathbb P(\mathrm{cap}(\mathcal C_0^+)\ge T)}.
\end{aligned}
\end{equation}
%where $\mathcal{C}_A^+:=\{v\in\widetilde{\mathbb{Z}}^d:v\overset{\geq0}{\longleftrightarrow}A\}$ and $\mathcal{C}_0^+:=\mathcal{C}_{\{0\}}^+$.
\end{theorem}

% including conditioning on connecting to a distant point, conditioning on reaching a large boundary, approaching criticality from the supercritical regime, and conditioning on large capacity. we refer to them as point-to-point, point-to-boundary, supercritical and capacity types of IIC. 
Notably, our results also apply to the non-mean-field regime: dimensions $3\le d\le 5$, where the model exhibits genuinely non-tree-like behavior.

\medskip

Our second result illustrates that G-capacity also controls the IIC hitting probability and satisfies a derivative formula, which were both conjectured by Asselah, Schapira and Sousi in \cite{Asselah2025capacity} for the mean-field regime of Bernoulli and spread-out percolation (a derivative formula has been proved by the same authors in \cite{Asselah2025derivative} for Newtonian, general Bessel--Riesz and branching capacities). When $d\neq 6$, we write $\mathcal{C}_\infty$ (resp. $\mathcal{C}_\infty(z)$) for the IIC rooted at the origin (resp. $z$), and $\mathbb{P}_{d,\,{\rm IIC}}$ (resp. $\mathbb{P}_{d,\,{\rm IIC}}^z$) for its law.
\begin{theorem}\label{thm:IIChitting}
For a compact set $A \subset \widetilde{\mathbb{Z}}^d$ and $z\in\widetilde{\mathbb Z}^d$, $d\neq 6$,
\begin{equation}\label{eq:IIChitting}
\lim_{\|z\| \to \infty} \frac{\mathbb{P}_{d,\,{\rm IIC}}^z(\mathcal{C}_\infty(z) \cap A \neq \varnothing)}{\mathbb{P}_{d,\,{\rm IIC}}^z(0 \in \mathcal{C}_\infty(z))} = \mathrm{Gcap}(A).  
\end{equation}
For compact subsets $A,B \subset \widetilde{\mathbb{Z}}^d$ and a lattice point $z\in \mathbb Z^d$, $d\neq 6$,
\begin{equation}\label{eq:Gcap derivative}
\lim_{\|z\| \to \infty} \frac{\mathrm{Gcap}(A)+\mathrm{Gcap}(B)-\mathrm{Gcap}(A\cup (z+B))}{\mathbb{P}^z_{d,\,{\rm IIC}}(0 \in \mathcal{C}_\infty(z))} = \mathrm{Gcap}(A)\mathrm{Gcap}(B).    
\end{equation}
\end{theorem}
By translation invariance and \cite[Corollary~1.5(3)]{CaiDing2024incipient},
there is a dimension-dependent constant \(C\) such that, for \(d\ne6\)
and \(z\in\mathbb Z^d\) with \(\|z\|\ge1\),
\begin{equation}\label{eq:IICtwopoint}
 \frac{1}{C}\cdot\|z\|^{-\alpha_d}\le {\mathbb{P}^z_{d,\,{\rm IIC}}(0 \in \mathcal{C}_\infty(z))}  \le C\cdot\|z\|^{-\alpha_d}, 
\end{equation}
with the exponent
\begin{equation}\label{eq:alpha_d}
    \alpha_d
    :=
    \left(\frac d2-1\right)\mathbf 1_{\{d\le 6\}}
    +
    (d-4)\mathbf 1_{\{d>6\}}.
\end{equation}
As a corollary of \eqref{eq:IIChitting}, for $d\neq 6$ and any compact set $A \subset \widetilde{\mathbb{Z}}^d$,
\begin{equation}
\begin{split}
    \frac{1}{C} \cdot \mathrm{Gcap}(A) &\;\le \liminf_{\|z\| \to \infty} \|z\|^{\alpha_d} \cdot \mathbb{P}^z_{\rm{d,IIC}}(\mathcal{C}_\infty(z) \cap A \neq \varnothing) \\
    &\;\le \limsup_{\|z\| \to \infty} \|z\|^{\alpha_d} \cdot \mathbb{P}^z_{\rm{d,IIC}}(\mathcal{C}_\infty(z) \cap A \neq \varnothing) \le C \cdot \mathrm{Gcap}(A).
\end{split}
\end{equation}
    
%Before stating our second main result, we recall the definition of the Incipient Infinite Cluster (abbreviated as IIC) 
%By combining our argument with the tools developed in the work of Cai and Ding \cite{CaiDing2024incipient} which establishes the incipient infinite cluster for all $d\geq 3$ but $d=6$, 

%We further show that  a similar result was also demonstrated by in the mean-field regime of Bernoulli and spread-out percolation. This is also the motivation for introducing three additional types of G-capacity, which make the connection with IIC more explicit.

%With the techniques currently available, we are only able to prove the up-to-constant version given in Theorem \ref{thm.IIC}. Nevertheless, motivated by the classical theory of random walk capacity and Zhu's work \cite{zhu2016critical} for branching random walk, we conjecture that the following stronger statement should hold:

%\medskip

Our last result establishes quantitative estimates for the G-capacity. Similar capacity notions in critical branching random walk and high-dimensional critical percolation govern distant hitting or connection probabilities, and suggest a close connection with the $(d-4)$-Bessel–Riesz capacity; see \cite{Asselah2025capacity},\cite{schapira2026highdimensionalcriticalpercolationcritical},\cite{zhu2016critical}. Since $\alpha_d$ plays the corresponding role in the IIC two-point function in our setting, it is natural to compare the G-capacity and the $\alpha_d$-Bessel–Riesz capacity, defined for a nonempty compact set $A\subset\widetilde{\mathbb Z}^d$ by
\begin{equation}\label{eq:cap alpha d}
    \mathrm{Cap}_{\alpha_d}(A):=\left(\inf_{\mu}\int_A\int_A(1+\|x-y\|)^{-\alpha_d}\,\mu(dx)\mu(dy)\right)^{-1}.
\end{equation}
where the infimum is taken over all probability measures $\mu$ supported on $A$.

 In fact, results of Ding and Cai~\cite[Corollary~2.19 and
(1.6)--(1.8), (5.6)]{DingCai2026quasi} imply that 
$\mathrm{Gcap}( \mathbf B(M))$ grows polynomially up to the known logarithmic correction for $d=6$, where $ \mathbf B(M)$ is the metric-graph box corresponding to the lattice box of radius $M$. %and $\partial\mathbf B(N)$ be its boundary.
%with exponent
%\begin{equation}\label{eq:alpha_d}
%    \alpha_d
%    :=
%    \left(\frac d2-1\right)\mathbf 1_{\{d\le 6\}}
%    +
%    (d-4)\mathbf 1_{\{d>6\}},
%\end{equation}
%up to the known logarithmic correction in dimension six. 
More precisely, for any $d \ge 3$, there exist dimension-dependent constants $c, C > 0$ such that
\begin{equation}\label{eq:box Gcap}
c M^{\alpha_d-3\varsigma_d(M)} \le {\rm Gcap}(\mathbf{B}(M)) \le C M^{\alpha_d+\varsigma_d(M)},
\end{equation}
Here $\alpha_d$ is given by \eqref{eq:alpha_d}, and
$\varsigma_d(M)=\log\log M/\sqrt{\log M}$ for $d=6$ and $M\ge e^2$.
We set $\varsigma_d(M)=0$ otherwise. 
For general sets, the next theorem relates G-capacity to $\alpha_d$-capacity, with up-to-constant upper and lower bounds. %For any compact subset $A \subset \widetilde{\mathbb{Z}}^d$, recall that $\partial_{\mathrm{ext}}A$ denotes its external boundary, as defined in Section~\ref{subsec:Notation}. Since $\widetilde{\mathbb Z}^d$ is locally one-dimensional, $\partial_{\mathrm{ext}}A$ is a finite set as long as $A$ is compact. We choose this notation to avoid the hassle of dealing with infinite sets.
\begin{theorem}\label{thm:cap_chain}
Let $d \neq 6$. There exists a dimension-dependent constant $C>0$ such that for any nonempty compact subset $A \subset \widetilde{\mathbb{Z}}^d$, 
\begin{equation}\label{eq:cap_chain}
 C^{-1}\mathrm{Cap}_{\alpha_d}(A) \le \mathrm{Gcap}(A) \le C\mathrm{Cap}_{\alpha_d}(A).
\end{equation}
\end{theorem}
\iffalse
We will also establish the weaker upper bound
\begin{equation}\label{eq:Gcap log upper}
    \mathrm{Gcap}(A)
 \le C\mathrm{Cap}_{\alpha_d}(A)(1+\log |\partial_{\mathrm{ext}}A|).
\end{equation}
Although \eqref{eq:Gcap log upper} is weaker than \eqref{eq:cap_chain} for the metric-graph GFF, its proof is more robust (which is based on a discrete Frostman-type covering argument) and can be adapted to high-dimensional Bernoulli percolation; see Remark \ref{rem:capbound} 1) for further discussion. We also refer readers to Remark \ref{rem:naiveupperbound} for a naive upper bound of G-capacity by the usual capacity.
\fi
\medskip
We now briefly comment on the proof strategy. 

The main step in the proofs of Theorem~\ref{thm:g-cap} and Proposition~\ref{twosets} is the connection-probability formula with positive boundary condition (see \eqref{eq:positive conn}). We first explore the negative hulls of $A$ and the distant set $z+B$, and show that the contribution from configurations where either hull reaches far away is negligible. The positive-boundary formula then yields the asymptotic connection probability between $A$ and $z+B$; taking one set to be a singleton gives the explicit expression \eqref{eq:gcap form} for the G-capacity.

For the equivalence of various ``connection''-type definitions for G-capacity in Theorem \ref{thm:g-cap-2}, we employ an argument based on an inclusion–exclusion reduction together with a localization of finite-point connectivity events, and apply IIC results for critical metric-graph GFF, proved in \cite{CaiDing2024incipient} for $d\neq 6$. For high-dimensional Bernoulli and spread-out percolation, the required localization follows from the BK inequality and critical non-percolation: a connection between fixed points that leaves a large box forces an additional disjoint long arm. Together with the two-point asymptotics, this yields the same argument for the $p$-capacity; see Corollary~\ref{cor:bernoulli-p-capacity}.

Let us remark that this argument is quite robust and easily generalizes to other cases, including critical FK-Ising for $d\geq 3$, planar FK model for $q\in[1,4]$ and high-dimensional Bernoulli and spread-out percolation, whose proof we will sketch in the Appendix. For the capacity-tail definition, we use the observation from \cite{drewitz2022cluster} involving Sznitman's isomorphism theorem, and a Tauberian theorem to conclude.

The proof of Theorem \ref{thm:IIChitting} adapts the annular decomposition from \cite{CaiDing2024incipient} that proves the IIC convergence. As a technical ingredient, we prove a version of three-point upper bounds in Proposition \ref{prop:three-point} tailored for our paper.

The lower bound in Theorem~\ref{thm:cap_chain} follows from the
second-moment method, where the second moment is controlled by the three-point upper bound stated in Proposition~\ref{prop:three-point}. For the upper
bound, we construct, by induction along the dyadic tree of cubes containing $A$,
a probability measure on $A$ whose $\alpha_d$-energy is at most constant times
$\mathrm{Gcap}(A)^{-1}$. The induction closes thanks to an \emph{overlap
estimate}: two targets $A,B$ in a box of radius $r$ satisfy
$\mathrm{Gcap}(A)+\mathrm{Gcap}(B)-\mathrm{Gcap}(A\cup B)\gtrsim
r^{-\alpha_d}\mathrm{Gcap}(A)\mathrm{Gcap}(B)$, i.e.\ G-capacity is
quantitatively strictly subadditive at every scale. In dimensions $3\leq d\leq5$,
the overlap estimate is obtained by exploring the cluster of a distant point from
outside and attaching it to both targets (Lemma~\ref{lem:lowdim-three-target}).
In dimensions $d\geq7$ this approach fails; instead, we explore the full negative
hulls of the two targets and work with the boundary excursions between them
provided by the positive-boundary coupling. Without the overlap estimate, a discrete Frostman-type covering argument still gives the
upper bound up to a factor $1+\log|A|$. That argument only uses monotonicity,
subadditivity, translation invariance and the order of the capacity of boxes, so
it applies to high-dimensional Bernoulli and spread-out percolation, where it
yields a slightly weaker version of Theorem~\ref{thm:cap_chain}; see
Remark~\ref{rem:bernoulli-cap-bounds}.

Finally, let us give some remarks on the critical case $d=6$. The recent work of Yifan Gao \cite[Theorem 1.1]{gao2026criticalonearmprobabilitiesmetricgraph} establishes the one-arm probability up-to-constant estimate
\begin{equation}\label{eq:6 dim one arm}
    \mathbb P(0 \overset{\ge 0}{\longleftrightarrow} \partial \mathbf B(N))
    \asymp N^{-2}(\log N)^{1/2},
    \qquad N\geq 2.
\end{equation}
His work \cite[Lemma 6.1]{gao2026criticalonearmprobabilitiesmetricgraph} also implies the three-point function upper bound
\begin{equation}\label{eq:6 dim three point}
    \mathbb P(0\overset{\ge 0}{\longleftrightarrow}x
                \overset{\ge 0}{\longleftrightarrow}y)
    \lesssim
    \|y\|^{-4}\|x\|^{-2}/\sqrt{\log\|x\|},
    \qquad \|y\|\geq C\|x\|,\quad \|x\|\geq2.
\end{equation}
These estimates are the main inputs in the proposed
6D IIC construction, and we predict that the existence and equivalence of the four IIC constructions and the proofs for Theorem \ref{thm:g-cap-2} and Theorem \ref{thm:IIChitting} can all extend to $d=6$.

For the capacity comparison, we define the following Bessel--Riesz capacity with a polylogarithmic correction in the kernel:
\begin{equation}\label{eq:cap alpha 6}
    \mathrm{Cap}_{2,\log}(A):=\left(\inf_{\mu}\int_A\int_A(1+\|x-y\|)^{-2}/\sqrt{\log(e+\|x-y\|)}\,\mu(dx)\mu(dy)\right)^{-1}.
\end{equation}
The three-point upper bound \eqref{eq:6 dim three point} allows the second-moment
argument of Section \ref{sec:6.1} to derive $\operatorname{Gcap}(A)\gtrsim \operatorname{Cap}_{2,\log}(A)$ for every nonempty compact $A\subset\widetilde{\mathbb Z}^{6}$. To obtain the matching upper bound, it suffices to prove an analog of the overlap estimates in
Lemma \ref{lem:lowdim-three-target} and Proposition \ref{prop:highdim-overlap},
\begin{equation}
    \operatorname{Gcap}(A_1)+\operatorname{Gcap}(A_2)
      -\operatorname{Gcap}(A_1\cup A_2)\geq
      c\,R^{-2}/\sqrt{\log R}\,
      \operatorname{Gcap}(A_1)\operatorname{Gcap}(A_2),
\end{equation}    
uniformly over $R\geq10$ and disjoint nonempty finite
$A_1,A_2\subset \mathbf B(R)$. The dyadic induction of Section \ref{sec:all-dimensional-upper} would then give $\operatorname{Gcap}(A)\lesssim \operatorname{Cap}_{2,\log}(A).$ Without this overlap estimate, the covering argument of Remark \ref{rem:bernoulli-cap-bounds} still gives $\operatorname{Gcap}(A)\lesssim (1+\log|A|)\operatorname{Cap}_{2,\log}(A)$ for nonempty finite $A$, provided that the corresponding
box-capacity bound $\operatorname{Gcap}(\mathbf B(R))\lesssim R^{2}\sqrt{\log R}$ is available.

\paragraph{Organisation.} 

In Section~\ref{sec:Pre} we fix the notation and recall the known results used throughout the paper.
In Section~\ref{sec:3} we prove Theorem~\ref{thm:g-cap}, Proposition~\ref{twosets} and Theorem~\ref{thm:g-cap-2}.
In Section~\ref{sec:4} we prove the three-point estimate and the overlap estimates, which are used in Sections~\ref{sec:CDA} and~\ref{sec:6}, where Theorems~\ref{thm:IIChitting} and~\ref{thm:cap_chain} are proved, respectively. In the Appendix, we prove the existence of the analogous capacities for the FK-Ising model on $\mathbb Z^d$, $d\ge3$, for planar FK models with $q\in[1,4]$ and for high-dimensional Bernoulli percolation, and we comment on a weaker version of Theorem~\ref{thm:cap_chain} for the latter.

\paragraph{Acknowledgements.} X.L.~thanks Ruixuan Li, Yucheng Liu and Pierre-Fran\c{c}ois Rodriguez for inspiring discussions. H.G.~is supported by  NSFC (No.~1013126B). X.L.~and Y.Z.~are supported by Beijing Natural Science Foundation (JQ26001), the National Key R\&D Program of China (No. 2021YFA1002700) and NSFC (No.~12631006). 

\paragraph{AI Statement.} Most of this work was done without AI assistance. We wrote the manuscript ourselves, and our use of large language models was mainly to identify relevant literature and polish the draft. In the proof of the upper bound in Theorem \ref{thm:cap_chain}, we adopted two mathematical suggestions from a large language model: the use of dyadic tree induction and the equivalence between $\alpha_d$-energy and tree energy. We also used AI assistance to help organize the proof details for the FK-Ising model in the Appendix. We take full responsibility for the correctness of the proofs and the entire content of the paper.

\section{Preliminaries}\label{sec:Pre}
\subsection{Notation}\label{subsec:Notation}
Throughout the paper we assume the dimension \(d\ge 3\). Let \(\|\cdot\|\) and $\|\cdot\|_{\infty}$ respectively denote the Euclidean norm and the $L^\infty$ norm on \(\mathbb R^d\). We write $\mathbb L^d:=\bigl\{\{x,y\}:x,y\in\mathbb Z^d,\ \|x-y\|=1\bigr\}$ for the set of non-oriented nearest-neighbor edges of \(\mathbb Z^d\). For each edge \(e=\{x,y\}\in\mathbb L^d\), let \(I_e\) be a compact interval of length $d$ whose two endpoints are identified with \(x\) and \(y\). Then the metric graph associated with \(\mathbb Z^d\) is defined by $\widetilde{\mathbb Z}^d:=\mathbb Z^d \cup \bigcup_{e\in\mathbb L^d} I_e.$

We shall also use the natural Euclidean realization of \(\widetilde{\mathbb Z}^d\). Define $\mathbb S^d:=\bigcup_{\{x,y\}\in\mathbb L^d}\{tx+(1-t)y:0\le t\le 1\}\subset \mathbb R^d,$ the nearest-neighbor skeleton of $\mathbb Z^d$. There is a natural homeomorphism $\iota:\widetilde{\mathbb Z}^d\longrightarrow \mathbb S^d$, which is the identity on \(\mathbb Z^d\) and maps the interval \(I_e\) linearly to the Euclidean line segment \(\{tx+(1-t)y:0\le t\le 1\}\) for each \(e=\{x,y\}\in\mathbb L^d\). We henceforth identify \(\widetilde{\mathbb Z}^d\) with \(\mathbb S^d\) through \(\iota\) (this identification is only a geometric realization but not an isometry), and usually suppress \(\iota\) from the notation. Unless explicitly stated, the geometric norms for points and sets in $\widetilde{\mathbb Z}^d$ are understood with respect to their realizations in \(\mathbb R^d\).

We write $m(\cdot)$ for the reference measure on $\widetilde{\mathbb Z}^d$, defined as the extension of the one-dimensional Lebesgue measure on each interval $I_e$. For lattice point \(x\in\mathbb Z^d\) and \(R\ge 0\), define the metric-graph box
\(\mathbf B_R(x):=\{y\in\widetilde{\mathbb Z}^d:\|x-y\|_{\infty}\le R\}\), and abbreviate $\mathbf B(R):=\mathbf B_R(0)$. For a compact set \(D\subset\widetilde{\mathbb Z}^d\), we denote by $D^\circ, \overline D, \partial D,\partial_{\mathrm{ext}}D$ its interior, closure, boundary, and external boundary with respect to the topology of \(\widetilde{\mathbb Z}^d\). Here, $\partial_{\mathrm{ext}}D$ consists of those $x\in D$ from which there is a continuous path to infinity in $\widetilde{\mathbb Z}^d\setminus D$ after its initial point $x$. Each edge meeting $D$ contributes at most two such points, so $\partial_{\mathrm{ext}}D$ is finite.

For two sets \(A,B\subset\widetilde{\mathbb Z}^d\), define the distance $\operatorname{dist}(A,B)
  :=
  \inf_{a\in A,b\in B}\|a-b\|,$ and  abbreviate $\operatorname{dist}(A,x)
  :=
  \operatorname{dist}(A,\{x\}).$ We write $A+z:=\{a+z:a\in A\}$, where the translation vector $z \in\mathbb Z^d$; the limits in Proposition \ref{twosets} and \eqref{eq:Gcap derivative} are taken along such vectors.
The diameter of \(A\) is defined by $\operatorname{diam}(A)
  :=
  \sup_{a,a'\in A}\|a-a'\|.$ For a finite set \(A\subset\widetilde{\mathbb Z}^d\), \(|A|\) denotes its  cardinality.

For notational simplicity, given two functions $f$ and $g$, we  write $f\lesssim_{\ast} g$ if there exists a $\ast$-dependent constant \(C=C(*)\in(0,\infty)\) such that $f\le Cg$, and write $f\gtrsim_{\ast} g$ for $g\lesssim_{\ast} f$. We write $f\asymp_{\ast} g$ if both \(f\lesssim_{\ast} g\) and \(g\lesssim_{\ast} f\) hold. When $\ast$ denotes dimension $d$, we omit $*$. We write $f\sim g$ if the ratio $f(x)/g(x)$ tends to 1 at infinity.  We also denote $a\vee b:=\max\{a,b\}$ and $a\land b:=\min\{a,b\}$.

\subsection{Brownian Motion}\label{subsec:BM}
We define the Brownian motion $\big\{{S}_t\big\}_{t \ge 0}$ on $\widetilde{\mathbb{Z}}^d$ as follows: In each interval $I_e$, $S_\cdot$ evolves as a standard one-dimensional Brownian motion. Upon reaching a lattice point $x \in \mathbb{Z}^d$, it randomly selects an adjacent interval $I_{\{x, y\}}$ and undergoes a Brownian excursion from $x$ along $I_{\{x, y\}}$. When the excursion reaches one of the neighboring lattice points $y$, the process restarts from $y$ and continues to evolve according to the same rule. As shown in \cite[Section 2]{lupu2016loop}, %the total local time accumulated at $x$ over all excursions until reaching $y$ follows an independent exponential distribution with parameter 1. Furthermore, %
the projection of $\big\{{S}_t\big\}_{t \ge 0}$ onto $\mathbb{Z}^d$ coincides with the law of a simple random walk on $\mathbb{Z}^d$. For any $v \in \widetilde{\mathbb{Z}}^d$, denote the law of $\big\{{S}_t\big\}_{t \ge 0}$ starting from $v$ by ${\mathbb{P}}_v$, and the expectation by ${\mathbb{E}}_v$. We also denote by $q_t(u,v)$ the transition density (heat kernel) of
$\{S_t\}_{t\geq 0}$ from $u$ to $v$ with duration $t$ with respect to the reference measure $m(\cdot)$.

\smallskip
\noindent \textbf{Hitting times.} For any compact subset $D\subset \widetilde{\mathbb Z}^d$, let $\tau_D:=\inf\{t\ge 0: S_t\in D\}$ be the first hitting time of $D$. We set $\inf \varnothing=\infty$ for completeness. We abbreviate $\tau_v:=\tau_{\{v\}}$ for $v\in\widetilde{\mathbb Z}^d$.

\smallskip
\noindent \textbf{Green’s function.} For a compact set $D
\subset \widetilde{\mathbb Z}^d$, the Green's function of the Brownian motion killed on hitting $D$ is denoted by
\begin{equation}\label{eq:Green}
     G_D(u,v)
    :=
    \lim_{\varepsilon\downarrow 0}\frac{1}{m(\mathbf B_{\varepsilon}(v))}{\mathbb E}_u
    \left[
        \int_0^{\tau_D}
        \mathbf 1_{\{ S_t\in \mathbf B_{\varepsilon}(v)\}}\,dt
    \right].
\end{equation}
As noted in \cite[Section~3]{lupu2016loop}, the function $G_D(\cdot,\cdot)$ is finite, symmetric and continuous. In particular, when $D=\varnothing$, we write $G_{\varnothing}(\cdot,\cdot)$ as $G(\cdot,\cdot)$. When $u,v\in \mathbb Z^d$, $G(u,v)$ coincides with the Green's function of the simple random walk on $\mathbb Z^d$. Then there exists a dimension-dependent constant $C_1=C_1(d)\in (0,\infty)$ such that for $u,v\in\widetilde{\mathbb Z}^d$, 
\begin{equation}\label{eq:green}
     {G}(u,v)\sim C_1\|u-v\|^{2-d}, \qquad \|u-v\|\to\infty.
\end{equation}
For a lattice point $z\in\mathbb Z^d$, $G(z,z)=G(0,0)\ge 1$. In addition, there exists $C_G=C_G(d)\ge 1$ such that for all $z\in\widetilde{\mathbb Z}^d$,
\begin{equation}\label{eq:point green}
    G(0,0)\le G(z,z)\le C_GG(0,0).
\end{equation}

\smallskip
\noindent \textbf{Harmonic measure.} For a compact set $D\subset\widetilde{\mathbb Z}^d$ with $x\in D$ and $z\in\widetilde{\mathbb Z}^d$, the harmonic measure for $D$  is defined by
\begin{equation}\label{eq:harmonic measure}
    h_D(z,x)
    :=
    {\mathbb P}_z
    \big(
         S_{\tau_D}=x,\,
        \tau_D<\infty
    \big).
\end{equation}
The following lemma provides a uniform comparison of the harmonic measure for starting points away from $D$. See \cite[Lemma 2.4]{cai2024high} for a more general version.
\begin{lemma}\label{lem:2 harmonic}
    For any $N\ge 1$, compact $D\subset \mathbf B(N/2)$ with $z\in D$ and $\|x_1\|_{\infty},\|x_2\|_{\infty}\ge N$, we have
    \begin{equation}\label{eq:2 harmonic}
        \|x_1\|^{d-2}h_D(x_1,z)\asymp \|x_2\|^{d-2}h_D(x_2,z).
    \end{equation}
\end{lemma}

\smallskip

\noindent\textbf{Boundary excursion kernel.}
In the boundary excursion kernel for \(D\subset\widetilde{\mathbb Z}^d\),
\(\epsilon\) is the Euclidean displacement along a cable. It corresponds
to cable distance \(d\epsilon\), so the inverse twice-distance factor
is \((2d\epsilon)^{-1}\):
\begin{equation}
\label{bound exc ker}
K_D(v,w)
:=
\lim_{\epsilon \downarrow 0}
(2d\epsilon)^{-1}
\sum_{\substack{
v' \in \widetilde{\mathbb{Z}}^d:\\
\|v'-v\|=\epsilon
}}
\mathbb{P}_{v'}
\bigl(\tau_D=\tau_w<\infty\bigr),
\qquad
\forall\, v,w\in\partial D, v\ne w.
\end{equation}

Time reversal gives \(K_D(v,w)=K_D(w,v)\).
Referring to~ \cite{lupu2018random}, $K_D(v,w)$ can also be considered as the effective equivalent conductance between $v$ and $w$ in the metric graph $\widetilde{\mathbb{Z}}^d \setminus D^\circ$.

\smallskip
\noindent\textbf{Excursion measures with an absorbing obstacle.}
We use a path-measure formulation of the excursion kernel, following the
conventions of \cite[Section 1]{Werner2025switching}, with the normalization
in \eqref{bound exc ker}. Let $F$ be a compact boundary set and $D$ an
additional closed absorbing set. For $b\in\partial F\setminus D$, put
$h_F^D(z,b):=\mathbb P_z(S_{\tau_F}=b,\,\tau_F<\tau_D)$, and extend this
function by zero on $D$. For distinct $a,b\in\partial F\setminus D$, define
\begin{equation}\label{eq:obstacle-excursion-kernel}
 K_F^D(a,b):=\lim_{\varepsilon\downarrow0}\frac1{2d\varepsilon}
       \sum_{a'\in\partial\mathbf B_\varepsilon(a)\setminus(F\cup D)}
                   h_F^D(a',b)
       =K_{F\cup D}(a,b).
\end{equation}
The factor $d$ in the denominator again converts the Euclidean radius to cable distance, as in \eqref{bound exc ker}. Thus the superscript records additional killing, while the subscript
records the boundary carrying the endpoints. A kernel is taken to be zero
if an endpoint lies in $D$ or has no exposed direction.

Let $\mathbf n^D_{F;a,b}$ be the measure on continuous finite paths
$\eta:[0,\zeta]\to\widetilde{\mathbb Z}^d$ with $\eta(0)=a$,
$\eta(\zeta)=b$ and $\eta((0,\zeta))\cap(F\cup D)=\varnothing$.
For a bounded continuous functional $\Psi$ of a stopped path, first restrict to excursions that reach $\partial\mathbf B_\rho(a)$ for fixed $\rho>0$. The boundary entrance limit on this restriction for $\mathbf n^D_{F;a,b}$ is
\begin{equation}\label{eq:boundary-excursion-measure}
\begin{split}
 &\mathbf n^D_{F;a,b}(\Psi\,\mathbf 1_{\{\operatorname{ran}(\eta)\cap\partial\mathbf B_\rho(a)\ne\varnothing\}})\\
 :=\;&\lim_{\varepsilon\downarrow0}\frac1{2d\varepsilon}
 \sum_{a'\in\partial\mathbf B_\varepsilon(a)\setminus(F\cup D)}
 \mathbb E_{a'}\!\left[
   \Psi((S_t)_{0\leq t\leq\tau_F});\, \tau_{\partial\mathbf B_\rho(a)}<\tau_F,\,
   S_{\tau_F}=b,\ \tau_F<\tau_D\right].   
\end{split}
\end{equation}
The starting point is identified with $a$ in the limit. Equivalently,
one first tests on paths leaving a fixed neighborhood of $a$ and then
lets that neighborhood decrease to $a$. The resulting measure extends to nonnegative measurable functionals by integration, using monotone convergence on the increasing family of excursions that leave these neighborhoods. This defines the usual
sigma-finite excursion measure, including $a=b$. For $a\neq b$, the mass $\mathbf n^D_{F;a,b}(1)$ is $K_F^D(a,b)$, whereas $\mathbf n^D_{F;a,a}$ has infinite mass on arbitrarily small return excursions whenever an exposed direction is available. Time reversal interchanges
$a,b$. Enlarging $D$ restricts the measure to paths avoiding the added
obstacle. We omit $D$ when it is empty.

We also need a measure whose endpoints may be visited in the interior
of the path. For $x,y\notin D$, let
\begin{equation}\label{eq:green-path-measure}
 \mathcal G^D_{x,y}(d\eta)
 :=\int_0^\infty q_t(x,y)\,
       \mathbb P^t_{x,y}(d\eta;\,\tau_D>t)\,dt,
 \qquad \mathcal G^D_{x,y}(1)=G_D(x,y),
\end{equation}
where $\mathbb P^t_{x,y}$ is the Brownian bridge of duration $t$.
This is the \emph{Green path measure}. For any positive path measure $\mu$, we write $\mu(1):=\int 1\,d\mu$ for its total mass.
Note that $\mathcal G^D_{x,y}$ is obtained from the free measure by
multiplication by $\mathbf1_{\{\operatorname{ran}(\eta)\cap D=\varnothing\}}$.
Unlike a boundary excursion, such a path can return to $x$ or $y$ before
its terminal time. These two path measures will respectively describe
complete boundary excursions and their middle segments.

\smallskip
\noindent \textbf{Equilibrium measure and capacity.} For a compact set $D \subset \widetilde{\mathbb{Z}}^d$ with $v \in \partial D$, the equilibrium measure of $D$ at $v$ is defined by
\begin{equation}\label{eq:equil}
    e_D(v) := \lim_{N \to \infty} \sum_{w \in \partial  \mathbf B(N)} K_{D \cup \partial \mathbf B(N)}(v, w),
\end{equation}
which corresponds to the effective conductance between $v$ and infinity on $\widetilde{\mathbb{Z}}^d \setminus D^\circ$. It should be noted that $e_D(\cdot)$ is supported on its external boundary $\partial_{\mathrm{ext}}D$. 

The (Brownian) capacity of a compact set $D\subset\widetilde{\mathbb{Z}}^d$ is defined as the total mass of the equilibrium measure $e_D(\cdot)$:
\begin{equation}\label{eq:cap}
    \mathrm{cap}(D) := \sum_{v \in \partial_{\mathrm{ext}} D} e_D(v).
\end{equation}
In this work we refer to this capacity as the (usual) capacity. As a classic example, the capacity of the metric box $\mathbf B(N)$ satisfies the following order estimate
\begin{equation}\label{cap box}
    \mathrm{cap}\big(\mathbf B(N)\big) \asymp N^{d-2}, \qquad \forall N \ge 1.
\end{equation}

Below we list some properties of potential theory on $\widetilde{\mathbb Z}^d$ (see e.g.\ \cite[Section 2.2]{drewitz2022cluster} for the discrete version).
By definition, the capacity satisfies the subadditivity and the equilibrium measure satisfies the monotonicity. For two compact $D_1,D_2\subset \widetilde{\mathbb Z}^d$,
\begin{equation}\label{eq:cap subadd}
    \mathrm{cap}(D_1)\vee\mathrm{cap}(D_2)\le \mathrm{cap}(D_1\cup D_2)\le \mathrm{cap}(D_1)+\mathrm{cap}(D_2),
\end{equation}
and for compact $D\subset D'\subset\widetilde{\mathbb Z}^d$ with $x\in D$,
\begin{equation}\label{eq:equil addi}
    e_{D'}(x)\le e_D(x).
\end{equation}
For compact $D\subset \widetilde{\mathbb Z}^d$ and $z\in\widetilde{\mathbb Z}^d$, the entrance distribution of $x\in \partial D$ from $z$, conditional on hitting $D$, converges to the normalized equilibrium measure.
\begin{equation}\label{eq:entr distr}
    \lim_{\|z\|\to\infty}\mathbb P_z(S_{\tau_D}=x\,|\,\tau_D<\infty)=\frac{e_D(x)}{\mathrm{cap}(D)}.
\end{equation}
and the convergence is uniform with respect to $\|z\|$.

The equilibrium measure is characterized by the last-exit decomposition. Precisely, for $z\in\widetilde{\mathbb Z}^d$ and compact $D\subset\widetilde{\mathbb Z}^d$,
\begin{equation}\label{eq:last exit}
    {\mathbb P}_z(\tau_D<\infty)
    =
    \sum_{x\in \partial_{\mathrm{ext}}D}
     G(z,x) e_D(x).
\end{equation}
For fixed compact $D$ and all sufficiently large $\|z\|$ (with the threshold allowed to depend on the location and size of $D$), \eqref{eq:green} makes $G(z,x)$ comparable to $\|z\|^{2-d}$ uniformly for $x\in D$. Thus \eqref{eq:last exit} and \eqref{eq:cap} give
\begin{equation}\label{eq:hitting time estimate}
    {\mathbb P}_z(\tau_D<\infty)\asymp \mathrm{cap}(D)\|z\|^{2-d}.
\end{equation}

By \eqref{eq:entr distr}, \eqref{eq:last exit} and the definition of the harmonic measure \eqref{eq:harmonic measure},
\begin{equation}\label{eq:harm asym}
    \lim_{\|z\|\to\infty}\|z\|^{d-2}h_D(z,x)=C_1e_{D}(x).
\end{equation}
and the convergence is uniform with respect to $\|z\|$.

The boundary excursion kernel of two distant sets is approximately factorized into the equilibrium measures of the two sets. We state the uniform convergence version.

\begin{lemma}\label{lem:bdy exc ker}
    Fix $N\ge 1$. For any $\varepsilon>0$, there exists $M_{\varepsilon}\ge 1$ such that for all $\|z\|\ge M_{\varepsilon}$ and compact $A,B\subset  \mathbf B(N)$ with $x\in \partial_{\mathrm{ext}} A,y\in \partial_{\mathrm{ext}} B$, we have
\begin{equation}\label{eq:bdy exc ker}
    (C_1-\varepsilon)e_A(x)e_B(y)\le \|z\|^{d-2}K_{A\cup (B+z)}(x,y+z)\le (C_1+\varepsilon)e_A(x)e_B(y).
\end{equation}
\end{lemma}

\begin{proof} Fix an integer $R>2N$ and take $\|z\|$ large enough that $U=\mathbf B(R)$ and $V=z+\mathbf B(R)$ are disjoint. Let $\nu_A^x$ be the measure of the first exit point on $\partial U$ of excursions from $x$ that reach $\partial U$ before returning to $A$. Define $\nu_{B+z}^{y+z}$ on $\partial V$ in the same way. Decomposing at the first visit to $\partial U$ and, by time reversal, the last visit to $\partial V$ gives \[ K_{A\cup(B+z)}(x,y+z)=\int_{\partial U}\int_{\partial V}G_{A\cup(B+z)}(p,q)\,\nu_A^x(dp)\,\nu_{B+z}^{y+z}(dq). \] The strong Markov property and the hitting bound for $\mathbf B(N)$ show that $e_A(x)$ lies between $(1-\delta_R)\nu_A^x(1)$ and $\nu_A^x(1)$, where $\delta_R=O((N/R)^{d-2})$. The same bounds hold for $e_B(y)$. For fixed $R$, the free Green function between the two exit boundaries is $(C_1+o(1))\|z\|^{2-d}$, uniformly as $\|z\|\to\infty$. Killing on $A$ subtracts at most $O(\delta_R\|z\|^{2-d})$ by the strong Markov property at the first hit of $A$. By symmetry of the Green function killed on $A$, the additional killing on $B+z$ has the same bound, now starting from $q$ and using $G_A\le G$. The estimates are uniform over the stated sets and endpoints. Taking $R$ large and then $\|z\|$ large proves the two inequalities, including the case when either exit measure is zero. \end{proof}

We record two further consequences of the strong Markov property.
Write $q_D(x):=\mathbb P_x(\tau_D=\infty)$, with value zero on $D$. A finite set $S \subset \widetilde{\mathbb{Z}}^d$ is called a cutset of $a$ if the connected component of $a$ in $\widetilde{\mathbb{Z}}^d\setminus S$ is bounded.

\begin{lemma}\label{lem:obstacle-potential}
Let $D$ be compact. If a finite lattice cutset $S$ separates
$a\in\partial D$ from infinity, then
\begin{equation}\label{eq:excursion-sweeping}
 e_D(a)=\sum_{x\in S}K_{D\cup S}(a,x)q_D(x).
\end{equation}
Moreover, for every fixed $v\notin D$,
\begin{equation}\label{eq:killed-green-far-field}
 \lim_{\|w\|\to\infty}\frac{G_D(w,v)}{C_1\|w\|^{2-d}}=q_D(v),
\end{equation}
where $C_1$ is from \eqref{eq:green}. Neither assertion requires $D$
to lie inside $S$.
\end{lemma}
\begin{proof}
For a point $a'$ near $a$, an escaping path avoiding $D$ first hits $S$
and then avoids $D$ forever. Strong Markov therefore gives
$q_D(a')=\sum_{x\in S}h_{D\cup S}(a',x)q_D(x)$.
Take the boundary derivative used in \eqref{bound exc ker}.
The derivative of $q_D$ is $e_D$, by \eqref{eq:equil}, which proves
\eqref{eq:excursion-sweeping}. To prove \eqref{eq:killed-green-far-field},
use symmetry and strong Markov to write
$G_D(w,v)=G(w,v)-\mathbb E_v[G(w,S_{\tau_D});\tau_D<\infty]$.
Divide by $C_1\|w\|^{2-d}$ and apply \eqref{eq:green}, uniformly on the
fixed compact set $D$. This also proves the limit when $q_D(v)=0$.
\end{proof}

\begin{lemma}[Decomposition at the first and last visits]\label{lem:excursion-middle}
Let $F$ be compact, and let $S$ be a finite lattice cutset disjoint from
$a,b\in\partial F$, separating them from infinity. Under
$\mathbf n_{F;a,b}$, restrict to excursions visiting $S$, and retain
the segment between the first and last visits to $S$.
For fixed first and last vertices $x,y\in S\setminus F$, its measure is
\begin{equation}\label{eq:middle-path-kernel}
 K_{F\cup S}(a,x)K_{F\cup S}(b,y)\,\mathcal G^F_{x,y}(d\eta).
\end{equation}
The entrance and terminal segments can be retained as marks. The formula
continues to hold with an additional obstacle by adjoining it to $F$.
\end{lemma}
\begin{proof}
First stop the excursion on $S$; this gives the entrance kernel
$K_{F\cup S}(a,x)$. Reverse the terminal segment and apply the same
entrance rule from $b$, giving $K_{F\cup S}(b,y)$.
The remaining segment is killed on $F$, but may revisit $S$.
Summing over its duration gives \eqref{eq:green-path-measure}.
More explicitly, on the trace chain, factor a path into its first part
avoiding $S$, its unrestricted middle, and its last part avoiding $S$;
summing the middle lengths produces $G_F(x,y)$. Integrating the holding
excursions gives the cable identity, including nonlattice killing.
The terminal step uses reversibility and the last-exit decomposition,
not strong Markov at a last visit. The factorization also gives the
conditional laws of the two marks whenever the displayed intensity is
nonzero.
\end{proof}

\subsection{Random-walk kernels and Green paths}\label{subsec:random-walk-kernels}
Let $(X_n)_{n\geq0}$ be simple random walk on $\mathbb Z^d$, with law
$\mathsf P_x$ and transition probabilities $p_n(x,y)$.
For a lattice domain $\Omega$, put
$p_n^\Omega(x,y)=\mathsf P_x(X_n=y,\,X_0,\ldots,X_n\in\Omega)$.
Its Green function is $G^{\rm rw}_\Omega=\sum_{n\geq0}p_n^\Omega$;
without killing this agrees with $G$ on lattice vertices.

\begin{lemma}\label{lem:random-walk-kernels}
One has $\sup_{x,y}p_n(x,y)\leq C(1+n)^{-d/2}$.
Let $S_R=\partial\mathbf B(2R)$ and
$\Omega_R=\{z\in\widetilde{\mathbb Z}^d:R<\|z\|_\infty<8R\}$.
For integer $R\geq R_0(d)$, $x,y\in S_R$, and
$R^2\leq n\leq2R^2$ with compatible parity,
$p_n^{\Omega_R\cap\mathbb Z^d}(x,y)\geq cR^{-d}$.
For $d>4$, the following convolution and surface estimates hold:
\begin{align}
 \sum_{z\in\mathbb Z^d}(1+\|x-z\|)^{2-d}(1+\|z-y\|)^{2-d}
   &\leq C(1+\|x-y\|)^{4-d},\label{eq:rw-convolution}\\
 \sup_v\sum_{z\in\Omega_R\cap\mathbb Z^d}(1+\|v-z\|)^{4-d}
   &\leq CR^4,\qquad
 \sup_v\sum_{x\in S_R}G(x,v)\leq CR.\label{eq:rw-surface}
\end{align}
\end{lemma}
\begin{proof}

The free heat-kernel bound follows from
\cite[Theorem 2.1.3]{LawlerLimic2010}.
The killed lower bound follows by chaining the interior estimates
of \cite[Proposition 6.9.4]{LawlerLimic2010} through a fixed number
of balls contained in $\Omega_R$. The period-two case is handled
by considering the two-step walk on a parity sublattice and,
when necessary, adding one final step.
Finally, \eqref{eq:rw-convolution}--\eqref{eq:rw-surface} follow
by dyadic summation, using the Green-function estimate in
\cite[Theorem 4.3.1]{LawlerLimic2010}.
\end{proof}

For $x,y\in S_R$, denote by $\Gamma^R_{x,y}$ the restriction of the
free Green path measure $\mathcal G_{x,y}$ to paths with cable range in
$\Omega_R$ and lattice skeleton length $R^2\leq n\leq2R^2$.
The skeleton records successive visits to different lattice vertices;
all intervening return excursions are retained in the cable path.
Its marginal, up to the fixed local-time normalization, is
$\sum_{R^2\leq n\leq2R^2}\mathsf P_x((X_0,\ldots,X_n)\in\cdot,
\,X_n=y,\,X_0,\ldots,X_n\in\Omega_R)$.
For such a path set
$\nu_\eta(v)=\sum_{i=0}^{n(\eta)}\mathbf1_{\{X_i=v\}}$.

\begin{lemma}\label{lem:diffusive-green-paths}
Let $d\geq7$. Uniformly in $R\geq R_0(d)$ and
$x,y\in S_R$,
\begin{align}
 \Gamma^R_{x,y}(1)&\asymp R^{2-d},\label{eq:diffusive-path-mass}\\
 \int\nu_\eta(v)\,\Gamma^R_{x,y}(d\eta)
   &\leq CR^{2-d}\{G(x,v)+G(y,v)\},\label{eq:diffusive-path-occupation}\\
 \int\sum_{u,v}(1+\|u-v\|)^{4-d}\nu_\eta(u)\nu_\eta(v)
             \,\Gamma^R_{x,y}(d\eta)&\leq CR^{4-d}.
             \label{eq:diffusive-path-energy}
\end{align}
Killing on a cable set $D$ is imposed by the indicator that the
\emph{entire cable range} avoids $D$, rather than just its lattice skeleton.
\end{lemma}

\begin{proof}
Write $\Omega=\Omega_R\cap\mathbb Z^d$ and
$k(z)=(1+\|z\|)^{4-d}$.
We use the heat-kernel bound
$p_m(u,v)\leq C(1+m)^{-d/2}$ from
\cite[Theorem 2.1.3]{LawlerLimic2010}, together with the killed
lower bound in Lemma~\ref{lem:random-walk-kernels}.

By the skeleton representation preceding the lemma, integration
against $\Gamma^R_{x,y}$ corresponds, up to the fixed trace
normalization, to summation over random-walk paths of lengths
$R^2\leq n\leq2R^2$ ending at $y$ and staying in $\Omega$.
In particular,
$\Gamma^R_{x,y}(1)\asymp
\sum_{R^2\leq n\leq2R^2}p_n^\Omega(x,y)$.
There are order $R^2$ parity-compatible lengths, and for each such
length $p_n^\Omega(x,y)\asymp R^{-d}$.
This proves \eqref{eq:diffusive-path-mass}.

For \eqref{eq:diffusive-path-occupation}, remove the restriction
of staying in $\Omega$ and apply the Markov property at the
occupation time. For each $n\asymp R^2$,
\[
 \mathsf E_x\!\left[
   \sum_{i=0}^n\mathbf1_{\{X_i=v\}};\,X_n=y\right]
 =\sum_{i=0}^n p_i(x,v)p_{n-i}(v,y)
 \leq Cn^{-d/2}\{G(x,v)+G(y,v)\}.
\]
Indeed, for $i\leq n/2$ the second factor is at most $Cn^{-d/2}$,
while the first sums to at most $G(x,v)$.
For $i>n/2$, bound the first factor instead and use symmetry.
Summing over the admissible $n$ gives
\eqref{eq:diffusive-path-occupation}.

For \eqref{eq:diffusive-path-energy}, put $\gamma=(d-4)/2>1$ and
$r_t=\sqrt{1+t}$. For $A_t(a):=\sum_zp_t(a,z)k(z)$, the sum over
$\|z\|\le r_t$ is at most $C(1+t)^{-d/2}r_t^4$ by the heat-kernel
bound and the shell count $\sum_{\|z\|\le r_t}k(z)\le Cr_t^4$.
For $\|z\|>r_t$, use $k(z)\le (1+t)^{-\gamma}$ and
$\sum_zp_t(a,z)=1$. Thus $A_t(a)\le C(1+t)^{-\gamma}$ uniformly
in $a$ and $t$.
Fix $n\asymp R^2$ and $0\le i\le j\le n$, and put $t:=j-i$ and $s:=n-t$. By the
Markov property,
\[
 T_{i,j}:=\mathsf E_x[k(X_i-X_j);\,X_n=y]
 =\sum_{u,v}p_i(x,u)p_{t}(u,v)k(u-v)p_{n-j}(v,y).
\]
One of the times $i$, $t$, $n-j$ is at least $n/3$; bound the corresponding
kernel by $Cn^{-d/2}$.  By symmetry and translation invariance, if this time is $i$ or $n-j$, summing out the other two
kernels gives at most $A_t(0)$. If it is
$t$, summing out the outer kernels gives $A_s(x-y)$, since the difference of
independent walks started at $x$ and $y$ and run for $i$ and $n-j$ steps is a walk
started at $x-y$ and run for $s$ steps. Hence
$T_{i,j}\le Cn^{-d/2}[(1+t)^{-\gamma}+(1+s)^{-\gamma}]$. For each $t$ there are
$s+1$ pairs $(i,j)$, so, since $\gamma>1$,
\[
\begin{aligned}
 \mathsf E_x\Big[\sum_{i,j=0}^nk(X_i-X_j);\,X_n=y\Big]
 &\le2\sum_{0\le i\le j\le n}T_{i,j}\\
 &\le Cn^{-d/2}\sum_{t=0}^n(s+1)\big[(1+t)^{-\gamma}+(1+s)^{-\gamma}\big]
 \le Cn^{1-d/2}.
\end{aligned}
\]
Finally, the self-energy
$\sum_{u,v}k(u-v)\nu_\eta(u)\nu_\eta(v)=\sum_{i,j=0}^{n(\eta)}k(X_i-X_j)$
is nonnegative, so we may drop the restriction that the skeleton stays in $\Omega$;
summing over $R^2\le n\le2R^2$ gives the bound
$C\sum_{R^2\le n\le 2R^2}n^{1-d/2}\le CR^{4-d}$.

This proves \eqref{eq:diffusive-path-energy}.
All upper bounds remain valid after imposing an additional
avoidance indicator on the full cable path.
\end{proof}

\subsection{Gaussian Free Field}\label{subsec:GFF}
The GFF on $\widetilde{\mathbb{Z}}^d$, denoted $\{{\varphi}_v\}_{v \in \widetilde{\mathbb{Z}}^d}$, can be sampled via the following two steps:

\begin{enumerate}
    \item Restricted to the lattice $\mathbb{Z}^d$, $\{{\varphi}_x\}_{x \in \mathbb{Z}^d}$ follows the law of a discrete GFF on $\mathbb{Z}^d$, which consists of mean-zero Gaussian random variables with covariance
    \begin{equation}
        \mathbb{E}[{\varphi}_x {\varphi}_y] = G(x, y) \quad \forall x, y \in \mathbb{Z}^d,
    \end{equation}

    \item Given the values of $\{{\varphi}_x\}_{x\in\mathbb{Z}^d}$, the restrictions $\{{\varphi}_v\}_{v \in I_e}$ (for each $e \in \mathbb{L}^d$) are independent Brownian bridges. These bridges are generated by Brownian motions with variance 2 at time 1, and their boundary values match the GFF values at the endpoints of $e$.
\end{enumerate}

Similarly, we can define the centered GFF with covariance $G_D$ on $\widetilde{\mathbb Z}^d\setminus D$, that is, with zero boundary on $D$. We write $\mathbb P^D$ for the law and omit $D$ when $D=\varnothing$.

\smallskip
\noindent \textbf{Connection Properties.}
For $h\in\mathbb R$, we write the GFF level-sets as
\[
     E^{\ge h}:=\{v\in \widetilde{\mathbb Z}^d:\varphi_v\ge h\},
    \qquad
     E^{\le h}:=\{v\in \widetilde{\mathbb Z}^d:\varphi_v\le h\}.
\]
For two subsets $A_1,A_2\subset \widetilde{\mathbb Z}^d$, we write
$A_1 \overset{\ge h}{\longleftrightarrow} A_2$ if there exists a continuous path inside
$ E^{\ge h}$ connecting $A_1$ and $A_2$, and similarly define
$A_1 \overset{\le h}{\longleftrightarrow} A_2$. 

Lupu~\cite{lupu2016loop} (see also \cite{drewitz2022cluster} for generalizations) proved that the critical level-set $ E^{\ge h}$ almost surely percolates (includes an infinite cluster) when $h<0$ (see also \cite{bricmont1987percolation}) and almost surely does not percolate when $h\ge 0$. Thus, the critical level is
$ h_* =0$. At this level, the two-point function admits the explicit formula
\begin{equation}\label{eq:killed-two-point}
 \mathbb P^D(x\xleftrightarrow{\ge0}y)
 =\frac1\pi\arcsin\!\left(\frac{G_D(x,y)}
 {\sqrt{G_D(x,x)G_D(y,y)}}\right),\qquad x,y\notin D.
\end{equation}
Therefore $\mathbb P\left(0 \overset{\ge 0}{\longleftrightarrow} x\right)\sim C_2 \|x\|^{2-d},\;\; \|x\|\to\infty$, where $x\in\mathbb Z^d$ and the dimension-dependent constant $C_2=\frac{C_1}{\pi G(0,0)}$ (see $C_1$ in \eqref{eq:green}).

Let \(\beta_d=(d/2-1)\mathbf 1_{\{d\le6\}}+2\mathbf 1_{\{d>6\}}\), so
\(\alpha_d+\beta_d=d-2\). For \(d\ne6\), use the one-arm and crossing
estimates in \cite[(1.3)--(1.8)]{DingCai2026quasi}.
\begin{equation}\label{eq:one-arm}
\mathbb P\left(
0\xleftrightarrow{\geq0}\partial\mathbf  B(N)
\right)
\asymp N^{-\beta_d},
\qquad N\geq1.
\end{equation}
\begin{equation}\label{eq:crossing}
    \mathbb P\left(
\mathbf B(n)\xleftrightarrow{\geq0}\partial\mathbf  B(N)
\right)
\asymp n^{\alpha_d}N^{-\beta_d}\land 1,
\qquad N>n\ge 1.
\end{equation}

For the supercritical regime, it has been proved in \cite[Theorem 3]{ding2020percolation} that for any $z\in\widetilde{\mathbb Z}^d$ and $h \geq 0$,
\begin{equation}\label{supercritical conn}
\mathbb{P}\left(z \overset{\geq -h}{\longleftrightarrow} \infty\right)
=
\mathbb{E}\left[\operatorname{sign}\left({\varphi}_z+h\right)\right]
\sim \frac{2h}{\sqrt{2\pi G(z,z)}},\qquad h\downarrow 0.
\end{equation}

\smallskip
\noindent \textbf{Positive cluster union and negative hull.} For a compact set $A\subset\widetilde{\mathbb Z}^d$, let $\mathcal C_A^+$ be the union of positive clusters meeting $A$, and let $\mathcal C_A^-$ be the negative hull of $A$. Thus 
\begin{equation}\label{eq:expcluster}
\mathcal{C}_A^+:=\{v\in\widetilde{\mathbb{Z}}^d:v\overset{\geq0}{\longleftrightarrow}A\}\mbox{ and }\mathcal{C}_A^-:=A\cup\{v\in\widetilde{\mathbb{Z}}^d:v\overset{\leq0}{\longleftrightarrow}A\}    
\end{equation}
The negative hull includes every point of $A$. We write $\mathcal C_0^+$ (resp. $\mathcal C_0^-$) for $\mathcal C_{\{0\}}^+$ (resp. $\mathcal C_{\{0\}}^-$). Referring to \cite[(3.6), (3.7)]{drewitz2023critical}, it is known that
for all $d \ge 3$, $\mathrm{cap}(\mathcal C^{+}_{0})$ has density
\begin{equation}
\label{eq:cap-density}
    \left(2\pi t \sqrt{ G(0,0)\big[t-{G(0,0)^{-1}}\big]}\right)^{-1}
    \cdot \mathbf{1}_{t>[ G(0,0)]^{-1}}
\end{equation}
at $t$. There is also an atom of mass $1/2$ at $0$. Consequently, for all sufficiently large $T>0$, one has
\begin{equation}
\label{eq:cap-tail-singleton}
    \mathbb P\left(\mathrm{cap}(\mathcal C^{+}_{0}) > T\right)
    =
    \left(\pi\sqrt{ G(0,0)}\right)^{-1}T^{-1/2}
    + O(T^{-3/2}).
\end{equation}

\smallskip
\noindent \textbf{Strong Domain Markov property.}
We now state a fundamental property of the
metric-graph GFF. For any compact $D\subset\widetilde{\mathbb Z}^d$, we define the sigma-field $\mathcal F_{D}:=\sigma(\{\varphi_x\}_{x\in D})$. We say that a random compact or open set $\mathcal D\subset \widetilde{\mathbb Z}^d$ is a local set, if for every open $U\subset\widetilde{\mathbb Z}^d$, the event $\{\mathcal D\subset U\}\in \mathcal F_U$. We define $\mathcal F_{\mathcal D}$ to be the sigma-field generated by the explored set and its revealed field values. Conditionally on $\mathcal F_{\mathcal D}$,
the field on $\widetilde{\mathbb Z}^d\setminus \mathcal D$ admits the decomposition
\begin{equation}
\varphi_x
=
h_\mathcal D(x)+\psi_x,
\qquad x\in \widetilde{\mathbb Z}^d\setminus \mathcal D,
\end{equation}
where $h_\mathcal D(\cdot)$ is the harmonic average of the boundary values on $\mathcal D$, and
$\psi_{\cdot}$ is an independent zero-boundary GFF on
$\widetilde{\mathbb Z}^d\setminus \mathcal D$. Equivalently, for every
$x\in \widetilde{\mathbb Z}^d\setminus \mathcal D$,
\begin{equation}\label{eq:harm aver var}
h_\mathcal D(x)={\mathbb E}\left[\varphi_x\,|\,\mathcal F_{\mathcal D}\right]
=
{\mathbb E}_x
\left[
\varphi_{ S_{\tau_\mathcal D}}
\mathbf 1_{\tau_\mathcal D<\infty}
\right];
\qquad
\mathrm{Var}\left(\psi_x\right)
=\mathrm{Var}\left(\varphi_x\,|\,\mathcal F_{\mathcal D}\right)=
 G_{\mathcal D}(x,x).
\end{equation}

\smallskip

\noindent \textbf{Positive boundary connection.} According to \cite[(18)]{lupu2018random}, where $C_{A}^{\text{eff}}$ is equivalent to $K_A$ defined in (\ref{bound exc ker}), conditional on the boundary values of $A$ and $B$ being nonnegative, the conditional probability of $A\stackrel{\ge 0}{\longleftrightarrow}B$ is equal to 
\begin{equation}
      1-\exp\{-2\sum_{x\in\partial A }\sum_{z\in\partial B } \varphi_x\varphi_z K_{A\cup B}({x,z})\},
\end{equation}
The sums use the full boundaries, since an excursion between the sets may lie in a bounded complementary component. If all boundary points accessible from the other set are on the external boundaries, the sums may be restricted to those external boundaries. The same conclusion holds for local sets. More generally, let $\mathcal A$ and $\mathcal B$ be two disjoint local sets whose boundary values are non-negative. Then,
\begin{equation}\label{eq:positive conn}
    \mathbb P\left(\mathcal A\stackrel{\ge 0}{\longleftrightarrow}\mathcal B\,\middle|\,\mathcal F_{\mathcal A\cup\mathcal B}\right)=1-\exp\{-2\sum_{x\in\partial\mathcal A }\sum_{z\in\partial\mathcal B } \varphi_x\varphi_z K_{\mathcal A\cup \mathcal B}({x,z})\}.
\end{equation}
For disjoint explored hulls \(\mathcal C_A^-,\mathcal C_B^-\), apply
\eqref{eq:positive conn} and Lemma~\ref{lem:neg bdry}. The field vanishes
on the hull boundaries away from the targets, so only points of \(A\)
and \(B\) contribute. Each hull is recovered from the explored union
and field by tracing nonpositive paths from its target, so their
disjointness is measurable for the conditioning below:
\begin{equation}\label{eq:positive conn neg}
 \mathbb P\left(A\xleftrightarrow{\ge0}B\,\middle|\,
 \mathcal F_{\mathcal C_A^-\cup\mathcal C_B^-}\right)
 =1-\exp\Big\{-2\sum_{x\in A}\sum_{z\in B}\varphi_x^+\varphi_z^+\,
 K_{\mathcal C_A^-\cup\mathcal C_B^-}(x,z)\Big\}.
\end{equation}
%with the convention that the kernel vanishes at points of $A$ or $B$ that are not
%on the external boundary. 
 \subsection{Loop soup and Lupu's Isomorphism Theorem}\label{subsec:Loop soup}

 A rooted loop on $\widetilde{\mathbb{Z}}^d$ is a path ${\varrho}:[0,T]\to \widetilde{\mathbb{Z}}^d$ (where $T\in \mathbb{R}^+$) satisfying ${\varrho}(0)={\varrho}(T)$. For any $\alpha>0$, the loop soup of intensity $\alpha$ is the Poisson point process with intensity measure $\alpha\cdot {\mu}$. Here the measure ${\mu}(\cdot)$ is supported on the space of rooted loops and is defined by 
   \begin{equation}
   	{\mu}(\cdot) = \int_{v\in \widetilde{\mathbb{Z}}^d} d\mathrm{m}(v)\int_0^{\infty} t^{-1}{q}_t(v,v){\mathbb{P}}^t_{v,v}(\cdot) \mathrm{d}t,  
   \end{equation} 
   where ${\mathbb{P}}^t_{v,v}(\cdot)$ denotes the law of the Brownian bridge on $\widetilde{\mathbb{Z}}^d$ with duration $t$, starting and ending at $v$, i.e., the Markov process with transition density $\frac{{q}_s(v,\cdot){q}_{t-s}(\cdot,v)}{{q}_t(v,v)}$ for $0\le s\le t$.

    We say that two rooted loops are equivalent if one can be transformed into the other by a certain time shift. We refer each equivalence class of rooted loops under this relation as an (unrooted) loop (usually denoted by ${\ell}$). Since the densities of two equivalent rooted loops in $	{\mu}$ are identical, ${\mu}$ can be viewed as a measure on the space of unrooted loops by forgetting the root of each rooted loop. We use $\mathrm{ran}(\cdot)$ to denote the range of a path, i.e., the collection of points visited by the path. With a slight abuse of notation, we define $\mathrm{ran}({\ell})$ as $\mathrm{ran}({\varrho})$ for any ${\varrho}\in {\ell}$ (the choice of ${\varrho}$ is irrelevant). For a point measure $\mathcal{L}$ consisting of paths, we denote by $\cup \mathcal{L}$ the union of the ranges of all paths in $\mathcal{L}$.

     For any $D\subset \widetilde{\mathbb{Z}}^d$, let ${\mu}^D$ denote the restriction of ${\mu}$ to the set of loops that are disjoint from $D$. It follows that the truncated point measure ${\mathcal{L}}_{\alpha}^{D}:={\mathcal{L}}_{\alpha}\cdot \mathbf{1}_{\mathrm{ran}({\ell})\cap D=\emptyset}$ is a Poisson point process with intensity measure $\alpha{\mu}^{D}$. For any $A,A'\subset \widetilde{\mathbb{Z}}^d$, we denote by $A\overset{(D)}{\longleftrightarrows} A'$ (resp. $A\longleftrightarrows A'$) the event that there exists a path within $\cup {\mathcal{L}}_{1/2}^{D}$ (resp. $\cup {\mathcal{L}}_{1/2}$) connecting $A$ and $A'$. Moreover, we denote by $\mathcal{C}^{D}_{A}:=\{v\in \widetilde{\mathbb{Z}}^d:v\overset{(D)}{\longleftrightarrows}A\}$ the union of clusters of $\cup {\mathcal{L}}_{1/2}^D$ intersecting $A$. By the thinning property of Poisson point processes, conditioned on the event $\{\mathcal{C}^{D}_{A}=F\}$ (for any proper configuration $F$ of $\mathcal{C}^{D}_{A}$), the point measure ${\mathcal{L}}_{1/2}^{D}\cdot \mathbf{1}_{\mathrm{ran}({\ell})\cap \mathcal{C}^{D}_{A}=\emptyset}$, consisting of loops that are not used in the construction of $\mathcal{C}^{D}_{A}$, has the same distribution as ${\mathcal{L}}_{1/2}^{D\cup F}$. This is commonly known as the ``restriction property'' of the loop soup. (As a sidenote, when the superscript $D$ is $\emptyset$, it may be omitted. The same convention applies to notations introduced later.)

     \smallskip
     
    \noindent \textbf{Lupu's Isomorphism theorem.}  \cite[Proposition 2.1]{lupu2016loop} shows that for any $D\subset \widetilde{\mathbb{Z}}^d$, there exist a coupling (simply denote by $\mathbb P^D$) between ${\mathcal{L}}_{1/2}^{D}$ and ${\varphi}_\cdot\sim \mathbb{P}^D$ satisfying the following properties:
   \begin{enumerate}

   	\item[(i)]  For any $v\in \widetilde{\mathbb{Z}}^d\setminus D$, the total local time at $v$ of loops in ${\mathcal{L}}_{1/2}^{D}$, denoted by $\widehat{\mathcal{L}}_{1/2}^{D,v}$, equals to $\frac{1}{2}{\varphi}_v^2$;

   	\item[(ii)]   Each sign cluster of ${\varphi}_\cdot$ is exactly a loop cluster of ${\mathcal{L}}_{1/2}^{D}$.

   \item[(iii)] On each loop cluster of ${\mathcal{L}}_{1/2}^{D}$, the sign of ${\varphi}_\cdot$ is independently and uniformly chosen from $\{+,-\}$.

   \end{enumerate}
   As a useful corollary of this isomorphism theorem, for any $A,A'\subset  \widetilde{\mathbb{Z}}^d$, we have
\begin{equation}\label{eq:iso ineq}
    \mathbb{P}\big(A\xleftrightarrow{\ge 0} A' \big)\le \mathbb{P}\big(A\longleftrightarrows  A' \big)\le 2\mathbb{P}\big(A\xleftrightarrow{\ge 0} A' \big).
\end{equation}

\smallskip
\noindent\textbf{Nonnegative boundary values and excursion soups.}
The preceding coupling extends to nonnegative boundary data by adding
boundary excursions; see the excursion formulation in
\cite[Section 1]{Werner2025switching} and
\cite[Lemma 2.2 and the preceding general-graph discussion]{BiGaoNolinQian2025}.
We state the version with an absorbing obstacle.

\begin{prop}\label{prop:positive-excursion-coupling}
Let $F$ be a compact boundary set, let $D$ be an additional closed
absorbing set, and prescribe nonnegative values $b(a)$ on
$\partial F\setminus D$, with finite nonzero support, and zero values
on $D$. Let $h(z)=\sum_{a\in \partial F\setminus D} b(a)h_F^D(z,a)$.
Independently sample $\mathcal L_{1/2}^{F\cup D}$ and a Poisson process
$\mathcal E_b^{F,D}$ of oriented boundary excursions with intensity
\begin{equation}\label{eq:positive-excursion-intensity}
 \frac12\sum_{a,a'\in\partial F\setminus D}
          b(a)b(a')\,\mathbf n^D_{F;a,a'}.
\end{equation}
There is a coupling with the GFF of mean $h$ and covariance $G_{F\cup D}$
such that their combined occupation field equals $\varphi^2/2$.
Components containing an excursion have positive sign; the remaining
components have independent fair signs. The components agree with the
sign clusters of the field. The same statement holds conditionally on
an explored local set and its nonnegative boundary values.
\end{prop}

\subsection{The BK inequality}\label{subsec:BK}
We recall the BK-type inequality for loop clusters from \cite[Lemma~2.15]{DingCai2026quasi}, which is the loop-soup analogue of the van den Berg--Kesten inequality \cite{vanDenBergKesten1985} for increasing events.

For the killed loop soup \(\mathcal L_{1/2}^D\), distinguish three types:
\begin{itemize} 
\item a \emph{fundamental loop}, i.e. a loop intersecting at least two points of \(\mathbb Z^d\); \item a \emph{point loop}, i.e. a loop intersecting exactly one point of \(\mathbb Z^d\); 

\item an \emph{edge loop}, i.e. a loop contained in a single interval \(I_e\), \(e\in\mathbb L^d\).
\end{itemize}
Glued loops group loops of the same type and support. The notation
\(\mathcal A_1\circ\cdots\circ\mathcal A_j\) means that each event has
a witness from its own collection of glued loops, with these collections
pairwise disjoint.
The ranges of the glued loops may intersect. A connecting event has
the form \(\mathcal A=\{A_1\overset{(D)}{\longleftrightarrows}A_2\}\)
for \(A_1,A_2\subset\widetilde{\mathbb Z}^d\setminus D\).
\begin{lemma}[BK inequality] \label{lem:BKR} 
If \(\mathcal A_1,\ldots,\mathcal A_j\), \(j\ge2\), are connecting events, then 
\begin{equation}\label{eq:BKR} \mathbb P\big( \mathcal A_1\circ\mathcal A_2\circ\cdots\circ\mathcal A_j \big) \le \prod_{i=1}^j \mathbb P(\mathcal A_i). \end{equation}
\end{lemma}

We also write \(\circ_{\mathrm L}\) for disjoint occurrence with
disjoint families of individual loops. For increasing events with
finite loop witnesses, the
Poisson BK inequality \cite{vanDenBerg1996Poisson} bounds this
probability by the product of the separate probabilities. Exhaust the
loop space by finite-intensity sets to pass to the full soup.

\subsection{Random interlacements and Sznitman's isomorphism theorem}\label{subsec:RI}
The model of random interlacements (denoted by $\mathcal{I}^u$, where $u>0$ represents the intensity of $\mathcal{I}^u$) was first introduced in \cite{sznitman2010vacant} as a Poisson point process composed of double-infinite trajectories of simple random walks on $\widetilde{\mathbb{Z}}^d$ for $d\ge 3$. Referring to \cite{lupu2016loop}, random interlacements can be generalized to the metric graph $\widetilde{\mathbb{Z}}^d$ by replacing simple random walks on $\widetilde{\mathbb{Z}}^d$ with Brownian motions on $\widetilde{\mathbb{Z}}^d$. We denote this generalized model by ${\mathcal{I}}^u$, with the corresponding law $\mathbb P_u$. Next, we list some basic properties of ${\mathcal{I}}^u$ as follows.

\begin{enumerate}
    \item For any $u>0$, ${\mathcal{I}}^u$ percolates $\mathbb P_u$-almost surely. Moreover, the union of ranges of all trajectories in ${\mathcal{I}}^u$ (denoted by $\mathrm{range}({\mathcal{I}}^u)$) is connected.

    \item For any $u>0$ and $D\subset\widetilde{\mathbb{Z}}^d$, one has
    \begin{equation}\label{eq:2.28}
        \mathbb{P}_u\big(D\cap\mathrm{range}({\mathcal{I}}^u)=\varnothing\big)=e^{-u\cdot\mathrm{cap}(D)}.
    \end{equation}
\end{enumerate}

For any $v \in \widetilde{\mathbb{Z}}^d$, we denote by $\widehat{\mathcal{I}}^u_v$ the total local time at $v$ of trajectories in ${\mathcal{I}}^u$. 

\begin{prop}[{\cite[Propositions 2.1,  6.3]{lupu2016loop}}]\label{prop:Lupuisomorphism}
    For any $h<0$, set $u=h^2/2$. There exists a coupling $\mathbb{Q}_h$ between ${\mathcal{I}}^u$, ${\mathcal{L}}_{1/2}$ and $\{{\varphi}_v\}_{v \in \widetilde{\mathbb{Z}}^d}$ (where ${\mathcal{I}}^u$ and ${\mathcal{L}}_{1/2}$ are independent) such that $\mathbb Q_h$-a.s.,
\begin{equation}\label{eq:2.30}
\widehat{\mathcal{L}}^v_{1/2} + \widehat{\mathcal{I}}_v^{\frac{1}{2}h^2} = \frac{1}{2} ({\varphi}_v - h)^2, \quad \forall v \in \widetilde{\mathbb{Z}}^d.
\end{equation}
Under this coupling, $\mathbb Q_h$-a.s.,
\begin{equation}\label{eq:coupling}
\begin{split}
&\mbox{$\mathcal{C}_\infty^{[h]}$, the infinite cluster consisting of loops in ${\mathcal{L}}_{1/2}$ and trajectories in ${\mathcal{I}}^{\frac{1}{2}h^2}$}\\
&\mbox{is exactly the unique infinite cluster of ${E}^{\geq h}$}.   
\end{split}
\end{equation}
\end{prop}
At $h=0$, we use the critical loop-soup coupling without interlacements; its clusters are finite almost surely. With this in mind, from now on we abbreviate $\overset{\mathcal L_{1/2}\cup\mathcal I^{h^2/2}}{\longleftrightarrow}$ as $\stackrel{[h]}\longleftrightarrow$ for simplicity. 
\subsection{The incipient infinite cluster}\label{subsec:IIC}
Without loss of generality, we only state the constructions and properties of the incipient infinite cluster (IIC) rooted at the origin. Referring to \cite{CaiDing2024incipient}, for metric-graph GFF there are four types of schemes to construct the IIC:
\begin{align}
    &\mathbb P_{d,\,\mathrm{IIC}}^{(1)}(\cdot):=\lim_{\substack{\|z\|\to\infty\\z\in\mathbb Z^d}}\mathbb P(\cdot\mid0\xleftrightarrow{\ge0} z).\label{eq:IIC 1}\\
    &\mathbb P_{d,\,\mathrm{IIC}}^{(2)}(\cdot):=\lim_{N\to \infty}\mathbb P(\cdot\,|\,\,0\xleftrightarrow{\ge 0} \partial \mathbf B(N)).\label{eq:IIC 2}\\
    &\mathbb P_{d,\,\mathrm{IIC}}^{(3)}(\cdot):=\lim_{h\uparrow 0}\mathbb P(\cdot\,|\,0\xleftrightarrow{\ge h}\infty).\label{eq:IIC 3}\\
    &\mathbb P_{d,\,\mathrm{IIC}}^{(4)}(\cdot):=\lim_{T\to \infty}\mathbb P(\cdot\,|\,\mathrm{cap}(\mathcal C^+_0)\ge T).\label{eq:IIC 4}
\end{align}
In \cite{CaiDing2024incipient}, it was proved that all four limiting measures exist and are equivalent for GFF level-sets. 
\begin{theorem}[{\cite[Theorem 1.1]{CaiDing2024incipient}}]\label{thm:4 IIC}
    For any $d\ge 3$ with $d\ne 6$, the limiting measures in \eqref{eq:IIC 1}, \eqref{eq:IIC 2}, \eqref{eq:IIC 3} and \eqref{eq:IIC 4} exist and are equivalent. Moreover, under this limiting measure, denoted by $\mathbb P_{d,\,\mathrm{IIC}}(\cdot)$, the incipient infinite cluster $\mathcal C_{\infty}$ is almost surely infinite and one-ended (i.e., for all $N>0$, $\mathcal C_{\infty}\setminus \mathbf B(N)$ contains a unique infinite cluster).
\end{theorem}

Definition 3.1 and Proposition 3.2 of \cite{CaiDing2024incipient} are stated in a more general form allowing additional local-time constraints. Here we only need their special case involving finitely many connectivity constraints, which we record below.

\begin{prop}[{\cite[Proposition 3.2]{CaiDing2024incipient}}]\label{prop:IIC}
    Let \(d\ge3\) with \(d\ne6\), and let
    \(\mathcal A_h=\bigcap_{i=1}^l\{u_i\stackrel{[h]}{\longleftrightarrow}v_i\}\)
    for finitely many pairs \(u_i,v_i\in\widetilde{\mathbb Z}^d\).
    There exists \(c=c(d,\{u_i,v_i\}_{1\le i\le l})>0\) such that:
    \begin{enumerate}[label=(\arabic*)]
    \item \(\{\mathbb Q_h(\mathcal A_h\mid0\stackrel{[h]}{\longleftrightarrow}z)\}_{-c\le h\le0}\)
    converges uniformly as \(\|z\|\to\infty\) along \(z\in\mathbb Z^d\).

    \item $\{\mathbb Q_h(\mathcal A_h\,|\,0\stackrel{[h]}\longleftrightarrow \partial \mathbf B(N))\}_{-c\le h\le0}$ uniformly converges as $N\to\infty$.
\end{enumerate}
\end{prop}

We use the IIC two-point bound \eqref{eq:IICtwopoint} in the following
consequence of Proposition~\ref{prop:IIC}.

\begin{corollary}\label{cor:lattice-IIC-three-point}
Let $d\geq3$, $d\neq6$. For lattice vertices $u,v$,
\begin{equation}\label{eq:lattice-IIC-three-point}
 \lim_{\substack{\|w\|\to\infty\\w\in\mathbb Z^d}}
 \frac{\mathbb P(w\xleftrightarrow{\ge0}u,\,
                  w\xleftrightarrow{\ge0}v)}
      {\mathbb P(w\xleftrightarrow{\ge0} u)}
 =\mathbb P^u_{d,\,\mathrm{IIC}}(v\in\mathcal C_\infty(u))
 \leq C(1+\|u-v\|)^{-\alpha_d}.
\end{equation}
The constant is independent of $u,v$.
\end{corollary}
\begin{proof}
The numerator is
$\mathbb P(u\xleftrightarrow{\ge0}w)\,
\mathbb P(u\xleftrightarrow{\ge0}v\mid
u\xleftrightarrow{\ge0}w)$.
The first factor cancels with the denominator. Proposition~\ref{prop:IIC} gives convergence of
the finite-connectivity conditional probability; independent cluster
signs allow its sign-free formulation. Apply the IIC two-point bound
above. For $u=v$, the limit is one and the same bound holds.
\end{proof}

\subsection{Bessel--Riesz capacity}\label{subsec:BRcapacity}
In this subsection, we introduce a special type of the Bessel--Riesz capacity, denoted  $\mathrm{Cap}_{\kappa}(\cdot)$, through its variational characterization. We use the bounded continuous kernel $(1+\|x-y\|)^{-\kappa}$ with $\kappa>0$. For a nonempty compact set $A \subset \widetilde{\mathbb Z}^d$, let $\Prob(A)$ be the set of probability measures supported on $A$. For any $\mu,\nu \in \Prob(A)$, define the quadratic form
\[
I(\mu,\nu):=\int_A\int_A(1+\|x-y\|)^{-\kappa}\,\mu(dx)\nu(dy),
\]
%We omit $\kappa$ to simplify the notation. 
and define the energy by $I(\mu):=I(\mu,\mu)$ (For finite $A$, the integral is the usual double sum). Then the $\kappa$-capacity of $A$
is defined by the variational formula
\begin{equation}\label{capk}
\mathrm{Cap}_{\kappa}(A)
:=
\left\{
\inf_{\nu\in \Prob(A)} I(\nu)
\right\}^{-1}.
\end{equation}
Since $A$ is compact, $\Prob(A)$ is weakly compact and $I(\mu)$ is continuous. Therefore, there exists $\mu_A\in \Prob(A)$ that minimizes the energy 
\[
I(\mu_A):=\inf_{\nu\in \Prob(A)} I(\nu)=\mathrm{Cap}_{\kappa}(A)^{-1}.
\]

For any $\mu\in\mathcal P(A),~ x\in A$, define the potential
\[
U_\mu(x):=\int_A(1+\|x-y\|)^{-\kappa}\,\mu(dy).
\]
The following lemma indicates that Bessel--Riesz capacity holds the variational characterization analogous to that of the random walk capacity; see \cite[Lemma 2.3]{feng2024intermediate} for a general version.

\begin{lemma}\label{lem:potential}
    For any finite set $A\subset\widetilde{\mathbb{Z}}^d$ and $x\in A$, 
    \begin{equation}\label{eq:potential}
        U_{\mu_A}(x)\ge I(\mu_A)=\mathrm{Cap}_{\kappa}(A)^{-1}.
    \end{equation}
\end{lemma}

\section{Existence of G-capacity}\label{sec:3}
We prove Theorem~\ref{thm:g-cap}, Proposition~\ref{twosets} and
Theorem~\ref{thm:g-cap-2} first for finite sets. A path from infinity
to a compact target meets its finite external boundary. The replacement of $A$ by $\partial_{\mathrm{ext}}A$
also leaves the RHS of \eqref{eq:gcap form} unchanged, since the corresponding negative hulls have the same equilibrium measure. This reduces
the connection limits to finite sets. Section~\ref{sec:3.3} gives the
corresponding reduction for capacity tails.

\subsection{The Set-to-Point Type}\label{sec:3.1}
The positive-boundary formula \eqref{eq:positive conn} gives a common
proof of Theorem~\ref{thm:g-cap} and Proposition~\ref{twosets} in all
dimensions \(d\ge3\).

Take finite $A,B\subset\widetilde{\mathbb Z}^d$ and write $B_z:=z+B$ for $z\in\mathbb Z^d$ throughout this subsection. Recall the definition of $\mathcal{C}_A^-$ from \eqref{eq:expcluster} and the observation that
%$:=\{v\in\widetilde{\mathbb{Z}}^d:v\overset{\leq0}{\longleftrightarrow}A\}$ denotes the negative cluster that contains $A$ (similarly define . Clearly, one has
$A\subset\mathcal{C}_{A}^{-}\mathrm{~and~}{\varphi}_{v}=0$ for all $v\in(\partial\mathcal{C}_{A}^{-})\setminus A.$ Thus the boundary values of \(\mathcal C_A^{-}\) are
non-negative, and the positive-boundary connection formula \eqref{eq:positive conn}
can be applied after the negative hulls have been explored.

We begin with a topological reduction lemma.

\begin{lemma}\label{lem:neg bdry}
For disjoint compact \(A,B\subset\widetilde{\mathbb Z}^d\), the event
\(\{A\xleftrightarrow{\ge0}B\}\) agrees almost surely with the existence
of a path in \(E^{\ge0}\) with distinct endpoints in
\(\mathcal C_A^-\) and \(\mathcal C_B^-\), respectively.
\end{lemma}
\begin{proof}
Any path joining \(A\) and \(B\) has distinct endpoints in their hulls.
Conversely, consider the endpoint \(x\in\mathcal C_A^-\) of a
nonnegative path with distinct endpoints, and suppose \(x\notin A\).
There is a nonpositive path from \(A\) to \(x\), so \(\varphi_x=0\).
Almost surely the field is nonzero at every lattice vertex, so \(x\)
lies in the interior of a cable. The nonpositive path reaches \(x\)
along one side of the cable. On that side start at a rational cable
coordinate in the segment ending at \(x\), and traverse toward \(x\).
At the first interior zero after any such coordinate, the Brownian
bridge takes both signs arbitrarily close on the forward side.
This holds simultaneously for rational starting coordinates on
all cables and in both orientations. Thus \(x\) is the first zero,
and the other side cannot support an initial nonnegative segment.
The incoming side cannot support one either, since its initial segment
is nonpositive and the bridge is almost surely nowhere constant.
This proves \(x\in A\). The same argument puts the other endpoint in \(B\).
\end{proof}

%Thus, it suffices to compute the probability that  $\mathcal C_A^-$ and $\mathcal C_{B_z}^-$ are connected. For some technical reasons, we need to truncate sets $\mathcal{C}_{A}^{-}$ and $\mathcal{C}_{B_z}^{-}$. 
Recall from the introduction that the error in the two-set estimate
comes from configurations in which a negative hull leaves its box.
For compact \(D\subset\widetilde{\mathbb Z}^d\), \(z\in\mathbb Z^d\),
and \(N\ge1\), write \(D_z=D+z\) and define
\[
    \mathcal E_{D,N}=\{\mathcal C_D^-\subset\mathbf B(N)\},
    \qquad
    \mathcal E_{D,z,N}=\{\mathcal C_{D_z}^-\subset\mathbf B_N(z)\}.
\]

\begin{prop}\label{prop:outbox}
    There exist $C=C(A,B,d)>0$ and $N_0=N_0(A,B)$ and a sequence $\eta_N=\eta_N(A,B)\downarrow0$ such that for all $N\ge N_0+1$, 
    \[
    \limsup_{\|z\| \to \infty} \frac{\mathbb{P}\left(\{A\stackrel{\ge 0}\longleftrightarrow B_z\}\cap ( \mathcal E_{A,N}\cap \mathcal E_{B,z,N})^c\right)}{\mathbb{P}\left(0\stackrel{\ge 0}\longleftrightarrow z\right)}\le C\eta_N.
    \]
\end{prop}
\begin{proof}
Choose $N_0\ge 1$ so that $A,B\subset  \mathbf B(N_0)$ and let $N\ge N_0+1$. If \( \mathcal E_{A,N}^{c}\) occurs, then $A$ is connected to $\partial  \mathbf B(N)$ via a negative path. Hence
\begin{equation}\label{eq:prop 3.2 1}
    \mathbb{P}\left(\{A\stackrel{\ge 0}\longleftrightarrow B_z\}\cap \mathcal E_{A,N}^c\right)\le \mathbb{P}\left(\{A\stackrel{\ge 0}\longleftrightarrow B_z\}\cap\{A\overset{\le0}{\longleftrightarrow}\partial \mathbf B(N)\}\right).
\end{equation}
Since the event $\{A \xleftrightarrow{\ge 0} B_z\}$ is increasing and the event $\{A \xleftrightarrow{\le 0} \partial \mathbf B(N)\}$ is decreasing, the FKG inequality gives
\begin{equation}\label{eq:prop 3.2 2}
     \mathbb{P}\left(\{A\stackrel{\ge 0}\longleftrightarrow B_z\}\cap\{A\overset{\le0}{\longleftrightarrow}\partial \mathbf B(N)\}\right)\le\PP\left(A\stackrel{\ge 0}{\longleftrightarrow}B_z\right)\cdot \PP\left(A\stackrel{\le 0}{\longleftrightarrow}\partial \mathbf B(N)\right).
\end{equation}
By the two-point function asymptotics \eqref{eq:killed-two-point}, for sufficiently large $\|z\|$,
\begin{equation}\label{eq:prop 3.2 3}
\PP\left(A\stackrel{\ge 0}{\longleftrightarrow}B_z\right)\le \sum_{x\in A}\sum_{y\in B}\PP\left(x\stackrel{\ge 0}{\longleftrightarrow}y+z\right)\lesssim_{A,B,d}  \PP\left(0\stackrel{\ge 0}{\longleftrightarrow}z\right).
\end{equation}

Set $\eta_N:=\mathbb P(A\xleftrightarrow{\le0}\partial\mathbf B(N))+
\mathbb P(B\xleftrightarrow{\le0}\partial\mathbf B(N)).$ Combining \eqref{eq:prop 3.2 1}, \eqref{eq:prop 3.2 2} and \eqref{eq:prop 3.2 3}, we get that for some $C=C(A,B,d)>0$,
\[
    \limsup_{\|z\| \to \infty} \frac{\mathbb{P}\left(\{A\stackrel{\ge 0}\longleftrightarrow B_z\}\cap  \mathcal E_{A,N}^c\right)}{\mathbb{P}\left(0\stackrel{\ge 0}\longleftrightarrow z\right)}\le C\eta_N.
    \]
    Since critical sign clusters are almost surely bounded in every $d\ge3$ by \cite{lupu2016loop} and $A,B$ are finite, then $\eta_N\downarrow0$.
The same argument gives the identical bound
with $\mathcal  E_{B,z,N}^c$ in place of
\(\mathcal E_{A,N}^{c}\). Taking the union bound proves the proposition.
\end{proof}
It remains to compute the contribution of the event on which $\mathcal C_A^-$ and $\mathcal C_{B_z}^-$ are contained in fixed boxes. %The next proposition is the only part where an explicit computation is needed. 
We now define a key quantity. For any compact $A$, write
\begin{equation}\label{eq:L_A}
L_A:=\sum_{x\in \partial_{\mathrm{ext}} \mathcal{C}_{A}^{-} }e_{\mathcal{C}_{A}^{-}}(x)\,{\varphi}_x.    
\end{equation}
If $A$ is finite, $L_A=\sum_{x\in A}e_{\mathcal C_A^-}(x){\varphi}_x$. As we are going to see in the proof of Theorem \ref{thm:g-cap}, the G-capacity of $A$ is indeed given by a constant multiple of $\mathbb{E}[L_A]$.
\begin{prop}\label{prop:inbox}
For all sufficiently large integer $N$, one has
    \[
    \lim_{\|z\| \to \infty} \frac{\mathbb{P}\left(\{A\stackrel{\ge 0}\longleftrightarrow B_z\}\cap \mathcal  E_{A,N}\cap \mathcal E_{B,z,N}\right)}{\mathbb{P}\left(0\stackrel{\ge 0}\longleftrightarrow z\right)}=2\pi  G(0,0)\cdot\mathbb{E}\Big[L_A\mathbf{1}_{ \mathcal E_{A,N}}\Big]\cdot \mathbb{E}\Big[L_B\mathbf{1}_{\mathcal E_{B,N}}\Big].
    \]
%    where $L_A:=\sum_{x\in \partial_{\mathrm{ext}} \mathcal{C}_{A}^{-} }e_{\mathcal{C}_{A}^{-}}(x)\,{\varphi}_x$, similarly for $L_B$ and $L_{B_z}$.
\end{prop}

\begin{proof}
On the event that the hulls lie in the two separated boxes, a cross-excursion must leave the box containing each of its endpoints, so both endpoints lie on external boundaries. Set $M_z:=\sum_{x\in\partial_{\mathrm{ext}}  \mathcal C_A^{-}}\sum_{y\in\partial_{\mathrm{ext}}  \mathcal C_{B_z}^{-}}K_{ \mathcal C_A^{-}\cup\,\mathcal C_{B_z}^-}(x,y)\,\varphi_x\,\varphi_y$. Recall the $\sigma$-algebra $\mathcal F_{\mathcal{C}_{A}^{-}\cup\,\mathcal C_{B_z}^-}:=\sigma\!\big(\mathcal{C}_{A}^{-}\cup\mathcal C_{B_z}^-,\ (\varphi_x)_{x\in\mathcal{C}_{A}^{-}\cup\,\mathcal C_{B_z}^-}\big).$ Then, $\mathcal  E_{A,N}, \mathcal E_{B,z,N},M_z\in\mathcal F_{\mathcal{C}_{A}^{-}\cup\,\mathcal C_{B_z}^-}$.

For \(\|z\|_\infty>2N\), the two boxes are disjoint, so
\eqref{eq:positive conn neg} applies on
\(\mathcal E_{A,N}\cap\mathcal E_{B,z,N}\) and gives
\begin{equation}\label{eq:cond posi conn}
\mathbb{P}\left(\{A\stackrel{\ge 0}\longleftrightarrow B_z\}\cap  \mathcal E_{A,N}\cap \mathcal E_{B,z,N}\right)=\mathbb{E}\Big[\left( 1-e^{-2M_z}\right)\mathbf{1}_{\mathcal E_{A,N}}\mathbf{1}_{ \mathcal E_{B,z,N}}\Big].
\end{equation}

We shall prove the following two limits:
\begin{equation}\label{eq:Mz square}
    \lim_{\|z\|\to\infty}\|z\|^{d-2}\mathbb{E}\Big[M_z^2\mathbf{1}_{\mathcal E_{A,N}}\mathbf{1}_{\mathcal E_{B,z,N}}\Big]=0.
\end{equation}
\begin{equation}\label{eq:Mz mean}
\lim_{\|z\|\to\infty}\|z\|^{d-2}\mathbb{E}\Big[M_z\mathbf{1}_{\mathcal E_{A,N}}\mathbf{1}_{\mathcal E_{B,z,N}}\Big]=C_1\cdot\mathbb{E}\Big[L_A\mathbf{1}_{\mathcal E_{A,N}}\Big]\cdot \mathbb{E}\Big[L_B\mathbf{1}_{\mathcal E_{B,N}}\Big].
\end{equation}
Indeed, since \(M_z\ge0\), a numerical inequality gives
\[
2M_z-2M_z^2\le 1-e^{-2M_z}\le 2M_z.
\]
Thus \eqref{eq:Mz square} and \eqref{eq:Mz mean} imply
\[
\lim_{\|z\|\to\infty}\|z\|^{d-2}\mathbb{E}\Big[(1-e^{-2M_z})\mathbf{1}_{\mathcal E_{A,N}}\mathbf{1}_{\mathcal E_{B,z,N}}\Big]=2C_1\cdot\mathbb{E}\Big[L_A\mathbf{1}_{\mathcal E_{A,N}}\Big]\cdot \mathbb{E}\Big[L_B\mathbf{1}_{\mathcal E_{B,N}}\Big].
\]
The numerator in \eqref{eq:cond posi conn} therefore has prefactor $2C_1$, and the two-point normalization after \eqref{eq:killed-two-point} has prefactor $C_2=C_1/(\pi G(0,0))$. Their ratio is $2\pi G(0,0)$, as in Proposition~\ref{prop:inbox}.

We first prove \eqref{eq:Mz square}. By Lemma \ref{lem:bdy exc ker}, there exists a constant $M(N)>0$ such that whenever $\|z\|>M(N)$,
\[
K_{ \mathcal C_A^{-}\cup\,\mathcal C_{B_z}^-}(x,y)\mathbf{1}_{\mathcal E_{A,N}}\mathbf{1}_{\mathcal E_{B,z,N}}\le 2C_1\|z\|^{2-d}e_{\mathcal C_A^-}(x)e_{\mathcal C_{B_z}^-}(y).
\]
for all $x\in \mathcal C_A^{-}$ and $y\in \mathcal C_{B_z}^{-}$. Hence on \(\mathcal E_{A,N}\cap\mathcal E_{B,z,N}\), $ M_z\le 2C_1\|z\|^{2-d}L_A L_{B_z}.$ Moreover,
\begin{equation}\label{eq:LA bound}
L_A\mathbf{1}_{\mathcal E_{A,N}}=\sum_{x\in A}e_{\mathcal C_A^-}(x){\varphi}_x\mathbf{1}_{\mathcal E_{A,N}}\le |A|\sup_{x\in \mathbf B(N)} |\varphi_x|.
\end{equation}
and the analogous bound holds for \(L_{B_z}\). Therefore, by Cauchy--Schwarz inequality,
\begin{align}
    \mathbb{E}\Big[
M_z^2 \mathbf{1}_{\mathcal E_{A,N}}\mathbf{1}_{\mathcal E_{B,z,N}}
\Big]
&\leq 
4C_1^2 \|z\|^{4-2d}
\mathbb{E}\!\left[
L_A^2 L_{B_z}^2
\mathbf{1}_{\mathcal E_{A,N}}\mathbf{1}_{\mathcal E_{B,z,N}}
\right]  \notag\\
&\leq 
4C_1^2 |A|^2 |B|^2 \|z\|^{4-2d}
\mathbb{E}\Big[
\sup_{x\in \mathbf B(N)} |\varphi_x|^2
\sup_{y\in \mathbf B_N(z)} |\varphi_y|^2
\Big] \notag\\
&\leq 
4C_1^2 |A|^2 |B|^2 \|z\|^{4-2d}
\mathbb{E}\Big[\sup_{x\in \mathbf B(N)} |\varphi_x|^4\Big]^{\frac{1}{2}}\cdot\mathbb{E}\Big[\sup_{y\in \mathbf B_N(z)} |\varphi_y|^4\Big]^{\frac{1}{2}}. \notag\\
&=
4C_1^2 |A|^2 |B|^2 \|z\|^{4-2d}
\mathbb{E}\Big[
\sup_{x\in \mathbf B(N)} |\varphi_x|^4
\Big].\notag
\end{align}
which implies \eqref{eq:Mz square} since $d\ge 3$ and $\mathbb E\!\left[
\sup_{x\in \mathbf B(N)} |\varphi_x|^4
\right]<\infty$.

It remains to prove \eqref{eq:Mz mean}. Using Lemma \ref{lem:bdy exc ker} once more, for any $\varepsilon>0$, there exists $M(N,\varepsilon)>0$ such that whenever $\|z\|\ge M(N,\varepsilon)$, on \(\mathcal E_{A,N}\cap\mathcal E_{B,z,N}\),
\[
(C_1-\varepsilon)L_AL_{B_z}\le\|z\|^{d-2}M_z\le (C_1+\varepsilon)L_AL_{B_z}.
\]
Thus it is enough to show
\begin{equation}\label{eq:LALB}
\lim_{\|z\|\to\infty}
\mathbb E\Big[L_A L_{B_z}1_{\mathcal E_{A,N}}1_{\mathcal E_{B,z,N}}\Big]
=
\mathbb E\Big[L_A1_{\mathcal E_{A,N}}\Big]
\cdot \mathbb E\Big[L_B1_{\mathcal E_{B,N}}\Big].
\end{equation}
We shall use the following standard consequence of Gebelein's inequality for Gaussian Hilbert spaces (see more details in \cite{nourdin2019berry}).
\begin{prop}[{\cite[Theorem 6]{nourdin2019berry}}]\label{prop:Gebelein's inequality}
If \(X\in L^2(\sigma(\mathcal H_1))\) and
\(Y\in L^2(\sigma(\mathcal H_2))\), where
\(\mathcal H_1,\mathcal H_2\) are Gaussian Hilbert spaces, then
\[
        |\operatorname{Cov}(X,Y)|
        \le
        \rho(\mathcal H_1,\mathcal H_2)
        \sqrt{\operatorname{Var}(X)\operatorname{Var}(Y)},
\]
where \(\rho(\mathcal H_1,\mathcal H_2)\) is the maximal correlation
between the two Gaussian Hilbert spaces. Explicitly, it is the supremum of $|\mathbb E[UV]|$ over $U\in\mathcal H_1$ and $V\in\mathcal H_2$ with $\mathbb E[U^2]=\mathbb E[V^2]=1$.
\end{prop}
We now prove \eqref{eq:LALB}. Set $X_N:=L_A\mathbf 1_{\mathcal E_{A,N}},Y_{N,z}:=L_{B_z}\mathbf 1_{\mathcal E_{B,z,N}}.$ On \(\mathcal E_{A,N}\), the negative hull \(\mathcal C_A^{-}\) is determined by $\mathcal F_{\mathbf B(N)}$. Hence $X_N$ is $\mathcal F_{\mathbf B(N)}$-measurable, and similarly $Y_{N,z}$ is $\mathcal F_{\mathbf B_N(z)}$-measurable. By \eqref{eq:LA bound} and its analogue for $Y_{N,z}$, both random variables are square-integrable.

Let $\mathcal H_N$ and $\mathcal H_{N,z}$ be the Gaussian Hilbert
spaces generated by $\mathcal F_{\mathbf B(N)}$ and $\mathcal F_{\mathbf B_N(z)}$ respectively. Set $V_N:=\mathbf B(N)\cap\mathbb Z^d.$ By the construction of the metric-graph GFF in Section~\ref{subsec:GFF}, once the values at the lattice points are fixed, the remaining fields on the edges are independent Brownian bridges. Hence, for two disjoint boxes,
these bridge parts do not contribute to the correlation between
$\mathcal H_N$ and $\mathcal H_{N,z}$, and it suffices to consider the
Gaussian families \(\{\varphi_u\}_{u\in V_N}\) and
\(\{\varphi_{v+z}\}_{v\in V_N}\).

Let $\Sigma_N=(G(u,v))_{u,v\in V_N}$ and set $c_N=\lambda_{\min}(\Sigma_N)/|V_N|>0$. The Rayleigh bound and Cauchy--Schwarz give, for every real family $\{a_u\}_{u\in V_N}$,
\[
\operatorname{Var}\left(\sum_{u\in V_N}a_u\varphi_u\right)
\geq
c_N\left(\sum_{u\in V_N}|a_u|\right)^2.
\]
Therefore, by \eqref{eq:green}
\[
\rho(\mathcal H_N,\mathcal H_{N,z})
\leq
c_N^{-1}\max_{u,v\in V_N}|G(u,v+z)|
\to 0,\qquad \|z\|\to\infty.
\]

Hence, applying Proposition \ref{prop:Gebelein's inequality} for $X_N$ and $Y_{N,z}$, we complete the proof by stationarity.
\end{proof} 
 
We can now conclude the proof of Theorem \ref{thm:g-cap} and Proposition \ref{twosets}.
\begin{proof}[Proof of Theorem \ref{thm:g-cap} and Proposition \ref{twosets}]
    By Propositions \ref{prop:outbox} and \ref{prop:inbox}, for all $N\ge N_0+1$,
    \[
    \liminf_{\|z\|\to \infty}\frac{\mathbb{P}\left(A\overset{\ge 0}\longleftrightarrow B_z\right)}{\mathbb{P}\left(0\overset{\ge 0}\longleftrightarrow z\right)}\ge2\pi  G(0,0)\cdot\mathbb{E}\Big[L_A\mathbf{1}_{\mathcal E_{A,N}}\Big]\cdot\mathbb{E}\Big[L_B\mathbf{1}_{\mathcal E_{B,N}}\Big].
    \]
    \[
    \limsup_{\|z\|\to \infty}\frac{\mathbb{P}\left(A\overset{\ge 0}\longleftrightarrow B_z\right)}{\mathbb{P}\left(0\overset{\ge 0}\longleftrightarrow z\right)}\le2\pi  G(0,0)\cdot\mathbb{E}\Big[L_A\mathbf{1}_{\mathcal E_{A,N}}\Big]\cdot\mathbb{E}\Big[L_B\mathbf{1}_{\mathcal E_{B,N}}\Big]+C\eta_N.
    \]
    Both negative hulls are almost surely bounded. By monotone convergence,
    the two expectations containing the box indicators converge to
    \(\mathbb E[L_A]\) and \(\mathbb E[L_B]\), respectively. Thus
    \begin{equation}
        \lim_{\|z\|\to \infty}\frac{\mathbb{P}\left(A\overset{\ge 0}\longleftrightarrow B_z\right)}{\mathbb{P}\left(0\overset{\ge 0}\longleftrightarrow z\right)}=2\pi  G(0,0)\cdot\mathbb{E}[L_A]\cdot\mathbb{E}[L_B].
        \label{main}
    \end{equation}
    Taking both $A=B=\{0\}$ gives  
    \begin{equation}\label{eq:onepoint}
    \mathbb E[L_{\{0\}}]=\frac1{G(0,0)}\mathbb E\Big[{\varphi}_{0}\mathbf1_{{\varphi}_0\ge 0}\Big]=\frac{1}{\sqrt{2\pi  G(0,0)}}.    
    \end{equation}
    Plugging \eqref{eq:onepoint} back to \eqref{main} and taking $B=\{0\}$ give \eqref{eq:gcap form}, which in turn yields Proposition \ref{twosets} for general compact $A$ and $B$.%we complete the proof of Theorem \ref{thm:g-cap}. Moreover, we can compute $\mathbb E[L_{\{0\}}]$ explicitly by

    The same argument applies when the distant source $z$ is an arbitrary point of $\widetilde{\mathbb Z}^d$. Indeed, the asymptotic independence \eqref{eq:LALB} is valid for any position of $z$ within an edge, and the resulting local factor cancels after normalization by $\mathbb{P}\left(0\overset{\ge 0}\longleftrightarrow z\right)$. More precisely, note that
    \[
    \mathbb E[L_{\{z\}}]=\frac1{G(z,z)}\mathbb E\Big[{\varphi}_{z}\mathbf1_{{\varphi}_z\ge 0}\Big]=\frac{1}{\sqrt{2\pi  G(z,z)}}.  
    \]
    Combining with \eqref{eq:killed-two-point}, the local factor involving $G(z,z)$ cancels.
    Hence \eqref{eq:g-cap} holds for arbitrary $z\in\widetilde{\mathbb Z}^d$, and we complete the proof of Theorem \ref{thm:g-cap}.
\end{proof}

\begin{remark}\label{rem:naiveupperbound}
    We can establish a naive upper bound for the G-capacity
    \begin{equation}\label{eq:gcapnaive}
       \mathrm{Gcap}(A) \lesssim \mathrm{cap}(A) 
    \end{equation}
     as a direct corollary of \eqref{eq:gcap form}, although it is usually much weaker than the upper bound in \eqref{eq:cap_chain}. Indeed, by the definition of \( {\mathcal{C}}_{A}^{-} \) \eqref{eq:expcluster}, ${\varphi}_x=0$ for $x\in \partial\mathcal C_A^{-}\setminus A$. By \eqref{eq:equil addi}, the equilibrium measure satisfies $e_{{\mathcal{C}}_{A}^{-}}(x)\le e_A (x)$. Hence,
\[
\sum_{x\in {\partial_{\mathrm{ext}}}{\mathcal{C}}_{A}^{-}}
e_{{\mathcal{C}}_{A}^{-}}(x)\,
\varphi_x\,
=\sum_{x\in A\cap{\partial_{\mathrm{ext}}}{\mathcal{C}}_{A}^{-}}
e_{{\mathcal{C}}_{A}^{-}}(x)\,
\varphi_x\,
\le \sum_{x\in A}
e_A(x)\,
\varphi_x\,\mathbf 1_{\{\varphi_x\ge 0\}}.
\]
The claim \eqref{eq:gcapnaive} follows by taking expectations on both sides.
\end{remark}

\subsection{A quick proof using IIC for \texorpdfstring{\(d\ne6\)}{d other than 6}}\label{sec:quickIIC}
For \(d\ne6\), inclusion--exclusion and the IIC limits in
Section~\ref{subsec:IIC} give the first two equalities in
\eqref{eq:g-cap-2}.

First take \(A=\{a_1,\ldots,a_n\}\subset\mathbb Z^d\).
Write \(\cdot\longleftrightarrow\square\) for the connection at level
zero to a lattice vertex \(z\) or to \(\partial\mathbf B(N)\), or for
the connection at level \(h<0\) to infinity. The corresponding
\(\lim_\square\) takes \(\|z\|\to\infty\) along lattice vertices,
\(N\to\infty\), or \(h\uparrow0\).
\begin{proof}[Proof of the first two equalities in \eqref{eq:g-cap-2}]
    By inclusion-exclusion principle,
\[
\mathbb{P}\left(A\longleftrightarrow \square\right)=\sum_{\emptyset \ne S\subset\{1,2,\cdots,n\}}(-1)^{|S|+1}\mathbb{P}\left(a_i \longleftrightarrow \square,\,\forall i\in S\right).
\]
Thus, for each nonempty \(S\subset\{1,\ldots,n\}\), it suffices to show that
\begin{equation}\label{eq:exist equi}
\lim_{\square} \frac{\mathbb{P}\left(a_i \longleftrightarrow \square,~\forall ~i\in S\right)}{\mathbb{P}\left(0 \longleftrightarrow \square\right)} ~~\text{exist and are equivalent}.
\end{equation}

Let $a_S$ be any fixed point in $\{a_i:i\in S\}$, and define the connecting event 
\begin{equation}\label{eq:Hh}
    \mathcal H_h:=\bigcap_{i\in S}\{a_i\overset{[h]}{\longleftrightarrow}a_S\}.
\end{equation}
We first consider the set-to-point type. Noting that the event in the numerator of \eqref{eq:exist equi} can be written as
\[
\left\{
        a_i \stackrel{\ge 0}{\longleftrightarrow} z,\ \forall i\in S
    \right\}
    =
    \left\{
        a_S \stackrel{\ge 0}{\longleftrightarrow} z
    \right\}
    \cap
    \mathcal H_0 .\qquad\mathbb P\text{-a.s.}
\]
Noting that \eqref{eq:killed-two-point} implies $\mathbb P\left(a_{S}\overset{\ge 0}{\longleftrightarrow} z\right)\sim \mathbb P\left(0\overset{\ge 0}{\longleftrightarrow} z\right)$ as $\|z\|\to \infty$. Therefore,
\begin{align}\label{eq:Theta_S}
\lim_{\|z\| \to \infty} \frac{\mathbb{P}\left(a_i \stackrel{\ge 0}{\longleftrightarrow} z,\ \forall i\in S\right)}{\mathbb{P}\left(0\overset{\ge 0}{\longleftrightarrow} z\right)}&=\lim_{\|z\| \to \infty}\mathbb P\left(
        \mathcal H_0
        \,\middle|\,
        a_S \stackrel{\ge 0}{\longleftrightarrow} z
    \right)\notag\\
    &\overset{(*)}{=}\lim_{\|z\| \to \infty}\mathbb P\left(
        \mathcal H_0
        \,\middle|\,
        a_S \stackrel{[0]}{\longleftrightarrow} z
    \right)=:\Theta_S.
\end{align}
The equation $(*)$ holds thanks to the equivalence of $\stackrel{[0]}{\longleftrightarrow}$ and ${\longleftrightarrows}$ and the isomorphism theorem. Applying Proposition \ref{prop:IIC} to $\mathcal H_0$  yields the existence of last limit, which we denote by $\Theta_S$.
 
We next treat the supercritical type. By Sznitman's isomorphism theorem \eqref{eq:coupling}, one can replace $\stackrel{\ge h}{\longleftrightarrow}\infty$ by $\stackrel{[h]}{\longleftrightarrow}\infty$. Since $E^{\ge h}$ contains a unique infinite cluster almost surely, one has
\[
\left\{
        a_i \stackrel{[h]}{\longleftrightarrow} \infty,\ \forall i\in S
    \right\}
    =
    \left\{
        a_S \stackrel{[h]}{\longleftrightarrow} \infty
    \right\}
    \cap\mathcal H_h.\qquad \mathbb Q_h\text{-a.s.}
\]
By translation invariance, $\mathbb P\left(
        a_S \stackrel{\ge h}{\longleftrightarrow} \infty
    \right)
    =
    \mathbb P\left(
        0 \stackrel{\ge h}{\longleftrightarrow} \infty
    \right).$ Hence,
    \[
    \lim_{h\uparrow0}\frac{
        \mathbb P\left(
            a_i \stackrel{\ge h}{\longleftrightarrow} \infty,\ \forall i\in S
        \right)
    }{
        \mathbb P\left(
            0 \stackrel{\ge h}{\longleftrightarrow} \infty
        \right)
    }  =\lim_{h\uparrow0}\frac{
        \mathbb Q_h\left(
            a_i \stackrel{[h]}{\longleftrightarrow} \infty,\ \forall i\in S
        \right)
    }{
        \mathbb Q_h\left(
            a_S \stackrel{[h]}{\longleftrightarrow} \infty
        \right)
    }=\lim_{h\uparrow0}\mathbb Q_h\left(\mathcal H_h
        \,\middle|\,
        a_S \stackrel{[h]}{\longleftrightarrow} \infty\right).
    \]
Applying Proposition \ref{prop:IIC} to $\mathcal H_h$ for $-c<h<0$, the uniform convergence implies
\begin{equation}\label{eq:uniform conv 1}
\lim_{\|z\|\to\infty}\lim_{h\uparrow0}\mathbb Q_h\left(\mathcal H_h
        \,\middle|\,
        a_S \stackrel{[h]}{\longleftrightarrow} z\right)=\lim_{h\uparrow0}\lim_{\|z\|\to\infty}\mathbb Q_h\left(\mathcal H_h
        \,\middle|\,
        a_S \stackrel{[h]}{\longleftrightarrow} z\right).
\end{equation}
For fixed \(z\), the finitely many critical loop clusters containing
\(\{a_i:i\in S\}\cup\{z\}\) have a compact union almost surely. By
\eqref{eq:2.28} the probability that interlacements at level \(h^2/2\)
meet this union tends to zero as \(h\uparrow0\). If they avoid the union,
the finite connection events agree with their critical versions, and the
denominator tends to a positive probability. Thus the left-hand side
of \eqref{eq:uniform conv 1} equals \(\Theta_S\) in \eqref{eq:Theta_S}.
For the right-hand side set \(I_x=\{x\stackrel{[h]}{\longleftrightarrow}\infty\}\)
and fix \(h<0\). If \(a_S\) and \(z\) lie in the same bounded cluster,
its diameter is at least \(\|z-a_S\|\). Hence
\[
\mathbb Q_h\big(\{a_S\stackrel{[h]}\longleftrightarrow z\}\setminus(I_{a_S}\cap I_z)\big)\longrightarrow0,\qquad \|z\|\to\infty.
\]
Since \(\mathcal H_h\cap I_{a_S}=\bigcap_{i\in S}I_{a_i}\),
both \(\mathcal H_h\cap I_{a_S}\) and \(I_z\) are GFF level-set events
by \eqref{eq:coupling}. The spatial mixing property of Gaussian fields
\cite[Proposition~4.1]{random} gives
$$
\mathbb Q_h(F\cap I_{a_S}\cap I_z)
\longrightarrow
\mathbb Q_h(F\cap I_{a_S})\mathbb Q_h(I_0),\qquad \|z\|\to\infty
$$
for \(F=\mathcal H_h\) or the whole space \(\Omega\). Both the numerator and denominator of the conditional probability have a factor $\mathbb Q_h(I_0)>0$ in their limits. The remaining denominator is $\mathbb Q_h(I_{a_S})=\mathbb Q_h(I_0)$ by translation invariance. Cancelling the common factor gives
\[
\lim_{\|z\|\to\infty}\mathbb Q_h(\mathcal H_h\mid a_S\stackrel{[h]}\longleftrightarrow z)
=\mathbb Q_h(\mathcal H_h\mid I_{a_S}).
\]
Combining this identity with \eqref{eq:uniform conv 1} gives
\begin{equation}\label{eq:equi p-t-s}
    \lim_{h\uparrow0}\frac{
        \mathbb P\left(
            a_i \stackrel{\ge h}{\longleftrightarrow} \infty,\ \forall i\in S
        \right)
    }{
        \mathbb P\left(
            0 \stackrel{\ge h}{\longleftrightarrow} \infty
        \right)}=\Theta_S.
\end{equation}

It remains to consider the set-to-boundary type. This case is slightly more delicate, since the event $\left\{
        a_i \stackrel{\ge 0}{\longleftrightarrow} \partial \mathbf B(N),\ \forall i\in S
    \right\}$ does not imply that all points $\{a_i:i\in S\}$ belong to the same non-negative cluster. We therefore introduce the error event
\begin{equation}\label{eq:error event}
    \mathcal R_S(N)
    :=
    \left\{
        a_i \stackrel{\ge 0}{\longleftrightarrow} \partial \mathbf B(N),\ \forall i\in S
    \right\}
    \cap
    \mathcal H_0^c .
\end{equation}
If $\mathcal R_S(N)$ occurs, then there exist $i,j\in S$ such that $a_i$ and $a_j$ are not connected to each other in $E^{\ge 0}$, while both connected to $\partial \mathbf B(N)$. In the loop-soup representation, this implies the disjoint occurrence of two connecting events from $a_i$ and $a_j$ to $\partial \mathbf B(N)$. Therefore, by the BK inequality \eqref{eq:BKR} and isomorphism theorem
\begin{align}
    &\mathbb P(\mathcal R_S(N))
    \le
    \sum_{\substack{i,j\in S\\ i<j}}
    \mathbb P\left(
        \left\{
            a_i {\longleftrightarrows}  \partial \mathbf B(N)
        \right\}
        \circ
        \left\{
            a_j {\longleftrightarrows}  \partial \mathbf B(N)
        \right\}
    \right)                                                  \notag  \\
    \le\;&
    \sum_{\substack{i,j\in S\\ i<j}}
    \mathbb P\left(
        a_i {\longleftrightarrows} \partial \mathbf B(N)
    \right)
    \mathbb P\left(
        a_j {\longleftrightarrows} \partial \mathbf B(N)
    \right)                                                 \overset{\eqref{eq:iso ineq}}{\le}
    4
    \sum_{\substack{i,j\in S\\ i<j}}
    \mathbb P\left(
        a_i \stackrel{\ge 0}{\longleftrightarrow} \partial \mathbf B(N)
    \right)
    \mathbb P\left(
        a_j \stackrel{\ge 0}{\longleftrightarrow} \partial \mathbf B(N)
    \right).\notag
\end{align}
The one-arm estimates in \eqref{eq:one-arm} give
        \begin{equation}\label{eq:error event bound}
            \mathbb P(\mathcal R_S(N))
    =
    o\left(
        \mathbb P\left(
            a_S \stackrel{\ge 0}{\longleftrightarrow} \partial \mathbf B(N)
        \right)
    \right),\qquad N\to\infty.
        \end{equation}
We also need the one-arm probabilities from $a_S$ and $0$ to
$T_N=\partial\mathbf B(N)$ to have ratio tending to one. Fix $R$ with
$a_S\in\mathbf B(R/2)$, and explore $D_N=\mathcal C_{T_N}^-$.
The probability that $D_N$ meets $\mathbf B(R)$ tends to zero at
fixed $R$: such a connection from $T_N$ crosses a fixed lattice box
boundary, and the critical negative clusters through its finitely
many vertices are bounded almost surely. The event that $D_N$ meets
$\mathbf B(R)$ is decreasing in the field. Gaussian FKG therefore
bounds the fraction of either positive one-arm event on this
exceptional event by $\mathbb P(D_N\cap\mathbf B(R)\ne\varnothing)$.

On the complementary event, let $h_D$ be the nonnegative harmonic
extension from $D=D_N$ and $v_x=G_D(x,x)$ for $x=0,a_S$.
Given $\varphi_x=t>0$, \eqref{eq:positive conn} gives conditional
attachment probability $1-\exp(-2t h_D(x)/v_x)$. Indeed the excursion
kernel from $x$ to $y\in\partial D$ is $h_D(x,y)/G_D(x,x)$, by the
Markov decomposition at $x$, with $h_D(x,y)$ the entrance probability
at $y$. A positive connection to $D$ reaches $T_N$ by the same
zero-boundary argument as in Lemma~\ref{lem:neg bdry}.
Since $\varphi_x$ is Gaussian with mean $h_D(x)$ and variance $v_x$,
integration gives $2\Phi(h_D(x)/\sqrt{v_x})-1$, where $\Phi$ is the
standard normal distribution function. The interior gradient estimate
for positive discrete harmonic functions in $\mathbf B(R)$ gives
$h_D(a_S)=(1+O_{a_S}(R^{-1}))h_D(0)$. By the strong Markov property and
\eqref{eq:green}, $v_x=G(0,0)+O(R^{2-d})$ for both lattice vertices.
The function $2\Phi(t)-1$ is increasing and concave for $t\ge0$ and
vanishes at zero, so these relative estimates carry over to the
conditional probabilities. Integrating, then taking $N\to\infty$
followed by $R\to\infty$, proves the ratio claim.

On the event that all $a_i$ with $i\in S$ reach $T_N$, excluding
$\mathcal R_S(N)$ is equivalent to requiring $\mathcal H_0$.
Therefore, using the ratio claim and \eqref{eq:error event bound},
\begin{align*}
&\lim_{N\to\infty}
   \frac{\mathbb P(a_i\xleftrightarrow{\ge0}\partial\mathbf B(N)\text{ for all }i\in S)}
        {\mathbb P(0\xleftrightarrow{\ge0}\partial\mathbf B(N))}\\
&\qquad=\lim_{N\to\infty}\mathbb P(\mathcal H_0\mid
                a_S\xleftrightarrow{\ge0}\partial\mathbf B(N))
        =\lim_{N\to\infty}\mathbb P(\mathcal H_0\mid
                a_S\xleftrightarrow{[0]}\partial\mathbf B(N)).
\end{align*}
The last equality uses independence of the fair sign of the cluster of $a_S$ from the loop soup. The factor $1/2$ cancels when conditioning on its positive sign. For the box conditioning rooted at $a_S$, the annular argument of
\cite[Lemmas~3.6 and~3.7]{CaiDing2024incipient} also applies to the
box centered at the origin. With any fixed number of annuli around $a_S$,
the translated outer boundary lies outside the last annulus for
large $N$, and only the terminal connection uses that target. The
contraction bound is uniform in the terminal connection. Applying
the second uniform convergence in Proposition~\ref{prop:IIC} gives
\begin{equation}\label{eq:uniform conv 2}
    \lim_{N\to\infty}\lim_{h\uparrow0}\mathbb Q_h\left(\mathcal H_h
        \,\middle|\,
        a_S \stackrel{[h]}{\longleftrightarrow} \partial \mathbf B(N)\right)=\lim_{h\uparrow0}\lim_{N\to\infty}\mathbb Q_h\left(\mathcal H_h
        \,\middle|\,
        a_S \stackrel{[h]}{\longleftrightarrow} \partial \mathbf B(N)\right).
\end{equation}
For fixed integer \(N\), the continuity proof above applies after
including the finitely many boundary vertices. For fixed \(h<0\),
the events \(a_S\stackrel{[h]}{\longleftrightarrow}\partial\mathbf B(N)\)
decrease to \(I_{a_S}\). Thus \eqref{eq:uniform conv 2} gives
\begin{equation}\label{eq:equi b-t-s}
    \lim_{N\to\infty}\frac{
        \mathbb P\left(
            a_i \stackrel{\ge 0}{\longleftrightarrow} \partial \mathbf B(N),\ \forall i\in S
        \right)
    }{
        \mathbb P\left(
            0 \stackrel{\ge 0}{\longleftrightarrow} \partial \mathbf B(N)
        \right)}=\lim_{h\uparrow0}\frac{
        \mathbb P\left(
            a_i \stackrel{\ge h}{\longleftrightarrow} \infty,\ \forall i\in S
        \right)
    }{
        \mathbb P\left(
            0 \stackrel{\ge h}{\longleftrightarrow} \infty
        \right)}=\Theta_S.
\end{equation}
For finite \(A\) on the cables, split the connection from each \(a_i\)
according to which lattice endpoint of its cable the path visits.
Inclusion--exclusion over these choices gives terms with lattice
vertices reaching the distant target and finitely many connections
joining the \(a_i\) to those vertices. For a box target, terms with
two distinct clusters reaching the boundary are negligible by
\eqref{eq:error event bound} applied at the lattice endpoints. In the
remaining terms the endpoints belong to a common cluster, and the
extra connections enter Proposition~\ref{prop:IIC} as finite
connectivity constraints. The normalized limits of each term agree
by the same point, box and supercritical arguments. Finally, a compact
target can be replaced by its finite external boundary for these
connections once the point or box is sufficiently distant.
\end{proof}

\subsection{The capacity-tail type}\label{sec:3.3}
In this subsection, we complete the proof of Theorem \ref{thm:g-cap-2} by showing that the capacity-tail type of definition is equivalent to the supercritical type.

\begin{proof}[Proof of the last equality in \eqref{eq:g-cap-2}]

First take \(A=\{a_1,\ldots,a_n\}\) nonempty and finite, and let
\(\mathcal C_i\) be the critical loop cluster containing \(a_i\).
Write \(M_h\) for the number of distinct clusters among the \(\mathcal C_i\)
that meet \(\mathrm{range}(\mathcal I^{h^2/2})\).
By \eqref{eq:coupling}, in the coupled shifted field \(\varphi+h\)
the component containing the interlacements has positive sign. Each
critical loop cluster is bounded almost surely, so
\begin{equation}\label{Mh1}
    \mathbb P(A\xleftrightarrow{\ge-h}\infty)=\mathbb Q_{-h}(M_h\ge1).
\end{equation}

To relate this to the critical capacity, take the critical GFF and its
loop-soup coupling, with interlacements \(\mathcal I^u\) independent
of both, and set
\(L_A(u)=\mathbb P(\mathcal C_A^+\cap\mathrm{range}(\mathcal I^u)\ne\varnothing)\)
under this product law. Given the soup and interlacements, the critical
signs of the \(M_h\) hit clusters are independent and fair. Missing
\(\mathcal C_A^+\) requires all those signs to be negative. The pair
(loop soup, interlacements) has the same marginal law under
\(\mathbb Q_{-h}\), so
\begin{equation}\label{eq:L_A1}
    L_A(h^2/2)=\mathbb E^{\mathbb Q_{-h}}\big[1-2^{-M_h}\big].
\end{equation}
Conditioning instead on \(\mathcal C_A^+\) and using \eqref{eq:2.28}
gives
\begin{equation}\label{eq:L_A2}
    L_A(u)=\mathbb E\big[1-\exp\{-u\,\operatorname{cap}(\mathcal C_A^+)\}\big].
\end{equation}

The next lemma controls the probability that there exist two hitting clusters. For the sake of readability we postpone its proof till the end of this section.
\begin{lemma}\label{lem:notwoclusters}
For any nonempty finite \(A\subset\widetilde{\mathbb Z}^d\),
\begin{equation}\label{eq:sup two clu}
        \mathbb Q_{-h}(M_h\ge2)=o(h),
        \qquad h\downarrow0.
\end{equation}
\end{lemma}

Applying  \eqref{Mh1}, \eqref{eq:L_A1} and \eqref{eq:sup two clu}, we have
\[
        \left|
        L_A(h^2/2)
        -
        \frac12\,
        \mathbb P(A\stackrel{\ge -h}{\longleftrightarrow}\infty)
        \right|
        \le
        \,\mathbb Q_{-h}(M_h\ge2)
        =
        o(h).
\]
For nonempty \(A\), the denominator below is bounded below by the
one-point probability \eqref{supercritical conn} at any \(a_i\in A\).
Dividing gives
\[
        \lim_{h\downarrow0}
        \frac{
        L_A(h^2/2)
        }{
        \mathbb P(A\stackrel{\ge -h}{\longleftrightarrow}\infty)
        }
        =
        \frac12.
\]
Combining with the existence of the supercritical type G-capacity, we obtain that
\begin{equation}\label{L_A}
    \lim_{u\downarrow0}\frac{L_A(u)}{L_{\{0\}}(u)}
        =
        \mathrm{Gcap}(A).
\end{equation}

It remains to pass from the small-$u$ asymptotics of $L_A(u)$ to the
large-$T$ tail asymptotics of $\mathrm{cap}(\mathcal C_A^+)$. We use the following standard Tauberian theorem, namely the Hardy--Littlewood--Karamata Tauberian theorem for Laplace transforms.

\begin{prop}[{\cite[Theorem 1.7.1]{bingham1989regular}}]\label{prop:Karamata}
Let $X$ be a non-negative random variable with the corresponding law $P$ and expectation $E$. Denote $\overline F(T):= P(X>T).$ Let $0<\alpha<1$ and $c>0$. 
Then
\[
    \overline F(T)\sim c\,T^{-\alpha},
    \qquad T\to\infty,
\]
if and only if
\[
    1-E[e^{-uX}]
    =
    u\int_0^\infty e^{-ut}\overline F(t)\,dt
    \sim
    c\,\Gamma(1-\alpha)u^\alpha ,
    \qquad u\downarrow 0 .
\]
\end{prop}
For the cluster of a single point, the capacity-tail
asymptotic is given by \eqref{eq:cap-tail-singleton}:
\[
    \mathbb P\big(\mathrm{cap}(\mathcal C_{\{0\}}^+)\geq T\big)
    \sim
    \kappa T^{-1/2},
    \qquad T\to\infty,\mbox{ for some $\kappa>0$}.
\]
Applying \eqref{eq:L_A2} and Proposition \ref{prop:Karamata} with $X=\mathrm{cap}(\mathcal C_{\{0\}}^+)$ and $\alpha=1/2$ gives
\[
    L_{\{0\}}(u)
    \sim
    \kappa \Gamma(1/2)u^{1/2}
    =
    \kappa\sqrt{\pi}\,u^{1/2},
    \qquad u\downarrow 0 .
\]
Combining with \eqref{L_A}, we get
\[
    L_A(u)
    \sim
    \mathrm{Gcap}(A)\,\kappa\sqrt{\pi}\,u^{1/2},
    \qquad u\downarrow 0 .
\]
Applying Proposition \ref{prop:Karamata} once more, now with
$X=\mathrm{cap}(\mathcal C_A^+)$, yields
\[
    \mathbb P\big(\mathrm{cap}(\mathcal C_A^+)\geq T\big)
    \sim
    \mathrm{Gcap}(A)\,\kappa T^{-1/2},
    \qquad T\to\infty .
\]
Consequently,
\begin{equation}\label{eq:finite set cap tail}
    \lim_{T\to\infty}
    \frac{
        \mathbb P\big(\mathrm{cap}(\mathcal C_A^+)>T\big)
    }{
        \mathbb P\big(\mathrm{cap}(\mathcal C_{\{0\}}^+)>T\big)
    }
    =
    \mathrm{Gcap}(A).
\end{equation}
%which proves the existence of the capacity-tail type G-capacity and its
%equivalence to the previous definitions.

For a general compact set $A$, let $A\subset \mathbf B(N_A)$ and $D=\partial_{\mathrm{ext}}A$. Every positive cluster meeting $A$ but not $D$ is contained in $\mathbf B(N_A)$. Monotonicity and subadditivity of capacity therefore give
\[
0\le\operatorname{cap}(\mathcal C_A^+)-\operatorname{cap}(\mathcal C_D^+)\le\operatorname{cap}(\mathbf B(N_A)).
\]
Since $D$ is finite, \eqref{eq:finite set cap tail} and capacity-tail asymptotics \eqref{eq:cap-tail-singleton} concludes the proof for a compact set $A$.
\end{proof}

\begin{proof}[Proof of Lemma \ref{lem:notwoclusters}]
By definition, $\{M_h\ge 2\}$ implies that for some $i\ne j$, $\mathcal C_i\ne \mathcal C_j$, and the two clusters both intersect $\mathrm{range}({\mathcal I}^{h^2/2})$. Then it suffices to show that, for each $i\ne j$,
\begin{equation}\label{eq:inter double hit}
    \mathbb Q_{-h}\big(
\mathcal C_i\neq \mathcal C_j,\,
\mathcal C_i\cap\mathrm{range}(\mathcal I^{h^2/2})\neq\varnothing,\,
\mathcal C_j\cap\mathrm{range}(\mathcal I^{h^2/2})\neq\varnothing
\big)=o(h).
\end{equation}

We write $X_i:=\operatorname{cap}(\mathcal C_i)$, $X_j:=\operatorname{cap}(\mathcal C_j)$ and $X_{i,j}:=\operatorname{cap}(\mathcal C_i\cup\mathcal C_j)$. Conditioning first on $\mathcal L_{1/2}$, fixing all loop clusters and their capacities, and applying \eqref{eq:2.28} and the inclusion-exclusion formula and averaging,
\begin{align}
&\mathbb Q_{-h}\bigl(\mathcal C_\ell\cap\mathrm{range}(\mathcal I^{h^2/2})
        \ne\varnothing \text{ for }\ell=i,j,\ \mathcal C_i\ne\mathcal C_j\bigr)
\notag\\
&\qquad=\mathbb E^{\mathbb Q_{-h}}\!\left[
   \left(1-e^{-h^2X_i/2}-e^{-h^2X_j/2}+e^{-h^2X_{i,j}/2}\right)
   \mathbf 1_{\{\mathcal C_i\ne\mathcal C_j\}}\right].\notag
\end{align}
By the subadditivity of capacity (see \eqref{eq:cap subadd}), $X_i+X_j-X_{i,j}\le X_i\land X_j$. Therefore,
\begin{align}\label{eq:incl-excl upper}
    1-\exp\Big\{-\frac{h^2}2 X_i\Big\}&-\exp\Big\{-\frac{h^2}2 X_j\Big\}+\exp\Big\{-\frac{h^2}2 X_{i,j}\Big\}\notag\\
    &\le \left(1-\exp\Big\{-\frac{h^2}2 X_i\Big\}\right)\left(1-\exp\Big\{-\frac{h^2}2 X_j\Big\}\right)+1\land\left(\frac{h^2} 2\cdot X_i\land X_j\right).
\end{align}

For the first term, sample two interlacements
\(\mathcal I_{(1)}^{h^2/2},\mathcal I_{(2)}^{h^2/2}\) independently of
each other and of the loop soup. Write \(\mathbb P_h^{i,j}\) for the joint
law. By \eqref{eq:2.28}, conditional on the soup,
\begin{align}\label{eq:double inter}
\mathbb E^{\mathbb Q_{-h}}&\left[\left(1-\exp\{-\frac{h^2}2 X_i\}\right)\left(1-\exp\{-\frac{h^2}2 X_j\}\right)\mathbf 1_{\{\mathcal C_i\ne \mathcal C_j\}}\right]\notag\\
&=\mathbb P_h^{i,j}\left(\mathcal C_i\cap \mathrm{range}(\mathcal I_{(1)}^{h^2/2})\ne \varnothing,\,\mathcal C_j\cap \mathrm{range}(\mathcal I_{(2)}^{h^2/2})\ne \varnothing,\,\mathcal C_i\ne \mathcal C_j\right).
\end{align}
Given the two interlacements, distinct loop clusters certify the two
connection events using disjoint families of loops. Apply the Poisson
BK inequality conditionally. On averaging, the two conditional factors
separate by independence of the interlacements. Then \eqref{eq:coupling}
and \eqref{supercritical conn} give
\begin{align}\label{eq:double super}
\mathbb P_{h}^{i,j}&\left(\{a_i\longleftrightarrows \mathrm{range}(\mathcal I_{(1)}^{h^2/2})\}\circ_{\mathrm L}\{a_j\longleftrightarrows\mathrm{range}(\mathcal I_{(2)}^{h^2/2})\}\right)\notag\\&\le \mathbb P_{h}^{i,j}\left(a_i\longleftrightarrows \mathrm{range}(\mathcal I_{(1)}^{h^2/2})\right)\mathbb P_{h}^{i,j}\left(a_j\longleftrightarrows \mathrm{range}(\mathcal I_{(2)}^{h^2/2})\right)\\&=\mathbb P\left(a_i\stackrel{\ge -h}{\longleftrightarrow}\infty\right)\mathbb P\left(a_j\stackrel{\ge -h}{\longleftrightarrow}\infty\right)\asymp_{a_i,a_j}h^2.\notag
\end{align}
Combining \eqref{eq:double inter} and \eqref{eq:double super} gives
\begin{equation}\label{eq:first term}
    \mathbb E^{\mathbb Q_{-h}}\left[\left(1-\exp\{-\frac{h^2}2 X_i\}\right)\left(1-\exp\{-\frac{h^2}2 X_j\}\right)\mathbf1_{\{\mathcal C_i\ne\mathcal C_j\}}\right]=O(h^2).
\end{equation}

For the second term on the RHS of \eqref{eq:incl-excl upper}, we first show that for any $s,t\ge 1$,
\begin{equation}\label{eq:cap joint tail}
    \mathbb Q_{-h}\left(X_i\ge s,\,X_j\ge t,\,\mathcal C_i\ne \mathcal C_j\right)\lesssim s^{-1/2}t^{-1/2}.
\end{equation}
Indeed, we similarly sample two independent random interlacements $\mathcal I_{(1)}^{1/s}$ and $\mathcal I_{(2)}^{1/t}$, and define the joint law $\mathbb P_{s,t}^{i,j}$, with the corresponding expectation $\mathbb E_{s,t}^{i,j}$. Using \eqref{eq:2.28} we have
\[
\mathbf 1_{\{X_i\ge s\}}\le \frac{e}{e-1}\left(1-\exp\{-\frac 1 s X_i\}\right)=\frac{e}{e-1}\mathbb P_{s,t}^{i,j}\left(\mathcal C_i\cap \mathrm{range}(\mathcal I_{(1)}^{1/s})\ne \varnothing\,\Big|\,\mathcal L_{1/2}\right),
\]
and similarly for \(\mathbf 1_{\{X_j\ge t\}}\). By independence,
\[
    \mathbb Q_{-h}\left(X_i\ge s,\,X_j\ge t,\,\mathcal C_i\ne \mathcal C_j\right)\lesssim \mathbb P_{s,t}^{i,j}\left(\mathcal C_i\cap \mathrm{range}(\mathcal I_{(1)}^{1/s})\ne \varnothing,\,\mathcal C_j\cap \mathrm{range}(\mathcal I_{(2)}^{1/t})\ne \varnothing,\,\mathcal C_i\ne \mathcal C_j\right).
\]
Apply conditional Poisson BK as in \eqref{eq:double super}, now at
intensities \(1/s\) and \(1/t\). The one-point bounds give the factors
\(s^{-1/2}\) and \(t^{-1/2}\) in \eqref{eq:cap joint tail}. Thus,
\begin{align}\label{eq:second term}
    \mathbb E^{\mathbb Q_{-h}}\Big[\big[1\land(\frac{h^2} 2\cdot X_i\land X_j)\big]\mathbf 1_{\{\mathcal C_i\ne\mathcal C_j\}}\Big]=\frac{h^2} 2\int_{0}^{2/h^2}\mathbb Q_{-h}\left(X_i\ge t,\,X_j\ge t,\,\mathcal C_i\ne \mathcal C_j\right)dt\notag\\
    \lesssim h^2\left(1+\int_{1}^{2/h^2}\frac{dt}{t}\right)\lesssim h^2\log\left(\frac 1 h\right).
\end{align}
Combining \eqref{eq:incl-excl upper}, \eqref{eq:first term} and \eqref{eq:second term}, we conclude the proof. \end{proof}
\section{Three-point upper bound and overlap estimates}\label{sec:4}
Throughout this section, $d\ge3$, $d\ne6$, and all
comparison constants depend only on $d$. Recall that
$\alpha_d=(d-2)/2$ for $3\le d\le5$ and $\alpha_d=d-4$ for $d\ge7$. For compact $A,B$, inclusion--exclusion and \eqref{eq:g-cap} give
\begin{equation}\label{eq:deficit}
 \mathrm{Gcap}(A)+\mathrm{Gcap}(B)-\mathrm{Gcap}(A\cup B)
 =\lim_{\|w\|\to\infty}
 \frac{\mathbb P(w\xleftrightarrow{\ge0}A,
                 w\xleftrightarrow{\ge0}B)}
      {\mathbb P(w\xleftrightarrow{\ge0}0)}.
\end{equation}
Both connections in the numerator belong to the positive cluster of $w$.
 We first establish the three-point upper bound, and
then prove overlap estimates in dimensions $3\le d\le5$
and \(d\ge7\) separately. The three-point estimate controls the bad events
in Proposition~\ref{prop:G almost full} and the second moment for the
lower bound of Theorem~\ref{thm:cap_chain}. The overlap estimates are
used in its upper bound.

\subsection{Three-point upper bounds}\label{subsec:three-point}
Set $\gamma_d=1$ for $3\le d\le5$ and $\gamma_d=d/2$ for $d\ge7$.

\begin{prop}\label{prop:three-point}
Let $d\ge3$, $d\ne6$. For every nonempty compact
$A\subset\widetilde{\mathbb Z}^d$, put $R=1+\diam(A)+\dist(0,A)$.
There exists $C=C(d)>0$ such that, whenever
\begin{equation}\label{eq:separationassumption}
 \|z\|\ge CR^{\gamma_d},\qquad
 \|w\|\ge C\|z\|^{1\vee\bigl[(d-4)/2\bigr]},
\end{equation}
one has
\[
 \mathbb P(A\xleftrightarrow{\ge0}z\xleftrightarrow{\ge0}w)
 \lesssim\mathrm{Gcap}(A)\|z\|^{-\alpha_d}\|w\|^{2-d}.
\]
\end{prop}
\begin{proof}
If $z$ or $w$ lies inside a cable, the connecting cluster contains one of
its lattice endpoints. A union bound reduces the proof to lattice $z,w$,
after enlarging the separation constant in \eqref{eq:separationassumption}.
Write $N=\|z\|$ and $W=\|w\|$. Increasing $C$ in
\eqref{eq:separationassumption}, we may assume $R\ll N$ and $W\ge4N$.
First suppose $3\le d\le5$. Let $C_\star$ be the constant in
\cite[Lemma~5.2]{DingCai2026quasi} and put
$N_1=\lfloor\varepsilon N\rfloor/C_\star$ for a sufficiently small
$\varepsilon>0$. Apply the lemma with the
boxes centered at $z$, taking $z$ as the inner target and $A,w$ as the
outer targets.
\begin{align*}
 &\mathbb P(A\xleftrightarrow{\ge0}z\xleftrightarrow{\ge0}w)\\
 &\quad\lesssim\mathbb P(z\xleftrightarrow{\ge0}
                 \partial\mathbf B_{N_1/C_\star}(z))
 \Big[\mathbb P(A\xleftrightarrow{\ge0}\partial\mathbf B_{C_\star N_1}(z))
       \mathbb P(w\xleftrightarrow{\ge0}\partial\mathbf B_{C_\star N_1}(z))
       +\mathbb P(A\xleftrightarrow{\ge0}w)\Big].
\end{align*}
The one-arm estimate \eqref{eq:one-arm},
\cite[Propositions~1.5 and~1.9(b)]{DingCai2026quasi}, and
\eqref{eq:g-cap} bound the four probabilities on the right by
$CN^{-\alpha_d}$, $C\mathrm{Gcap}(A)N^{-\alpha_d}$,
$CN^{\alpha_d}W^{2-d}$, and $C\mathrm{Gcap}(A)W^{2-d}$, respectively.
For the two arms to the box centered at $z$, use a lattice point on its
boundary in Proposition~1.9(b).
It follows that
\[
 \mathbb P(A\xleftrightarrow{\ge0}z\xleftrightarrow{\ge0}w)
 \lesssim\mathrm{Gcap}(A)
       N^{-\alpha_d}W^{2-d}.
\]

Now suppose $d\ge7$. Put $g(x)=(1+\|x\|)^{2-d}$ and
$q_A(u)=\mathbb P(\mathbf B_u(1)\longleftrightarrows A)$ for
$u\in\mathbb Z^d$.
The tree expansion, the BK inequality and the loop-measure bound used in
\cite[Lemma~3.5 and the proof of Lemma~4.1]{cai2024high} give
\begin{equation}\label{eq:tree-diagram}
 \mathbb P(A\xleftrightarrow{\ge0}z\xleftrightarrow{\ge0}w)
 \lesssim\sum_{u,v,t\in\mathbb Z^d}
 q_A(u)g(u-v)g(v-t)g(t-u)g(v-z)g(t-w).
\end{equation}
Indeed, take the common glued loop in three connecting chains to
$A,z,w$, and apply BK to the remaining chains. The three attachment
points contribute the factors $g(u-v)g(v-t)g(t-u)$; unit boxes account
for cable attachment points. Apply
$g(x-y)g(y-z)\lesssim g(x-z)(g(x-y)+g(y-z))$
to $g(u-v)g(v-z)$ and $g(u-t)g(t-w)$. After factoring out
$g(u-z)g(u-w)$, the four remaining sums have the form
\[
 \sum_{v,t}g(a-v)g(v-t)g(t-b)=(g*g*g)(a-b),
 \qquad a\in\{u,z\},\quad b\in\{u,w\}.
\]
They are bounded by $\|g\|_{\ell^{3/2}}^3$ by Young's inequality,
since $g\in\ell^{3/2}(\mathbb Z^d)$ for $d>6$. Thus
\begin{equation}\label{eq:reduced-tree}
 \mathbb P(A\xleftrightarrow{\ge0}z\xleftrightarrow{\ge0}w)
 \lesssim\sum_{u\in\mathbb Z^d}q_A(u)g(u-z)g(u-w).
\end{equation}
For a sufficiently large $C_{\mathrm{far}}=C_{\mathrm{far}}(d)$,
\cite[Proposition~1.5 and Lemma~2.6]{DingCai2026quasi} and
\eqref{eq:g-cap} give $q_A(u)\lesssim\mathrm{Gcap}(A)g(u)$ when
$\|u\|\ge C_{\mathrm{far}}R$. For $\|u\|<C_{\mathrm{far}}R$ we use only $q_A(u)\le1$.
Since $N\ge CR^{d/2}$ and $\mathrm{Gcap}(A)\gtrsim1$, the latter
part is bounded by
\[
 \sum_{\|u\|<C_{\mathrm{far}}R}q_A(u)g(u-z)g(u-w)
 \lesssim R^dN^{2-d}W^{2-d}
 \lesssim\mathrm{Gcap}(A)N^{4-d}W^{2-d}.
\]
For the other part use $q_A(u)\lesssim\mathrm{Gcap}(A)g(u)$
and split the resulting sum at $\|u\|=W/2$.
For $\|u\|\le W/2$, use $g(u-w)\lesssim W^{2-d}$. For $\|u\|>W/2$,
use $g(u-z)\lesssim W^{2-d}$ since $W\ge4N$. The two sums are bounded by
\[
 W^{2-d}(g*g)(z)\lesssim N^{4-d}W^{2-d},\qquad
 W^{2-d}(g*g)(w)\lesssim W^{6-2d}\le N^{4-d}W^{2-d},
\]
by the convolution bound $(g*g)(x)\lesssim(1+\|x\|)^{4-d}$
in \cite[Lemma~2.21]{DingCai2026quasi}.
Together with \eqref{eq:reduced-tree}, this proves the assertion.
\end{proof}

Applying Proposition~\ref{prop:three-point} to a singleton after a
lattice translation gives
\begin{equation}\label{eq:pair-bound}
 \limsup_{\|w\|\to\infty}
 \frac{\mathbb P(w\xleftrightarrow{\ge0}u,
                  w\xleftrightarrow{\ge0}v)}
      {\mathbb P(w\xleftrightarrow{\ge0}0)}
 \le C(1+\|u-v\|)^{-\alpha_d}.
\end{equation}
For cable points at distance greater than a fixed constant, reduce to
their lattice endpoints as above. For bounded distance, discard one
connection event and use the two-point formula. Thus
\eqref{eq:pair-bound} holds for all $u,v\in\widetilde{\mathbb Z}^d$.

\subsection{The overlap estimate for \texorpdfstring{\(3\le d\le5\)}{dimensions 3 to 5}}
\label{subsec:lowdim-three-target}
Throughout this subsection, recall that $\alpha_d=(d-2)/2$ for $3\le d\le5$.
\begin{lemma}\label{lem:lowdim-three-target}
Let $3\le d\le5$. For compact $A,B\subset\mathbf B(R)$, $R\ge1$,
and $\|w\|\ge CR$,
\begin{equation}\label{eq:lowdim-three-target}
 \mathbb P(w\xleftrightarrow{\ge0}A,w\xleftrightarrow{\ge0}B)
 \ge cR^{-\alpha_d}\mathrm{Gcap}(A)\mathrm{Gcap}(B)
                  \mathbb P(w\xleftrightarrow{\ge0}0).
\end{equation}
Consequently,
\begin{equation}\label{eq:lowdim-overlap}
 \mathrm{Gcap}(A)+\mathrm{Gcap}(B)-\mathrm{Gcap}(A\cup B)
 \ge cR^{-\alpha_d}\mathrm{Gcap}(A)\mathrm{Gcap}(B).
\end{equation}
\end{lemma}
\begin{proof}
It suffices to take $w$ to be a lattice point. Otherwise, let $w'$ be a
lattice endpoint of its cable. The event that $w'$ connects to both $A$ and
$B$ and the event that $w$ connects to $w'$ are increasing. The latter has
probability bounded below uniformly, as it contains the event that the
whole cable is nonnegative. Gaussian FKG and the two-point estimate
$\mathbb P(w'\xleftrightarrow{\ge0}0)\asymp
\mathbb P(w\xleftrightarrow{\ge0}0)$ give the reduction after adjusting $C$.

Let $c_8,C_{14}$ be as in \cite[Section~6.1]{DingCai2026quasi}.
Choose sufficiently large constants $L_1,L_2$, in this order, and
integers $N,T$ with $N\asymp L_1R$ and $T\asymp L_2N$. Set
$r_1=c_8N$ and $r_2=C_{14}T$, and increase $C$ so that $w$ is
sufficiently far outside $\mathbf B(r_2)$. Here let
$B_{\rm lat}(s)=\{x\in\mathbb Z^d:\|x\|_\infty\le s\}$ and
$\mathcal B(s)=\{x\in\mathbb Z^d:\|x\|\le s\}$, with their inner
vertex boundaries. As in the cited paper, let $\widetilde B(s)$ be the
union of cables with an endpoint in $B_{\rm lat}(s-1)$.

Take $x_N\in\partial\mathbf B(N)\cap\mathbb Z^d$.
By \cite[Proposition~1.9(a)]{DingCai2026quasi},
$\mathbb P(D\xleftrightarrow{\ge0}x_N)\asymp
N^{-\alpha_d}\mathbb P(D\xleftrightarrow{\ge0}\partial\mathbf B(N))$.
By \cite[Proposition~1.5]{DingCai2026quasi} and \eqref{eq:g-cap}, the
left-hand side is comparable to $\mathrm{Gcap}(D)N^{2-d}$.
Using $d-2=2\alpha_d$ gives
\begin{equation}\label{eq:lowdim-arm-cap}
 \mathbb P(D\xleftrightarrow{\ge0}\partial\mathbf B(N))
 \asymp\mathrm{Gcap}(D)N^{-\alpha_d},\qquad D\subset\mathbf B(R).
\end{equation}
Let $K$ be the closure of the sign cluster of $w$ explored in
$\widetilde{\mathbb Z}^d\setminus\widetilde B(r_2)$, and write $h_K$
for its harmonic extension. Set
$\Sigma_2=\partial\mathcal B(r_2/2)$ and
\[
 b_K(y):=\mathbb E_y[\varphi_{S_{\tau_K}};
               \tau_K<\tau_{\partial B_{\rm lat}(c_8T)}],
 \qquad
 G:=\left\{\frac1{|\Sigma_2|}\sum_{y\in\Sigma_2}b_K(y)
             \ge cT^{-\alpha_d}\right\}.
\]
A nonpositive sign cluster would give $b_K\le0$. Thus the cluster is
positive on $G$, where $h_K\ge0$ and every positive boundary point of
$K$ connects to $w$ within $K$. In particular, the nonpositive-arm
condition in \cite[(6.6)]{DingCai2026quasi} is automatic on $G$.
Applying \cite[Lemma~6.1(2)]{DingCai2026quasi} at scale $T$ with no
zero-boundary obstacle, and using \eqref{eq:g-cap},
\eqref{eq:box Gcap}, and \cite[Proposition~1.5]{DingCai2026quasi},
gives
\begin{equation}\label{eq:lowdim-outer-good}
 \mathbb P(G)\gtrsim\mathbb P(w\xleftrightarrow{\ge0}\mathbf B(T))
 \asymp T^{\alpha_d}\|w\|^{2-d}.
\end{equation}

We claim that, on $G$,
\begin{equation}\label{eq:lowdim-conditional-attach}
 \mathbb P(D\xleftrightarrow{\ge0}w\mid\mathcal F_K)
 \gtrsim\mathrm{Gcap}(D)N^{-\alpha_d},\qquad D\subset\mathbf B(R).
\end{equation}
Condition on $\mathcal F_K$ and write $\varphi=h_K+\psi$, where $\psi$
is an independent GFF with zero boundary on $K$. Let $C_D$ be the union
of $D$ and the positive and negative $\psi$-clusters meeting $D$
explored within $\widetilde B(r_1)$. Set
$\Sigma_1=\partial\mathcal B(dr_1)$ and define
\begin{equation}\label{eq:lowdim-inner-average}
 H_1:=\frac1{|\Sigma_1|}\sum_{x\in\Sigma_1}
       \mathbb E_x[\psi_{S_{\tau_{C_D}}};\tau_{C_D}<\tau_K].
\end{equation}
Let $F_D$ be the event that $H_1\ge cN^{-\alpha_d}$ and no nonpositive
$\psi$-path from $D$ reaches $\partial B_{\rm lat}(r_1)$. On the inner
event in \cite[(6.5)]{DingCai2026quasi} all exposed boundary values of
$C_D$ are nonnegative. Its harmonic average kills paths on
$\partial B_{\rm lat}(C_{14}N)$, which lies between $C_D$ and $K$, so
that average is at most $H_1$. Thus by
\cite[Lemma~6.1(1)]{DingCai2026quasi}, with $K$ as the outer obstacle,
\begin{equation}\label{eq:lowdim-inner-good}
 \mathbb P^K(F_D)\gtrsim
 \mathbb P(D\xleftrightarrow{\ge0}\partial\mathbf B(N))
 \asymp\mathrm{Gcap}(D)N^{-\alpha_d},
\end{equation}
where the comparison is \eqref{eq:lowdim-arm-cap}. On $F_D$, all
exposed boundary values of $C_D$ are nonnegative.

Given this exploration, let $\chi$ have boundary values $\psi$ on
$C_D$ and $\varphi$ on $K$, and couple it to the conditional field
$\varphi$ using the same centered GFF outside $C_D\cup K$. Then
\begin{equation}\label{eq:lowdim-auxiliary-domination}
 \varphi_x-\chi_x
 =\mathbb E_x[h_K(S_{\tau_{C_D}});\tau_{C_D}<\tau_K]\ge0,
 \qquad x\notin C_D\cup K.
\end{equation}
Put $\Sigma'_2=\partial\mathcal B((r_2-1)/2)$ and
$h_K^{C_D}(y)=\mathbb E_y[\varphi_{S_{\tau_K}};\tau_K<\tau_{C_D}]$.
Since $C_D\subset\widetilde B(c_8N)$ and $T\gg N$, a path started in
$\Sigma'_2$ and counted by $b_K(y)$ avoids $C_D$. The values on $K$
are nonnegative on $G$. Harnack's inequality compares the averages of
$b_K$ on $\Sigma_2$ and $\Sigma'_2$, so on $G$,
\begin{equation}\label{eq:lowdim-outer-killed-average}
 H_2:=\frac1{|\Sigma'_2|}\sum_{y\in\Sigma'_2}h_K^{C_D}(y)
 \gtrsim\frac1{|\Sigma_2|}\sum_{y\in\Sigma_2}b_K(y)
 \gtrsim T^{-\alpha_d}.
\end{equation}
Both sets have nonnegative exposed boundary values, and their
nonlattice boundary values are zero. With the inner and outer radii
$r_1$ and $r_2-1$, \cite[Corollary~2.8]{DingCai2026quasi} applies to
$\chi$ and yields
\begin{equation}\label{eq:lowdim-auxiliary-gluing}
 \mathbb P_\chi(C_D\xleftrightarrow{\ge0}K\mid C_D,K,
                         \text{boundary values})
 \ge1-\exp\{-cr_1^{d-2}H_1H_2\}\ge c'>0,
\end{equation}
because $d-2=2\alpha_d$ and $T/N\asymp L_2$ is fixed. Almost surely,
such a connection cannot leave either set at a zero boundary point:
an unexplored cable bridge starting at zero takes negative values
arbitrarily close to its starting point. Its endpoint on $C_D$ thus
connects to $D$ by a positive $\psi$-path, and its endpoint on $K$
connects to $w$. Since $h_K\ge0$ and
\eqref{eq:lowdim-auxiliary-domination} holds, all three path portions
are nonnegative in $\varphi$. Combining
\eqref{eq:lowdim-inner-good} and \eqref{eq:lowdim-auxiliary-gluing}
proves \eqref{eq:lowdim-conditional-attach}.

Conditionally on $\mathcal F_K$, the unexplored field has covariance
$G_K\ge0$. The two events of connection to $w$ are increasing, so
Gaussian FKG and \eqref{eq:lowdim-conditional-attach} give, on $G$,
\begin{align*}
 &\mathbb P(A\xleftrightarrow{\ge0}w,B\xleftrightarrow{\ge0}w
                    \mid\mathcal F_K) \ge\mathbb P(A\xleftrightarrow{\ge0}w\mid\mathcal F_K)
           \mathbb P(B\xleftrightarrow{\ge0}w\mid\mathcal F_K)
 \gtrsim\mathrm{Gcap}(A)\mathrm{Gcap}(B)N^{-2\alpha_d}.
\end{align*}
Integrating over $G$ and using \eqref{eq:lowdim-outer-good},
$N,T\asymp R$ and the two-point estimate proves
\eqref{eq:lowdim-three-target}. Finally divide by
$\mathbb P(w\xleftrightarrow{\ge0}0)$, let $\|w\|\to\infty$ and
apply \eqref{eq:deficit} to obtain \eqref{eq:lowdim-overlap}.
\end{proof}

\subsection{The overlap estimate for \texorpdfstring{\(d\ge7\)}{dimensions 7 and above}}\label{subsec:highdim-overlap}
\label{subsubsec:hd-charges}\label{subsubsec:hd-sampling}
\label{subsubsec:hd-occupation}\label{subsubsec:hd-proof}
Throughout this subsection, $d\ge7$. For a finitely supported
nonnegative measure $\nu$, write
$I_{d-4}(\nu)=\sum_{u,v}(1+\|u-v\|)^{4-d}\nu(u)\nu(v)$.
For a compact obstacle $D$, let $\mathcal C_w^D$ be the cluster
of $w$ in $\mathcal L^D_{1/2}$, and put
$q_D(v)=\mathbb P_v(\tau_D=\infty)$, with $q_D=0$ on $D$.
We write $q_\varnothing\equiv1$.
\begin{prop}\label{prop:highdim-overlap}
For disjoint finite $A,B\subset\mathbf B(r)$, $r\ge1$, with
$\mathrm{Gcap}(A),\mathrm{Gcap}(B)\ge r^2$,
\begin{equation}\label{eq:highdim-overlap}
 \mathrm{Gcap}(A)+\mathrm{Gcap}(B)-\mathrm{Gcap}(A\cup B)
 \gtrsim r^{4-d}\mathrm{Gcap}(A)\mathrm{Gcap}(B).
\end{equation}
\end{prop}

Let $R$ be an integer with $R\ge R_0(d)\vee Lr$, where $L$ is a sufficiently large constant. The argument used in low dimensions does not extend directly to \(d\ge 7\). The main difficulty is that, in high dimensions, the G-capacity of a set contained in \(\mathbf B(r)\) can be much larger than \(r^2\). The box-crossing estimate, however, only gives a bound of the form \(1\wedge (R^{-2}\operatorname{Gcap}(A))\), which loses the dependence on $\mathrm{Gcap}(A)$ once $\mathrm{Gcap}(A)\gg R^2$. Combining this bound with the harmonic-average estimate therefore loses the dependence on the capacity that we need. Moreover, when \(R\) is a fixed multiple of \(r\), the negative hulls may reach \(\partial \mathbf B(R)\) with non-negligible probability, so we cannot simply restrict the exploration to a surrounding box.

To overcome these difficulties, we use a different approach. Rather than connecting the distant cluster separately to \(A\) and \(B\), we first construct positive excursions joining the two sets, using the coupling in Proposition~\ref{prop:positive-excursion-coupling}. We then collect the occupation of suitably chosen portions of these excursions (called annular segments) into a random measure \(\nu\). Since every point in the support of \(\nu\) belongs to a positive connection between \(A\) and \(B\), it suffices to estimate the probability that the cluster of a distant point intersects this support. This will be done by a second-moment argument.

%At a fixed ratio $R/r$, the negative clusters may reach $\partial\mathbf B(R)$, and the crossing estimate does not make this event uniformly unlikely. Moreover, multiplying the inner connection probability $1\wedge(R^{-2}\mathrm{Gcap}(A))$ by the usual harmonic-average bound $R^{4-d}$ loses the dependence on $\mathrm{Gcap}(A)$ when $\mathrm{Gcap}(A)\gg R^2$. We instead explore the full negative hulls and use the charge formula to estimate boundary excursions entering an annulus. After truncating their entrance weights, we retain middle paths of lengths between $R^2$ and $2R^2$. Their expected occupation and energy are controlled by the same quantity, and Lemma~\ref{lem:second-moment} attaches a distant root through an independent killed loop soup. The comparison with free paths follows \cite[Section~3.1, (3.9)--(3.11)]{DingCai2026quasi}; Gaussian FKG handles the dependence of the entrance weights on the negative clusters. The assumption on the two capacities is used in \eqref{eq:hd-clipping}. Pairs not satisfying it are treated separately in \eqref{eq:all-dim-remaining-pairs}.

With $R_0(d)$ as in Lemma~\ref{lem:random-walk-kernels}, set $\Omega_R:=\{z:R< \|z\|_{\infty}< 8R\}$.
For $H=A,B$ and $x\in\partial\mathbf B(2R)$, denote
\begin{equation}\label{eq:hd-uD}
 u_H(x):=\sum_{a\in H}\varphi_a^+
 K_{\mathcal C^-_{A\cup B}\cup\partial\mathbf B(2R)}(a,x),
 \qquad a_H(x):=u_H(x)\wedge R^{-3}.
\end{equation}
The cutoff $R^{-3}$ is chosen because the boundary Green sum is of order at most $R$. Their product bounds each weighted boundary Green sum by order $R^{-2}$, as used in \eqref{eq:hd-m-density}. The surface has order $R^{d-1}$ points, so the same cutoff gives a total entrance weight of order at most $R^{d-4}$. The clipping estimate below controls the mass removed by the cutoff. Thus $a_H$ is increasing,
and \(\sum_xa_H(x)\le CR^{d-4}\). Given the explored hull and field
values \(\omega\), use \(\Gamma^R_{x,y}\) from
Lemma~\ref{lem:diffusive-green-paths} to define
\begin{equation}\label{eq:hd-sample-intensity}
 \lambda_\omega(d\eta)=\sum_{x,y}a_A(x;\omega)a_B(y;\omega)
 \mathbf1_{\{\operatorname{ran}(\eta)\cap\mathcal C^-_{A\cup B}(\omega)=\varnothing\}}
 \Gamma^R_{x,y}(d\eta).
\end{equation}
\begin{lemma}\label{lem:hd-sampling}
Conditionally on $\mathcal F_{\mathcal C^-_{A\cup B}}$, the
positive-boundary coupling contains a Poisson process $\mathcal P$
of intensity \eqref{eq:hd-sample-intensity}, independent of the
killed loop soup. Each path is marked by a full positive $A$--$B$
excursion containing it.
\end{lemma}
\begin{proof}
Condition on $\mathcal F_{\mathcal C^-_{A\cup B}}$, the
positive-boundary decomposition Proposition~\ref{prop:positive-excursion-coupling} allows us to sample the killed loop soup and the boundary excursions independently. 
Orient each excursion from \(A\) to \(B\). The two ordered terms
\((a,b)\) and \((b,a)\) in \eqref{eq:positive-excursion-intensity}
agree after reversal, canceling the factor \(1/2\).
Between the first visit \(x\) and last visit \(y\) to
\(\partial\mathbf B(2R)\), Lemma~\ref{lem:excursion-middle} gives the
segment intensity
\begin{equation}\label{eq:hd-middle-factorization}
 \sum_{a\in A,b\in B}\varphi_a^+\varphi_b^+
 K_{\mathcal C^-_{A\cup B}\cup\partial\mathbf B(2R)}(a,x)
 K_{\mathcal C^-_{A\cup B}\cup\partial\mathbf B(2R)}(b,y)
 \mathcal G^{\mathcal C^-_{A\cup B}}_{x,y}(d\eta)
 =u_A(x)u_B(y)\mathcal G^{\mathcal C^-_{A\cup B}}_{x,y}(d\eta).
\end{equation}
We then restrict to segments whose ranges lie in \(\Omega_R\) and whose lattice skeletons have lengths between \(R^2\) and \(2R^2\). Independently restricting each such segment with probability $
\frac{a_A(x)a_B(y)}{u_A(x)u_B(y)}
$, gives a Poisson process with intensity \eqref{eq:hd-sample-intensity}. Here we use the fact that the killed Green path measure is obtained from the free one by restricting to paths avoiding \(D\). Since the restriction and thinning involve only the boundary excursions and independent randomness, the resulting marked process remains independent of the killed loop soup.
\end{proof}

We define the random measure $\nu:=\sum_{\eta\in\mathcal P}\nu_\eta$. Thus, for each \(v\in\mathbb Z^d\), \(\nu(v)\) counts the total number of visits to \(v\) by the lattice skeletons of all paths in \(\mathcal P\). By the truncation of the entrance weights and \eqref{eq:diffusive-path-mass}, the process \(\mathcal P\) has finite total intensity, so \(\nu\) is a finitely supported nonnegative measure on \(\mathbb Z^d\) almost surely.

By construction, every point in \(\operatorname{supp}(\nu)\) lies on a positive excursion connecting \(A\) and \(B\), while the killed loop soup remains independent of the retained marked paths conditionally on the negative exploration. We now use these properties to obtain the following second-moment bound. The ratio is understood to be zero if its denominator vanishes in the following lemma.

\begin{lemma}\label{lem:hd-attachment}
If $\mathbb EI_{d-4}(\nu)<\infty$, then
\begin{equation}\label{eq:hd-attachment}
 \mathrm{Gcap}(A)+\mathrm{Gcap}(B)-\mathrm{Gcap}(A\cup B)
 \gtrsim\frac{
 (\mathbb E\sum_{v\in \mathbb Z^d}\nu(v)q_{\mathcal C^-_{A\cup B}}(v))^2}
 {\mathbb EI_{d-4}(\nu)}.
\end{equation}
\end{lemma}
\begin{proof}
For compact $D\subset\widetilde{\mathbb Z}^d$, condition on the negative hull $\mathcal C^-_{A\cup B}=D$. For $\|w\|$ sufficiently large, if $\mathcal C_w^D$ hits $\supp(\nu)$, it intersects a full $A$-$B$ excursion, and the sign of the cluster is positive. Hence this event implies both $w\xleftrightarrow{\ge0}A$ and
$w\xleftrightarrow{\ge0}B$. Combining with \eqref{eq:deficit} and Fatou's lemma,
\begin{equation}\label{eq:hd-attachment-fatou}
 \mathrm{Gcap}(A)+\mathrm{Gcap}(B)-\mathrm{Gcap}(A\cup B)
 \ge \liminf_{\|w\|\to\infty}
 \mathbb E\left[\frac{\mathbb P^D(\mathcal C_w^D\cap\supp(\nu)\ne\varnothing)}
      {\mathbb P(w\xleftrightarrow{\ge0}0)}\right].
\end{equation}
    Put $Z_w=\sum_{v\in \mathbb Z^d}\nu(v)\mathbf1_{\{v\in\mathcal C_w^D\}}$. Thus, \(\{Z_w>0\}\subset\{\mathcal C_w^D\cap\supp(\nu)\ne\varnothing\}\), and by the Paley--Zygmund inequality,
\[
\mathbb P^D(\mathcal C_w^D\cap\supp(\nu)\ne\varnothing)
\ge
\mathbb P^D(Z_w>0)
\ge
\frac{\mathbb E^D[Z_w]^2}{\mathbb E^D[Z_w^2]}.
\]
It suffices to control the first and second moments of $Z_w$. Noting that 
\[
 \mathbb E^DZ_w=\sum_{v \in \mathbb Z^d}\nu(v)\mathbb P^D(v\in\mathcal C_w^D),\qquad
 \mathbb E^DZ_w^2=\sum_{u,v\in \mathbb Z^d}\nu(u)\nu(v)
                         \mathbb P^D(u,v\in\mathcal C_w^D).
\]
For the first moment, by the two-point asymptotic \eqref{eq:killed-two-point} and the killed Green's function asymptotic \eqref{eq:killed-green-far-field},
\[
 \liminf_{\|w\|\to\infty}
 \frac{\mathbb P^D(v\in\mathcal C_w^D)}
      {\mathbb P(w\xleftrightarrow{\ge0}0)}\ge cq_D(v).
\]
For the second moment, we dominate the killed loop soup by the free one. Corollary~\ref{cor:lattice-IIC-three-point} and Lupu's isomorphism theorem imply that
\[
 \limsup_{\|w\|\to\infty}
 \frac{\mathbb P^D(u,v\in\mathcal C_w^D)}
      {\mathbb P(w\xleftrightarrow{\ge0}0)}
 \le C(1+\|u-v\|)^{4-d}.
\]
Since $\supp(\nu)\subset \mathbb Z^d$, summation yields
\[
 \liminf_{\|w\|\to\infty}
 \frac{\mathbb E^DZ_w}{\mathbb P(w\xleftrightarrow{\ge0}0)}
 \ge c\sum_v\nu(v)q_D(v),\qquad
 \limsup_{\|w\|\to\infty}
 \frac{\mathbb E^DZ_w^2}{\mathbb P(w\xleftrightarrow{\ge0}0)}
 \le CI_{d-4}(\nu).
\]
Returning to \eqref{eq:hd-attachment-fatou} we obtain:
\begin{equation}\label{eq:hd-attachment-2}
 \mathrm{Gcap}(A)+\mathrm{Gcap}(B)-\mathrm{Gcap}(A\cup B)
 \ge c\,\mathbb E\!\left[
 \frac{(\sum_{v\in \mathbb Z^d}\nu(v)q_{\mathcal C^-_{A\cup B}}(v))^2}
      {I_{d-4}(\nu)}\right].
\end{equation}
Finally, Cauchy--Schwarz gives
\[
\mathbb EI_{d-4}(\nu)\,
 \mathbb E\!\left[
 \frac{(\sum_{v\in \mathbb Z^d}\nu(v)q_{\mathcal C^-_{A\cup B}}(v))^2}
      {I_{d-4}(\nu)}\right]
 \ge  \left(\mathbb E\sum_{v\in \mathbb Z^d}\nu(v)q_{\mathcal C^-_{A\cup B}}(v)\right)^2.\qedhere
\]
\end{proof}

The following estimates control the numerator and denominator in the RHS of
\eqref{eq:hd-attachment}.
\begin{lemma}\label{lem:hd-excursion-moments}
For sufficiently large $L>0$ and $R\ge Lr$,
\begin{align}
 \mathbb E\sum_{v\in\mathbb Z^d}\nu(v)q_{\mathcal C^-_{A\cup B}}(v)
 &\ge cR^{4-d}\mathbb E\!\left[
       \Big(\sum_{x\in\partial \mathbf B(2R)}a_A(x)\Big)\Big(\sum_{y\in\partial \mathbf B(2R)}a_B(y)\Big)\right],
       \label{eq:hd-M-lower}\\
 \mathbb EI_{d-4}(\nu)
 &\le CR^{4-d}\mathbb E\!\left[
       \Big(\sum_{x\in\partial \mathbf B(2R)}a_A(x)\Big)\Big(\sum_{y\in\partial \mathbf B(2R)}a_B(y)\Big)\right].
       \label{eq:hd-I-upper}
\end{align}
\end{lemma}
\begin{proof}
We start with \eqref{eq:hd-M-lower}. Let $X_i(\eta)$ denote the \(i\)-th vertex of the lattice skeleton of \(\eta\), with \(X_0(\eta)=x\) and \(X_{n(\eta)}(\eta)=y\). Conditional on
$\mathcal F_{\mathcal C^-_{A\cup B}}$, \(\mathcal P\) is a Poisson process with intensity \(\lambda_\omega\) given by \eqref{eq:hd-sample-intensity} and Lemma~\ref{lem:hd-sampling}. Apply Campbell's formula and Tonelli's theorem,
\begin{equation}\label{eq:hd-Tonelli-M}
 \begin{split}
 \mathbb E\sum_v\nu(v)q_{\mathcal C^-_{A\cup B}}(v)
 &=\mathbb E\int\sum_v\nu_\eta(v)q_{\mathcal C^-_{A\cup B}}(v)\lambda_\omega(d\eta)=\mathbb E\int\sum_{i=0}^{n(\eta)}q_{\mathcal C^-_{A\cup B}}(X_i(\eta))\lambda_\omega(d\eta)
 \\&=\sum_{x,y}\int\sum_{i=0}^{n(\eta)}
 \mathbb E\!\left[a_A(x)a_B(y)
 \mathbf1_{\{\eta\cap\mathcal C^-_{A\cup B}=\varnothing\}}
 q_{\mathcal C^-_{A\cup B}}(X_i(\eta))\right]\Gamma^R_{x,y}(d\eta).
 \end{split}
\end{equation}

Let $\operatorname{St}(z)$ denote the closed cable star of $z$.
By \cite[Proposition~1.5 and Lemma~2.6]{DingCai2026quasi} and the subadditivity of G-capacity,
\begin{equation}\label{eq:star hit}
\mathbb P\bigl(\operatorname{St}(z)\cap \mathcal C^-_{A\cup B}\neq\varnothing\bigr)
\le C(1+\|z\|)^{2-d}(\mathrm{Gcap}(A)+\mathrm{Gcap}(B)),
\qquad \|z\|_\infty\ge C_0r.
\end{equation}
For each fixed $\eta\in\operatorname{supp}\Gamma^R_{x,y}$,
its cable range is covered by the stars of its
$n(\eta)+1\le 2R^2+1$ skeleton vertices. Thus,
\begin{equation}\label{eq:path-interception}
\mathbb P(\eta\cap \mathcal C^-_{A\cup B}\neq\varnothing)
\le
\sum_{i=0}^{n(\eta)}
\mathbb P\bigl(
\operatorname{St}(X_i(\eta))\cap \mathcal C^-_{A\cup B}\neq\varnothing
\bigr)
\le CR^{4-d}(\mathrm{Gcap}(A)+\mathrm{Gcap}(B)).
\end{equation}

For $v\in\Omega_R\cap\mathbb Z^d$, start an independent 
Brownian motion with the law $\mathbf P_v$, and let
$\rho:=\lceil C_0r\rceil$.
Note that a path hitting $\mathcal C^-_{A\cup B}$ either enters $\mathbf B(2\rho)$, or hits a star
outside $\mathbf B(\rho)$ meeting $\mathcal C^-_{A\cup B}$.
The hitting estimates from Section \ref{subsec:BM}, the convolution bound \eqref{eq:rw-convolution} and \eqref{eq:star hit} therefore give
\begin{equation}\label{eq:escape-loss}
\begin{aligned}
\mathbb E[1-q_{\mathcal C^-_{A\cup B}}(v)]
&\le
\mathbb P_v(\tau_{\mathbf B(2\rho)}<\infty)
+
\sum_{\|z\|_\infty>\rho}
\mathbb P_v(\tau_{\operatorname{St}(z)}<\infty)
\mathbb P\bigl(\operatorname{St}(z)\cap \mathcal C^-_{A\cup B}\neq\varnothing\bigr)
\\
&\lesssim
(r/R)^{d-2}
+
\sum_z
(1+\|v-z\|)^{2-d}(1+\|z\|)^{2-d}(\mathrm{Gcap}(A)+\mathrm{Gcap}(B))
\\
&\lesssim (r/R)^{d-2}+(r/R)^{d-4}.
\end{aligned}
\end{equation}
Here the first line uses independence of the Brownian motion and the GFF, the last line is by monotonicity and \eqref{eq:box Gcap}. Combining with \eqref{eq:path-interception} and \eqref{eq:escape-loss}, we obtain for sufficiently large $L$,
\begin{equation}\label{eq:eta q}
    1-\mathbb E\!\left[
 \mathbf1_{\{\eta\cap\mathcal C^-_{A\cup B}=\varnothing\}}
 q_{\mathcal C^-_{A\cup B}}(v)\right]
 \le \mathbb P(\eta\cap \mathcal C^-_{A\cup B}\neq\varnothing)+\mathbb E[1-q_{\mathcal C^-_{A\cup B}}(v)]\le \frac 1 2.
\end{equation}
Since both $\mathbf1_{\{\eta\cap\mathcal C^-_{A\cup B}=\varnothing\}}
 q_{\mathcal C^-_{A\cup B}}(v)$
and $a_A(x)a_B(y)$ are increasing, Gaussian FKG
therefore yields
\begin{equation}\label{eq:hd-annealed-survival}
 \mathbb E\!\left[a_A(x)a_B(y)
 \mathbf1_{\{\eta\cap\mathcal C^-_{A\cup B}=\varnothing\}}
 q_{\mathcal C^-_{A\cup B}}(v)\right]
 \ge\frac 1 2\mathbb E[a_A(x)a_B(y)],
\end{equation}
for any $v\in\Omega_R\cap\mathbb Z^d$. Substituting into \eqref{eq:hd-Tonelli-M} and using
$n(\eta)+1\asymp R^2$ and $\Gamma^R_{x,y}(1)\asymp R^{2-d}$ proves \eqref{eq:hd-M-lower}.

For the energy bound \eqref{eq:hd-I-upper}, conditional on $\mathcal F_{\mathcal C^-_{A\cup B}}$, using Lemma \ref{lem:hd-sampling}) once more, we get
$m(v):=\mathbb E[\nu(v)\mid\mathcal F_{\mathcal C^-_{A\cup B}}]=\int \nu_\eta(v)\lambda_\omega(d\eta)$, and
the Poisson second-moment formula gives
\[
\mathbb E[\nu(u)\nu(v)\mid\mathcal F_{\mathcal C^-_{A\cup B}}]
 =\int \nu_\eta(u)\nu_\eta(v)\lambda_\omega(d\eta)+m(u)m(v).
\]
Summing this identity over \(u,v\in\mathbb Z^d\) with weights \((1+\|u-v\|)^{4-d}\) and applying Tonelli’s theorem, we obtain
\begin{equation}\label{eq:cond I d-4}
 \mathbb E[I_{d-4}(\nu)\mid\mathcal F_{\mathcal C^-_{A\cup B}}]
 =\int I_{d-4}(\nu_\eta)\lambda_\omega(d\eta)+I_{d-4}(m).
\end{equation}
The second term includes all ordered pairs of distinct atoms,
including paths whose ranges intersect. Replacing \(\mathbf1_{\{\eta\cap \mathcal C^-_{A\cup B}=\varnothing\}}\) by $1$ and applying \eqref{eq:diffusive-path-energy} gives
\begin{equation}\label{eq:cond I d-4 1}
    \begin{split}
        \int I_{d-4}(\nu_\eta)\lambda_\omega(d\eta)
 &\le \sum_{x,y}a_A(x)a_B(y)\int I_{d-4}(\nu_{\eta})\Gamma_{x,y}^R(d\eta)\\&\le CR^{4-d}\Big(\sum_xa_A(x)\Big)\Big(\sum_ya_B(y)\Big).
    \end{split}
\end{equation}

Likewise, \eqref{eq:diffusive-path-mass} and \(n(\eta)+1\lesssim R^2\) give
\begin{equation}\label{eq:hd-m-mass}
 \sum_vm(v)\le \sum_{x,y}a_A(x)a_B(y)\int (n(\eta)+1)\Gamma_{x,y}^R(d\eta)\le CR^{4-d}
       \Big(\sum_xa_A(x)\Big)\Big(\sum_ya_B(y)\Big),
       \end{equation}
Using \eqref{eq:diffusive-path-occupation}, we also have, for every \(v\in\mathbb Z^d\),
\begin{equation}\label{eq:hd-m-density}   
       \begin{split}
 m(v)&\le\sum_{x,y}a_A(x)a_B(y)\int \nu_{\eta}(v)\Gamma_{x,y}^R(d\eta)\\
 &\le CR^{2-d}\left[
    \Big(\sum_ya_B(y)\Big)\sum_xa_A(x)G(x,v)
       +\Big(\sum_xa_A(x)\Big)\sum_ya_B(y)G(y,v)\right]\\
 &\le CR^{-d}\left(\sum_xa_A(x)+\sum_ya_B(y)\right).
       \end{split}
       \end{equation}

The last inequality uses $a_H\le R^{-3}$ for $H=A,B$ and the surface estimate
\eqref{eq:rw-surface}.
Since $m$ is supported in $\Omega_R$, the other estimate in \eqref{eq:rw-surface} and
$\sum_xa_H(x)\le CR^{d-4}$ imply
\[
 \sup_v\sum_{v'}(1+\|v-v'\|)^{4-d}m(v')
 \le CR^{4-d}\left(\sum_xa_A(x)+\sum_ya_B(y)\right)\le C.
\]
Consequently, \eqref{eq:hd-m-mass} implies 
\begin{equation}\label{eq:cond I d-4 2}
I_{d-4}(m)\le C\sum_vm(v)\le CR^{4-d}
       \Big(\sum_xa_A(x)\Big)\Big(\sum_ya_B(y)\Big).
\end{equation}
Substituting \eqref{eq:cond I d-4 1} and \eqref{eq:cond I d-4 2} into \eqref{eq:cond I d-4} gives
\[
\mathbb E[I_{d-4}(\nu)\mid\mathcal F_{\mathcal C^-_{A\cup B}}]\le CR^{4-d}
       \Big(\sum_xa_A(x)\Big)\Big(\sum_ya_B(y)\Big),
\]
Taking expectations proves \eqref{eq:hd-I-upper}. Thus, we complete the proof.
\end{proof}

We are now prepared to prove Proposition \ref{prop:highdim-overlap}.

\begin{proof}[Proof of Proposition~\ref{prop:highdim-overlap}]
For convenience, we assume 
\begin{equation}\label{eq:gcap assumption}
    \mathrm{Gcap}(A)+\mathrm{Gcap}(B)-\mathrm{Gcap}(A\cup B)\le \frac12\min\{\operatorname{Gcap}(A),\operatorname{Gcap}(B)\}.
\end{equation}
Otherwise, the box bound \eqref{eq:box Gcap} immediately proves \eqref{eq:highdim-overlap}. 

Fix an integer \(R\asymp Lr\), where \(L=L(d)\) will be chosen sufficiently large. Combining Lemma~\ref{lem:hd-attachment} and Lemma~\ref{lem:hd-excursion-moments}, we obtain
\begin{equation}\label{eq:gcap deviation}
    \mathrm{Gcap}(A)+\mathrm{Gcap}(B)-\mathrm{Gcap}(A\cup B)
 \ge cR^{4-d}\mathbb E\!\left[
        \Big(\sum_xa_A(x)\Big)\Big(\sum_ya_B(y)\Big)\right].
\end{equation}
Since $a_A(\cdot)$ and $a_B(\cdot)$ are nonnegative increasing, Gaussian FKG implies
\[
\mathbb E\!\left[
        \Big(\sum_xa_A(x)\Big)\Big(\sum_ya_B(y)\Big)\right]\ge \mathbb E\sum_xa_A(x)\,\mathbb E\sum_ya_B(y).
\]
Thus, it suffices to show that 
\begin{equation}\label{eq:a_H gcap}
    \mathbb E\sum_xa_H(x)\ge c\mathrm{Gcap}(H)\quad\mbox{ for }H=A,B.
\end{equation} 

We now introduce a quantity which is up-to-constants comparable to $\mathbb E\sum_xa_H(x)$. Write \(c_*=\sqrt{2\pi G(0,0)}\) and $D=\mathcal C_{A\cup B}^-$, and define
$$
L_H=\sum_{a\in H}\varphi_a^+e_{\mathcal C_H^-}(a),
\qquad
L_H^D=\sum_{a\in H}\varphi_a^+e_D(a).
$$
By \eqref{eq:gcap form}, the assumption \eqref{eq:gcap assumption}, the disjointness of \(A,B\), and monotonicity of equilibrium measure, for $H=A,B$,
\[
\begin{aligned}
c_*\mathbb E[L_H-L_H^D]&\le c_*\mathbb E[L_A-L_A^D]+c_*\mathbb E[L_B-L_B^D]\\&=\mathrm{Gcap}(A)+\mathrm{Gcap}(B)-\mathrm{Gcap}(A\cup B)\le \frac{1}{2}\mathrm{Gcap}(H).
\end{aligned}
\]
Using \eqref{eq:gcap form} once more, we have
\[
\mathbb EL_H^D\ge\frac{\operatorname{Gcap}(H)}{2c_*},
\qquad H=A,B.
\]

We next show that $\mathbb EL_H^D$, $\mathbb E\sum_xu_H(x)$ and $\mathbb E\sum_xa_H(x)$ are comparable. Fix an integer \(s\asymp C_0r\), with \(C_0=C_0(d)\) sufficiently large. For $z\notin \mathcal C_H^-$, recall the harmonic average $h_{\mathcal C_H^-}(z)=\mathbb E[\varphi_z\mid\mathcal F_{\mathcal C_H^-}]$ in \eqref{eq:harm aver var}, and extend $h_{\mathcal C_H^-}=0$ on $\mathcal C_H^-\setminus H$. Since \(\partial \mathbf B(s)\cap H=\varnothing\), the strong domain Markov property gives, for $z\in\partial \mathbf B(s)$,
\begin{equation}\label{eq:harm ext repre}
    \mathbb E[\varphi_z\mid\mathcal F_{\mathcal C_H^-}]=\mathbb E[\varphi_z\mathbf 1_{\{z\notin \mathcal C_H^-\}}\mid\mathcal F_{\mathcal C_H^-}]+\varphi_z\mathbf 1_{\{z\in \mathcal C_H^-\}}=h_{\mathcal C_H^-}(z)+\varphi_z\mathbf 1_{\{z\in \mathcal C_H^-\}}.
\end{equation}

Define
$$
Q_H:=\sum_{z\in\partial \mathbf B(s)}e_{\mathbf B(s)}(z)h_{\mathcal C_H^-}(z),\qquad N_H:=\sum_{z\in\partial \mathbf B(s)}e_{\mathbf B(s)}(z)(-\varphi_z)\mathbf 1_{\{z\in \mathcal C_H^-\}}.
$$
By \eqref{eq:harm ext repre}, sign symmetry and \cite[Proposition~1.5 and (2.76)]{DingCai2026quasi}, we obtain
\begin{equation}\label{eq: QH mean}
\begin{aligned}
    \mathbb EQ_H&=\mathbb E[\sum_{z\in\partial \mathbf B(s)}e_{\mathbf B(s)}(z)\varphi_z]+\mathbb EN_H\\
    &=\sum_{z\in\partial \mathbf B(s)}e_{\mathbf B(s)}(z)\mathbb E[-\varphi_z\mathbf1_{\{z\xleftrightarrow{\le0}H\}}]
    \lesssim\operatorname{Gcap}(H)r^{2-d}\mathrm{cap}(\mathbf B(s))\lesssim r^{d-4}.
    \end{aligned}
\end{equation}
The last inequality follows by \eqref{eq:box Gcap} and \eqref{cap box}.
Moreover, note that $Q_H$ is increasing, while $N_H$ is decreasing, Gaussian FKG therefore gives $\mathrm{Cov}(Q_H,N_H)\le 0$. Consequently, conditional Jensen's inequality and \eqref{eq:last exit} yield
\begin{equation}\label{eq:QH var}
\begin{aligned}
\operatorname{Var}(Q_H)&\le \operatorname{Var}(Q_H-N_H)=\operatorname{Var}\left(\mathbb E[\sum_{z\in\partial \mathbf B(s)}e_{\mathbf B(s)}(z)\varphi_z\mid\mathcal F_{\mathcal C_H^-}]\right)\\
&\le \operatorname{Var}(\sum_{z\in\partial \mathbf B(s)}e_{\mathbf B(s)}(z)\varphi_z)=\sum_{z,w}e_{\mathbf B(s)}(z)G(z,w)e_{\mathbf B(s)}(w)
=\operatorname{cap}(\mathbf B(s))
\lesssim r^{d-2}.
\end{aligned}
\end{equation}

We next compare \(Q_H\) with the entrance weights. We claim that, for sufficiently large $L=R/r$,
\begin{equation}\label{eq:uH QH}
    \sum_{x\in\partial \mathbf B(2R)}u_{H}(x)\lesssim Q_H,
\qquad
\sup_xu_{H}(x)\lesssim R^{1-d}Q_H.
\end{equation}
For $R\ge Cs$, the box-hitting and exit-distribution estimates (see a similar version in \cite[Proposition 6.5.1, Theorem 8.1.2]{LawlerLimic2010}) give
\[
\inf_{y\in\partial \mathbf B(R)}q_{\mathbf B(s)}(y)\ge \frac 1 2,\qquad \sup_{\substack{y\in\partial \mathbf B(R)\\x\in\partial \mathbf B(2R)}}
\mathbf P_y(S_{\tau_{\partial \mathbf B(2R)}}=x)
\le CR^{1-d}.
\]
For \(z\in\partial \mathbf B(s)\) and \(x\in \partial\mathbf B(2R)\), splitting the boundary excursions at their first visit to \(\partial \mathbf B(R)\) and the sweeping identity \eqref{eq:excursion-sweeping} yield
\begin{equation}\label{eq:kernal equil meas}
\begin{aligned}
K_{\partial \mathbf B(s)\cup \partial \mathbf B(2R)}(z,x)
&\le \sum_{y\in \partial \mathbf B(R)} K_{\partial \mathbf B(s)\cup \partial \mathbf B(R)}(z,y)\,
\mathbf P_y\!\left(S_{\tau_{\partial \mathbf B(2R)}}=x\right)\\
&\lesssim R^{1-d}\sum_{y\in \partial \mathbf B(R)}K_{\partial \mathbf B(s)\cup \partial \mathbf B(R)}(z,y)\\
&\lesssim R^{1-d}\sum_{y\in \partial \mathbf B(R)}K_{\partial \mathbf B(s)\cup \partial \mathbf B(R)}(z,y)q_{ \mathbf B(s)}(y)
    =R^{1-d}e_{\mathbf B(s)}(z).
\end{aligned}
\end{equation}
By reversibility and the strong Markov property, using $\mathcal C_H^-\subset\mathcal C_{A\cup B}^-$ and \eqref{eq:kernal equil meas}, we obtain
\[
u_H(x)\le \sum_{z\in\partial\mathbf B(s)}K_{\partial \mathbf B(s)\cup \partial \mathbf B(2R)}(z,x)h_{\mathcal C_H^-}(z)\lesssim R^{1-d}\sum_{z\in\partial\mathbf B(s)}e_{\mathbf B(s)}(z)h_{\mathcal C_H^-}(z)=R^{1-d}Q_H,
\]
which proves the pointwise bound in \eqref{eq:uH QH}. Since $|\partial \mathbf B(2R)|\lesssim R^{d-1}$, we prove the sum estimate in \eqref{eq:uH QH}.

Combining the sweeping identity \eqref{eq:excursion-sweeping} and \eqref{eq:uH QH} gives
\[
L_H^D=\sum_xu_H(x)q_D(x)
\le\sum_xu_H(x)\lesssim Q_H,
\qquad
\sup_xu_H(x)\lesssim R^{1-d}Q_H.
\]
For a sufficiently small constant \(c>0\), \(Q_H\le cR^{d-4}\) implies
\(a_H=u_H\wedge R^{-3}=u_H\). Therefore,
\[
\begin{aligned}
\mathbb E\sum_x(u_H(x)-a_H(x))
\lesssim\mathbb E[Q_H;Q_H>cR^{d-4}].
\end{aligned}
\]
Choose \(L=L(d)\) large enough that \(cR^{d-4}\ge 2\mathbb E Q_H\), using
\eqref{eq: QH mean}. By \eqref{eq:QH var},
\[
\mathbb E[Q_H;Q_H>cR^{d-4}]\le \frac4{cR^{d-4}}\operatorname{Var}(Q_H)\lesssim L^{4-d}r^2\le \frac{\operatorname{Gcap}(H)}{4c_*}.
\]
where the last inequality follows by \(\operatorname{Gcap}(H)\ge r^2\) and the choice of sufficiently large $L$. Combining this with the lower bound on \(\mathbb EL_H^D\), we obtain
\[
\mathbb E\sum_xa_H(x)\ge\mathbb EL_H^D
-\mathbb E\sum_x(u_H(x)-a_H(x))
\gtrsim\operatorname{Gcap}(H),
\]
which confirms \eqref{eq:a_H gcap} and finishes the proof. 
\end{proof}

\section{Cluster-Decomposition Approximation}\label{sec:CDA}
In this section, we prove Theorem \ref{thm:IIChitting}. We work only with finite sets $A,B$. Recall that $B_z:=z+B$. By the definition of $\mathrm{Gcap}$, translation invariance, inclusion-exclusion formula and Lupu's isomorphism theorem,
\begin{align}\label{eq:difference Gcap}
    &\mathrm{Gcap}(A)+\mathrm{Gcap}(B)-\mathrm{Gcap}(A\cup B_z)\notag\\
    =\;&
\lim_{\|w\|\to\infty}
\frac{
\mathbb{P}(A \stackrel{\ge 0}{\longleftrightarrow} w)
+
\mathbb{P}(B_z \stackrel{\ge 0}{\longleftrightarrow} w)
-
\mathbb{P}(A \cup B_z \stackrel{\ge 0}{\longleftrightarrow} w)
}{
\mathbb{P}(0 \stackrel{\ge 0}{\longleftrightarrow} w)
} \\
=\;&
\lim_{\|w\|\to\infty}
\frac{
\mathbb{P}(A \stackrel{\ge 0}{\longleftrightarrow} B_z\stackrel{\ge 0}{\longleftrightarrow} w)
}{
\mathbb{P}(0 \stackrel{\ge 0}{\longleftrightarrow} w)
}=
\lim_{\|w\|\to\infty}
\frac{
\mathbb{P}(A \longleftrightarrows B_z\longleftrightarrows w)
}{
\mathbb{P}(0 \longleftrightarrows w)
}.\notag
\end{align}
Therefore, we need to compute the asymptotics of $\mathbb{P}(A \longleftrightarrows B_z\longleftrightarrows w)$ as $\|w\|\gg\|z\|\to\infty$ (see Proposition \ref{prop:three sets} for the precise statement). The subsequent proof is inspired by the annular construction in the proof of IIC convergence (see \cite[Section 3]{CaiDing2024incipient} for more details) where two-point (set) connection events were considered. In our setting, we need to handle triple-connection events. 

\subsection{Cluster-Decomposition Approximation}
In this subsection, we approximate the probability of the connection event by a product of kernels associated with successively distant separating annuli. To this end, we introduce a good event on which the connections between successive annuli behave like a Markov exploration process.

We start with notations. For $r<s$, let $\mathcal L_{1/2}[r,s]$ be the collection of loops in $\mathcal L_{1/2}$ meeting both $\mathbf B(r)$ and $\partial\mathbf B(s)$. For simplicity, we denote 
\[
\mathbf{H}^{A,B_z,\triangle}:=\{A\longleftrightarrows B_z\longleftrightarrows\triangle\},
\]
Here $B_z=z+B$, and $\triangle$ is either $w$ or $\varnothing$. The latter event is understood as $\{A\longleftrightarrows B_z\}$. Let $n_A$ be a large integer such that $A\subset \mathbf B(n_A)$, and the integer $\lambda>1$ be sufficiently large. Define $n_0:=\lceil\lambda^2 n_{A}^{1\vee \frac{d-4}2}\rceil$. For each $i\ge 1$, define $n_i$ inductively by
\begin{equation}\label{eq:ni}
    n_{i}=n_{i}(n_0,\lambda):=\lceil\lambda^2i^4n_{i-1}^{1\vee \frac{d-4}2}\rceil.
\end{equation} 
Let $K$ be a large integer, and we denote $m:=n_{6K+9}$. We assume that $\|z\|\ge \lambda^2m^{1\vee \frac{d-4}{2}}$ and $\|w\|\ge \lambda^2\|z\|^{1\vee \frac{d-4}2}$.

Throughout this section, \(\circ\) denotes disjoint occurrence with respect to individual loops, namely \(\circ_L\) in Section \ref{subsec:BK}. The witnessing families have no loop in common, although their ranges may intersect. For any integer $k\in[0,K]$, we define the following bad events (their role is explained after \eqref{eq:G}):
\begin{equation}\label{eq:F1}
    \mathbf{F}_k^{A,B_z,\triangle,(1)}:=\mathbf{H}^{A,B_z,\triangle}\cap[\{\mathcal L_{1/2}[n_{6k},n_{6k+1}]\ne \varnothing\}\cup\{\mathcal L_{1/2}[n_{6k+3},n_{6k+4}]\ne \varnothing\}].
\end{equation}
\begin{align}\label{eq:F2}
    \mathbf{F}_k^{A,B_z,\triangle,(2)}:=\bigcup_{l=6k+1}^{6k+2}\big [(\mathbf{H}^{A,B_z,\triangle}&\circ\{\mathbf B(n_{l})\longleftrightarrows \partial \mathbf B(n_{l+1})\})\notag\\
    &\cup(\mathbf{H}^{\mathbf B(n_l),B_z,\triangle}\circ\{A\longleftrightarrows \partial \mathbf B(n_{l+1})\})\big].
\end{align}
For the triple connection we also exclude the event
\begin{equation}\label{eq:E K}
    E_K:=\{B_z\longleftrightarrows\mathbf B(n_{6K+1})\}\circ\{w\longleftrightarrows\mathbf B(n_{6K+1})\}.
\end{equation}
For $\triangle=\varnothing$, $E_K=\varnothing$. We then denote the good event 
\begin{equation}\label{eq:G}
\mathbf{G}_K^{A,B_z,\triangle}:=\mathbf{H}^{A,B_z,\triangle}\Big\backslash\left(E_K\cup\bigcup_{0\le k\le K}(\mathbf{F}_k^{A,B_z,\triangle,(1)}\cup \mathbf{F}_k^{A,B_z,\triangle,(2)})\right).
\end{equation}
Heuristically, the annuli $\mathbf B(n_{6k+1})\setminus\mathbf B(n_{6k})$ and
$\mathbf B(n_{6k+4})\setminus\mathbf B(n_{6k+3})$ serve as buffers on both sides of
the annulus $\mathbf B(n_{6k+3})\setminus\mathbf B(n_{6k+1})$, in which we shall
explore the loop clusters crossing it. Two things can spoil the product structure
that we are after. First, a single loop may cross a buffer annulus; then the
clusters explored in different annuli are not built from disjoint collections of
loops, and their explorations are not independent. This is the event
$\mathbf{F}_k^{A,B_z,\triangle,(1)}$. Second, two distinct exposed components may cross the same half of the explored annulus. A chain carrying the required connection either avoids one of these components or visits both in succession. This is the event $\mathbf{F}_k^{A,B_z,\triangle,(2)}$. On
the good event, neither happens for any $k\le K$: each explored annulus is crossed
by exactly one cluster, and consecutive crossing clusters are connected only through
loops lying between them. The exploration from annulus to annulus then behaves like
a Markov chain, which leads to the product of kernels in \eqref{eq:integral}. 

We now claim that both
bad events are rare relative to $\mathbf{H}^{A,B_z,\triangle}$: a loop crossing an
annulus of large aspect ratio is unlikely, and by the BK inequality a disjoint
additional crossing costs the small crossing probability of the annulus; the rapid
growth \eqref{eq:ni} of the scales makes these costs summable in $k$. This is summarized in the following proposition.
%show that the good event $\mathbf{G}_K^{A,B_z,\triangle}$ has almost full probability relative to $\mathbf{H}^{A,B_z,\triangle}$.
\begin{prop}\label{prop:G almost full}
    There exists a positive constant $C=C(A,B,d)<\infty$ such that, for fixed $\lambda, K$, all sufficiently large $\|z\|$ and $\|w\|/\|z\|$, 
    \begin{equation}\label{eq:G almost full}
    (1-C\lambda^{-1})\mathbb P\left(\mathbf{H}^{A,B_z,\triangle}\right)\le \mathbb P\left(\mathbf{G}_K^{A,B_z,\triangle}\right)\le \mathbb P\left(\mathbf{H}^{A,B_z,\triangle}\right).
    \end{equation}
\end{prop}
\begin{proof}
    We only prove the case $\triangle=w$; the case for $\triangle=\varnothing$ is similar. We will separately show that $\mathbb P\left(E_K\right)$, $\mathbb P\left(\mathbf{F}^{A,B_z,w,(1)}_k\right)$ and $\mathbb P\left(\mathbf{F}^{A,B_z,w,(2)}_k\right)$ are negligible compared with $\mathbb P\left(\mathbf{H}^{A,B_z,w}\right)$.

    We first consider $\mathbb P\left(E_K\right)$. By the IIC two-point lower bound \eqref{eq:IICtwopoint} and Proposition \ref{prop:IIC}, for large $\|z\|$ and $\|w\|/\|z\|$,
    \begin{equation}\label{eq:H A B w upper}
        \mathbb P\left(\mathbf H^{A,B_z,w}\right)\gtrsim_{A,B}\|z\|^{-\alpha_d}\|w\|^{2-d}.
    \end{equation}
     By the BK inequality \eqref{eq:BKR}, Proposition \ref{twosets} and \eqref{eq:box Gcap},
\begin{equation}\label{eq:E K upper}
    \mathbb P\left(E_K\right)\lesssim_{A,B} n_{6K+1}^{2\alpha_d}\|z\|^{2-d}\|w\|^{2-d}=o(\mathbb P\left(\mathbf H^{A,B_z,w}\right)).
\end{equation}

We then deal with the bad event $\mathbf{F}^{A,B_z,w,(1)}_k$. By \cite[Lemma 5.1]{DingCai2026quasi}, there exist $C_1(d),C_2(d)>0$ such that for all $l\ge 0$,
\begin{align}\label{eq:large loop}
    \mathbb P&\left(\mathbf{H}^{A,B_z,w}\cap\{\mathcal L_{1/2}[n_{l},n_{l+1}]\ne \varnothing\}\right)
    \le 
    C_1\cdot \left(\frac{n_l}{n_{l+1}}\right)^{d-2}\cdot\mathbb P\left(A\longleftrightarrows\partial \mathbf B\left(\frac{n_{l}}{C_2}\right)\right)\notag\\
    &\times \Big[\mathbb P\left(\mathbf B(C_2n_{l+1})\longleftrightarrows B_z\longleftrightarrows w\right)+\mathbb P\left(\mathbf B(C_2n_{l+1})\longleftrightarrows B_z\right)\cdot\mathbb P\left(\mathbf B(C_2n_{l+1})\longleftrightarrows w\right)\Big].
\end{align}
By the one-arm estimates \eqref{eq:crossing}, one has \[\mathbb P\left(A\longleftrightarrows\partial \mathbf B\left(\frac{n_{l}}{C_2}\right)\right)\le \mathbb P\left(\mathbf B(n_A)\longleftrightarrows\partial \mathbf B\left(\frac{n_{l}}{C_2}\right)\right) \lesssim n_A^{\alpha_d}n_l^{-\beta_d}.\] Applying Proposition \ref{prop:three-point} we obtain that
\[
\mathbb P\left(\mathbf B(C_2n_{l+1})\longleftrightarrows B_z\longleftrightarrows w\right)\le \sum_{z'\in B_z}\mathbb P\left(\mathbf B(C_2n_{l+1})\longleftrightarrows z'\longleftrightarrows w\right)\lesssim |B| n_{l+1}^{\alpha_d}\|z\|^{-\alpha_d}\|w\|^{2-d}.
\]
Noting that $P\left(\mathbf B(C_2n_{l+1})\longleftrightarrows w\right)\lesssim n_{l+1}^{\alpha_d}\|w\|^{2-d}$, and $P\left(\mathbf B(C_2n_{l+1})\longleftrightarrows B_z\right)\lesssim |B|n_{l+1}^{\alpha_d}\|z\|^{2-d}$. Combining the preceding estimates and plugging them into \eqref{eq:large loop} then yields that for some constants $C_3(A,B,d)$,$C_4(A,B,d)>0$,
\begin{align}
\mathbb P\left(\mathbf{H}^{A,B_z,w}\cap\{\mathcal L_{1/2}[n_{l},n_{l+1}]\ne \varnothing\}\right)&\le C_3\cdot n_l^{\alpha_d}n_{l+1}^{-\beta_d}\|z\|^{-\alpha_d}\|w\|^{2-d}\notag\le C_4\lambda^{-1}(l+1)^{-2}\mathbb P\left(\mathbf H^{A,B_z,w}\right).\notag
\end{align}
Thus, taking the union bound, we obtain
\begin{equation}\label{eq:F 1 bound}
    \mathbb P\left(\bigcup_{0\le k\le K}\mathbf{F}^{A,B_z,w,(1)}_k\right)\le C_4\lambda^{-1}\sum_{k\ge 1}k^{-2}\mathbb P\left(\mathbf H^{A,B_z,w}\right)\le 2C_4\lambda^{-1}\mathbb P\left(\mathbf H^{A,B_z,w}\right).
\end{equation}

We next bound the bad event $\mathbf F^{A,B_z,w,(2)}_k$. For all $l\ge0$ by the BK inequality \eqref{eq:BKR}, \cite[(1.3)-(1.8)]{DingCai2026quasi} and Lupu's isomorphism theorem, one has
\begin{align}
\mathbb P&\left(\mathbf{H}^{A,B_z,w}\circ\{\mathbf B(n_{l})\longleftrightarrows \partial \mathbf B(n_{l+1})\}\right)\notag\\&\le 2\mathbb P\left(\mathbf{H}^{A,B_z,w}\right)\mathbb P\left(\mathbf B(n_{l})\longleftrightarrows \partial \mathbf B(n_{l+1})\right)\lesssim \lambda^{-1}(l+1)^{-2}\mathbb P\left(\mathbf{H}^{A,B_z,w}\right),\notag
\end{align}
and the bound for $\mathbb P\left(\mathbf{H}^{\mathbf B(n_l),B_z,w}\circ\{A\longleftrightarrows \partial \mathbf B(n_{l+1})\}\right)$:
\begin{align}
    \mathbb P\left(\mathbf{H}^{\mathbf B(n_l),B_z,w}\circ\{A\longleftrightarrows \partial \mathbf B(n_{l+1})\}\right)\le 2 \mathbb P\left(\mathbf{H}^{\mathbf B(n_l),B_z,w}\right)\mathbb P\left(A\longleftrightarrows \partial \mathbf B(n_{l+1})\right)\notag\\
    \lesssim n_l^{\alpha_d}\|z\|^{-\alpha_d}\|w\|^{2-d}n_{l+1}^{-\beta_d}\lesssim \lambda^{-1}(l+1)^{-2}\mathbb P\left(\mathbf{H}^{A,B_z,w}\right).\notag
\end{align}
Therefore, for some $C_5(d)>0$,
\begin{equation}\label{eq:F 2 bound}
    \mathbb P\left(\bigcup_{0\le k\le K}\mathbf{F}^{A,B_z,w,(2)}_k\right)\le C_5\lambda^{-1}\sum_{k\ge 1}k^{-2}\mathbb P\left(\mathbf H^{A,B_z,w}\right)\le 2C_5\lambda^{-1}\mathbb P\left(\mathbf H^{A,B_z,w}\right).
\end{equation}
Combining \eqref{eq:E K upper}, \eqref{eq:F 1 bound} and \eqref{eq:F 2 bound} concludes the proof.
\end{proof}

For brevity, we denote $\mathbf{B}_k:=\mathbf B(n_{6k+3})\setminus \mathbf B(n_{6k+1})$ and $\widehat{\mathbf{B}}_k:=\mathbf B(n_{6k+4})\setminus \mathbf B(n_{6k})$ for $k \ge 0$, and denote $\mathbf{B}^{\diamond}_K:=\widetilde{\mathbb Z}^d\setminus \mathbf B(n_{6K+1})$, and $\widehat{\mathbf{B}}^{\diamond}_K:=\widetilde{\mathbb Z}^d\setminus \mathbf B(n_{6K})$. For any $k\ge 0$, we define the following
exploration process inductively:

\begin{itemize}
    \item \textbf{Step 0:} Set $\mathcal{C}_0=\partial \mathbf B(n_{6k+2}).$
    \item \textbf{Step \(j\) (\(j\geq 1\)):}
    Given \(\mathcal{C}_{j-1}\), define \(\mathcal{C}_j\) as the union
    of \(\mathcal{C}_{j-1}\) and the ranges of all loops in
    \(\mathcal{L}_{1/2}\) that intersect
    \(\mathcal{C}_{j-1}\cap\mathbf{B}_k\). If \(\mathcal{C}_j=\mathcal{C}_{j-1}\), stop the construction and
    define $\mathfrak{C}_{k}:=\mathcal{C}_j$;
    otherwise, i.e.,
    \(\mathcal{C}_{j-1}\subsetneq\mathcal{C}_j\), proceed to the
    next step.
\end{itemize}

We denote by \(\widehat{\mathfrak{C}}_{k}\) the analog of
\(\mathfrak{C}_{k}\) obtained by the same construction but restricting
the loops to $\mathcal{L}_{1/2}
\cdot
\mathbf{1}_{\operatorname{ran}(\ell)
\subset\widehat{\mathbf{B}}_k}.$ Moreover, if there is exactly one cluster in
\(\widehat{\mathfrak{C}}_{k}\) crossing \(\mathbf{B}_k\), then we
denote this cluster by \(\widehat{\mathcal C}_{k}\); otherwise, if there
is no crossing cluster or if there are multiple crossing clusters, we
set $\widehat{\mathcal C}_{k}=\varnothing$ for completeness. At the terminal exploration, let \(\widehat{\mathcal C}_K^\diamond\) be the unique exposed component meeting \(B(n_{6K+1})\), and set it to \(\varnothing\) if there is no such component or more than one. For any \(k\ge 0\), let $\check{\mathfrak{C}}_k
:=\widehat{\mathfrak{C}}_k\cap\mathbf{B}_k.$ For convenience, we set $\widehat{\mathcal C}_{-1}:=\{0\}$ and $\check{\mathfrak{C}}_{-1}:=\varnothing.$ We may define $\mathfrak C_K^{\diamond}$, $\widehat{\mathfrak C}_K^{\diamond}$, $\widehat{\mathcal C}_K^{\diamond}$ and $\check{\mathfrak{C}}_K^{\diamond}$ analogously. Note that
\(\{\widehat{\mathfrak{C}}_k\}_{0\leq k\leq K-1}\) and $\widehat{\mathfrak{C}}_K^{\diamond}$ are independent since $\widehat{\mathfrak{C}}_k\subset\widehat{\mathbf{B}}_k
$ for all $ 0\leq k\leq K-1,$ and \(\widehat{\mathfrak{C}}_K^{\diamond}\subset\widehat{\mathbf{B}}_K^{\diamond}\).

For some \(D_0,\ldots,D_{K-1},D_K^{\diamond}\subset\widetilde{\mathbb{Z}}^d\), denote $\check{D}_k:=D_k\cap\mathbf{B}_k$, and $\check{D}_K^\diamond:=D_K^\diamond\cap\mathbf{B}_K^\diamond$. We define the integral $ \mathbb I\left(n_0,\lambda,K,A,B_z,\triangle\right)$ as follows:
\begin{equation}\label{eq:integral}
    \begin{split}
        &\int_{\widehat{\mathcal C}_k \neq \varnothing,\forall 0\le k\le K-1;\widehat{\mathcal C}_K^\diamond\ne \varnothing;\widehat{\mathbf H}_{K}^{B_z,\triangle}}
\mathbb{P}\left(A \overset{(\check{D}_0)}{\longleftrightarrows} D_0\right)
\prod_{k=0}^{K-2}
\mathbb{P}\left(D_k \overset{(\check{D}_k\cup\check{D}_{k+1})}{\longleftrightarrows}
D_{k+1}\right)\\
&\qquad\qquad\mathbb{P}\left(D_{K-1} \overset{(\check{D}_{K-1}\cup\check{D}^\diamond_{K})}{\longleftrightarrows}
D^\diamond_{K}\right)
d\widehat{\mu}_0(D_0)\cdots d\widehat{\mu}_{K-1}(D_{K-1})d\widehat{\mu}_{K}^\diamond(D_{K}^\diamond). 
    \end{split}
\end{equation}
Here, $\{\widehat{\mu}_k\}_{0\leq k\leq K-1}$ are the probability
measures of $\{\widehat{\mathfrak{C}}_k\}_{0\leq k\leq K-1}$, and $\widehat{\mu}_K^\diamond$ is the probability
measure of $\widehat{\mathfrak{C}}_K^\diamond$. $\widehat{\mathbf H}_{K}^{B_z,\triangle}$ will be defined in the following context.

The following proposition implies that $\mathbb I(\cdot)$ well approximates $\mathbb P(\mathbf {H}^{A,B_z,\triangle})$.

\begin{figure}[ht]
    \centering
\includegraphics[width=.68\linewidth]{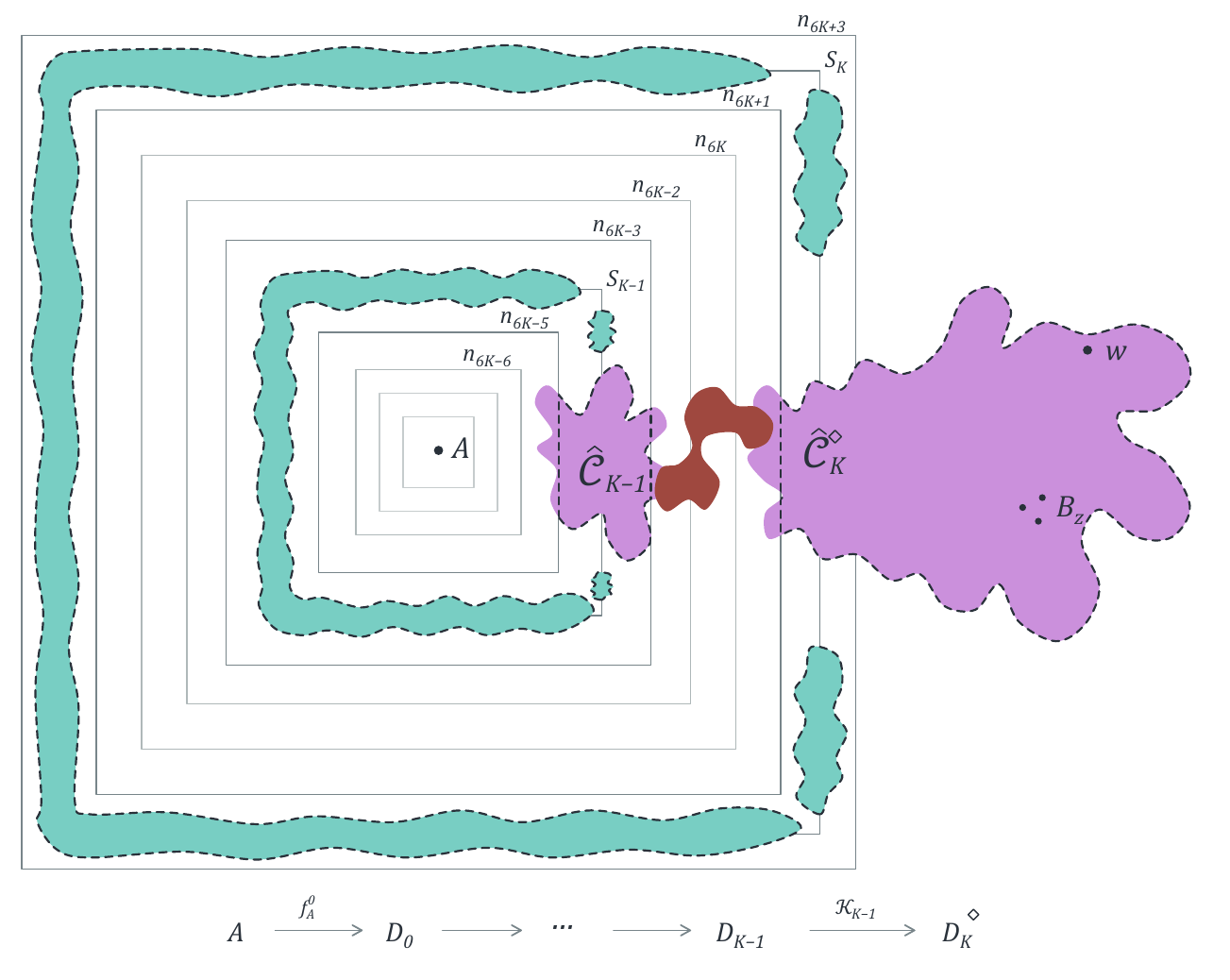}
    \caption{The last two explorations in a schematic square slice. The connector lies between
    \(S_{K-1}\) and \(S_K\), and the terminal cluster meets \(B_z\) and
    \(w\) in the case shown. The arrows below give the order of the factors in \eqref{eq:integral}, before integration over the independent states. }
    \label{fig:gff-annular-chain}
\end{figure}

\begin{prop}\label{prop:H I}
There exists a positive constant $C=C(A,B,d)<\infty$ such that,
    \begin{equation}\label{eq:H I}
        (1-C\lambda^{-1})\mathbb P\left(\mathbf H^{A,B_z,\triangle}\right)\le \mathbb I\left(n_0,\lambda,K,A,B_z,\triangle\right)\le \mathbb P\left(\mathbf H^{A,B_z,\triangle}\right).
    \end{equation}
\end{prop}

\begin{proof}
According to the construction, on the event \(\mathbf G_K^{A,B_z,\triangle}\), the following events occur:
\begin{enumerate}
    \renewcommand{\labelenumi}{(\alph{enumi})}

    \item $\mathfrak{C}_{k}=\widehat{\mathfrak{C}}_k$ for all $0\leq k\leq K-1$ and $\mathfrak{C}_{K}^{\diamond}=\widehat{\mathfrak{C}}_K^{\diamond}$, since $\mathbf{F}_k^{A,B_z,\triangle,(1)}$ does not occur on the good event (see \eqref{eq:F1}), no loop crosses $\mathbf B(n_{6k+1})\setminus \mathbf B(n_{6k})$ or $\mathbf B(n_{6k+4})\setminus \mathbf B(n_{6k+3}).$
    \item For each \(0\leq k\leq K-1\), there is exactly one cluster in
    \(\mathfrak{C}_{k}\) crossing \(\mathbf{B}_k\), which is equal to \(\widehat{\mathcal C}_k\). This is because \(\mathbf{F}_k^{A,B_z,\triangle,(2)}\) (see \eqref{eq:F2}) does not occur.
    \item $A$ is connected to $\widehat{\mathcal C}_0$ by loops avoiding $\check{\mathfrak C}_0$. For \(0\leq k\leq K-2\), \(\widehat{\mathcal C}_k\) and
    \(\widehat{\mathcal C}_{k+1}\) are connected by the loops in
    \(\mathcal{L}_{1/2}\) disjoint from $\check{\mathfrak{C}}_k
    \cup
    \check{\mathfrak{C}}_{k+1}.$ \(\widehat{\mathcal C}_{K-1}\) and
    \(\widehat{\mathcal C}^{\diamond}_{K}\) are connected by the loops in
    \(\mathcal{L}_{1/2}\) disjoint from $\check{\mathfrak{C}}_{K-1}
    \cup
    \check{\mathfrak{C}}_{K}^{\diamond}.$ This follows from Events (a) and (b).
    \item $\widehat{\mathcal C}_K^{\diamond}\cap B_z\neq\varnothing$ and $\triangle\in \widehat{\mathcal C}^{\diamond}_K$, since $\mathcal{C}_A
    \subset
    \widehat{\mathcal C}^{\diamond}_K\cup \mathbf B(m)$. We denote this event by \(\widehat{\mathbf H}_{K}^{B_z,\triangle}\).
\end{enumerate}

We first verify (b) and (d). Follow a chain from \(B_z\) to \(A\) and, when \(\triangle=w\), one from \(w\) to \(A\) in the same cluster. Stop each chain at its first loop hitting \(\mathbf B(n_{6K+1})\). By (a), the stopped chains are exposed in the terminal exploration, and when there are two, they share a loop since \(E_K\) does not occur. Thus, a terminal component \(T\) meets the inner ball and all required targets. For \(k<K\), a chain from \(A\) to \(T\) also gives a crossing of \(B_k\), by taking the segment from the last inner visit before the first outer hit.

Since every exposed component meets the starting sphere, it remains to rule out two components crossing the same half-annulus. At \(K\), take \(T\) as one of these components. Contract the two components in the loop-intersection graph, and also \(T\) if \(k<K\), and take a simple path from \(A\) to \(T\). If this path avoids one component, we obtain \(\mathbf{H}^{A,B_z,\triangle}\circ\{\mathbf B(n_{l})\longleftrightarrows \partial \mathbf B(n_{l+1}\). Otherwise, extending the initial segment inside the first component to \(\partial \mathbf B(n_{\ell+1})\), and the final segment inside the second to \(\mathbf B(n_\ell)\), gives \(\mathbf{H}^{\mathbf B(n_l),B_z,\triangle}\circ\{A\longleftrightarrows \partial \mathbf B(n_{l+1})\}\). Both alternatives are excluded by \eqref{eq:F2}, which proves (b) and (d).

It is worth mentioning that for any $0\le k\le K-1$, the loops used to connect \(\widehat{\mathcal C}_k\) and
    \(\widehat{\mathcal C}_{k+1}\) (in Event (c)) are contained in
    \(\check{\mathbf{B}}_k^{+}\), where $\check{\mathbf{B}}_{-1}^{+}:=\check{B}(n_2)$ and $\check{\mathbf{B}}_k^{+}
    :=
    \check{B}(n_{6k+8})
    \setminus
    \check{B}(n_{6k+2})$ for $k\geq0.$
    Thus, for different \(k\), these different collections of loops are
    independent of each other, since $\left\{
        \check{\mathbf{B}}_k^{+}
    \right\}_{-1\leq k\leq K-1}$ are disjoint. 
    
 Conditioned on $\bigcap_{0\leq k\leq K-1}
    \left\{
        \widehat{\mathfrak{C}}_k=D_k
    \right\}\cap\{\widehat{\mathfrak{C}}_K^{\diamond}=D_K^{\diamond}\}$ for some \(D_0,\ldots,D_{K-1},D_K^{\diamond}\subset\widetilde{\mathbb{Z}}^d\), the distribution of
    loops that are not used in the construction of $\left\{
        \widehat{\mathfrak{C}}_k
    \right\}_{0\leq k\leq K-1}$ and $\widehat{\mathfrak C}_K^{\diamond}$ is given by $\mathcal{L}_{1/2}^{
        \bigcup_{0\leq k\leq K-1}
        \check{D}_k
    \cup \check{D}_K^{\diamond}}$. Consequently, we obtain that
\begin{equation}\label{eq:G I}
    \mathbb P\left(\mathbf{G}_K^{A,B_z,\triangle}\right)\le \mathbb I\left(n_0,\lambda,K,A,B_z,\triangle\right).
\end{equation}
Applying Proposition \ref{prop:G almost full} to \eqref{eq:G I}, we obtain the lower bound in \eqref{eq:H I}.

For the upper bound in \eqref{eq:H I}, noting that the occurrence of  $\widehat{\mathbf H}_{K}^{B_z,\triangle}$, $\left\{
A\overset{(\check{\mathfrak{C}}_0)}{\longleftrightarrows}
\widehat{\mathfrak{C}}_0
\right\}$,\\ $
\bigcap_{0\leq k\leq K-1}
\left\{
\widehat{\mathfrak{C}}_k
\overset{
(\check{\mathfrak{C}}_k\cup\check{\mathfrak{C}}_{k+1})
}{\longleftrightarrows}
\widehat{\mathfrak{C}}_{k+1}
\right\}$, and $\left\{
\widehat{\mathfrak{C}}_{K-1}
\overset{
(\check{\mathfrak{C}}_{K-1}\cup\check{\mathfrak{C}}_{K}^\diamond)
}{\longleftrightarrows}
\widehat{\mathfrak{C}}_{K}^\diamond
\right\}$  implies $\mathbf{H}^{A,B_z,\triangle}$, one has
\begin{equation}\label{eq:I H}
    \mathbb I\left(n_0,\lambda,K,A,B_z,\triangle\right)\le \mathbb P\left(\mathbf H^{A,B_z,\triangle}\right).\qedhere
\end{equation}
Thus, combining \eqref{eq:G I}, \eqref{eq:I H} and Proposition \ref{prop:G almost full}, we complete the proof.
\end{proof}

\subsection{The Hopf's contraction}
In this subsection, we use Hopf’s contraction theorem to force the oscillation of the ratio of $\mathbb I\left(n_0,\lambda,K,A,B_z,\triangle\right)$ to $\mathbb I\left(n_0,\lambda,K,0,B_z,\triangle\right)$ to decay along the annuli chain. 

We first recall a special case of the Hopf's contraction theorem (see \cite[Theorem 1]{hopf1963inequality}).
\begin{lemma}{\cite[Lemma 3.7]{CaiDing2024incipient}}\label{lem:Hopf}
    Let $\mathbf X$ and $\mathbf Y$ be two spaces, where $\mathbf Y$ is equipped with a $\sigma$-finite
measure $\mu_{\mathbf Y}$. Let $\mathcal{K}: \mathbf X \times \mathbf Y \to (0,\infty)$ be a positive
kernel. Define the linear operator $\mathcal{K}f(\cdot)$ as
\[
\mathcal{K}f(x) := \int_{\mathbf Y} \mathcal{K}(x,y) f(y)\, d\mu_{\mathbf Y}(y),
\]
For any function $f:\mathbf Y \to [0,\infty)$.

If there exists $\kappa > 0$ such that
\begin{equation}\label{eq:kappa}
\frac{\mathcal{K}(x,y)\mathcal{K}(x',y')}
     {\mathcal{K}(x,y')\mathcal{K}(x',y)}
\leq \kappa^2,
\qquad
\forall x,x' \in \mathbf X \text{ and } y,y' \in \mathbf Y,
\end{equation}
then for any two functions $f_1:\mathbf Y \to [0,\infty)$ and
$f_2:\mathbf Y \to (0,\infty)$, one has
\begin{equation}
\operatorname{osc}\!\left(\frac{\mathcal{K}f_1}{\mathcal{K}f_2}\right)
\leq
\frac{\kappa-1}{\kappa+1}
\cdot
\operatorname{osc}\!\left(\frac{f_1}{f_2}\right),
\end{equation}
where $\operatorname{osc}(g)$ for $g:\mathbf Z \to [0,\infty)$ is defined as
\[
\operatorname{osc}(g)
:=
\sup_{z_1,z_2 \in \mathbf Z}
\left|g(z_1)-g(z_2)\right|.
\]
\end{lemma}

For any finite set $D=\{0\}$ or $A$, denote $f^0_D(D_0):=\mathbb P\left(D \overset{(\check{D}_0)}{\longleftrightarrows} D_0\right)$. The initial ratio is uniformly bounded, since $\check D_0\cap \mathbf B(n_A)= \varnothing$,
\eqref{eq:killed-two-point} and domain monotonicity of the Green's function give,
for each $a\in A$,
\[
    \mathbb P^{\check D_0}
    (0\overset{\ge 0}{\longleftrightarrow}a)\geq c_a>0,
\]
uniformly in $D_0$. By Gaussian FKG and \eqref{eq:iso ineq},
\[
    f_{\{0\}}^0(D_0)
    \geq
    \mathbb P^{\check D_0}
    (0\xleftrightarrow{\geq0}D_0)
    \geq
    c_a\,\mathbb P^{\check D_0}
    (a\xleftrightarrow{\geq0}D_0)
    \geq
    \frac{c_a}{2}\,
    \mathbb P
    (a\overset{(\check{D}_0)}{\longleftrightarrows}D_0).
\]
A union bound over $a\in A$ therefore yields
\[
    \frac{f_A^0(D_0)}{f_{\{0\}}^0(D_0)}
    \leq 2\sum_{a\in A}c_a^{-1}.
\]
We consider spaces $\mathbf X_k:=\{\widehat{\mathcal C}_k\ne \varnothing\}$ and kernels $\mathcal K_k(D_k,D_{k+1}):=\mathbb{P}\left(D_k\overset{(\check{D}_k\cup\check{D}_{k+1})}{\longleftrightarrows} D_{k+1}\right)$ for all $k\ge 0$. By the quasi-multiplicativity in \cite[Theorem 1.1]{DingCai2026quasi}, $\mathcal K_k$ satisfies the condition in \eqref{eq:kappa} with some $\kappa=\kappa(d)>0$. Indeed, note that on the event $\{\widehat{\mathcal C}_k\ne \varnothing,\widehat{\mathcal C}_{k+1}\ne \varnothing\}$, one has $\widehat{\mathfrak C}_{k}\subset \mathbf B(n_{6k+4})$ and $\widehat{\mathfrak C}_{k+1}\subset \mathbf B(n_{6k+6})^c$, which implies the quasi-multiplicativity. Thus, for any $m\ge 1$ applying Lemma \ref{lem:Hopf} for $m$ times, we have 
\begin{equation}\label{eq:K osc}
\operatorname{osc}\left(\frac{\mathcal K_{m-1}\cdots\mathcal K_0 f^0_A}{\mathcal K_{m-1}\cdots\mathcal K_0 f^0_{\{0\}}}\right)\le \left(\frac{\kappa -1}{\kappa+1}\right)^m\cdot \operatorname{osc}\left(\frac{f_A^0}{f_{\{0\}}^0}\right).
\end{equation}
Each ratio at step $m+1$ is a weighted average of the ratios at step $m$, with weights given by the kernel and the positive denominator at step $m$. Hence the closed intervals between the infimum and supremum of these ratios are nested. By \eqref{eq:K osc}, their lengths decrease to zero, so their intersection is a single point $\zeta_A(\lambda)$, i.e.
\begin{equation}\label{eq:K uniform}
    \lim_{m\to\infty}\frac{\mathcal K_{m-1}\cdots\mathcal K_0 f^0_A}{\mathcal K_{m-1}\cdots\mathcal K_0 f^0_{\{0\}}}=\zeta_A(\lambda).
\end{equation}
Noting that
\begin{align}
\mathbb I\left(n_0,\lambda,K,A,B_z,\triangle\right)=&\int_{\widehat{\mathcal C}_{K-1}\ne \varnothing;\widehat{\mathcal C}_K^\diamond\ne \varnothing;\widehat{\mathbf H}_K^{\diamond}}\mathcal K_{K-2}\cdots\mathcal K_0 f^0_A(D_{K-1})\notag\\
&\mathbb{P}\left(D_{K-1} \overset{(\check{D}_{K-1}\cup\check{D}^\diamond_{K})}{\longleftrightarrows} D^\diamond_{K}\right)
 d\widehat{\mu}_{K-1}(D_{K-1})d\widehat{\mu}_{K}^\diamond(D_{K}^\diamond).\notag
\end{align}
Thus, by \eqref{eq:K osc} and \eqref{eq:K uniform}, we obtain
\[
    \zeta_A(\lambda)-\left(\frac{\kappa -1}{\kappa+1}\right)^m\cdot \operatorname{osc}\left(\frac{f_A^0}{f_{\{0\}}^0}\right)\le \frac{\mathbb I\left(n_0,\lambda,K,A,B_z,\triangle\right)}{\mathbb I\left(n_0,\lambda,K,0,B_z,\triangle\right)}\le \zeta_A(\lambda)+\left(\frac{\kappa -1}{\kappa+1}\right)^m\cdot \operatorname{osc}\left(\frac{f_A^0}{f_{\{0\}}^0}\right).
\]
With $\lambda$ and $m=K-1$ fixed, let $\|w\|\to\infty$ first and then $\|z\|\to\infty$. Combining the two bounds and Proposition \ref{prop:H I}, then taking $K\to\infty$ to remove the contraction error gives, for $\triangle\in\{w,\varnothing\}$,
\begin{align}\label{eq:H zeta lambda}
(1-\delta_{\lambda})\zeta_A(\lambda)\le&\liminf_{\|z\|\to\infty}\liminf_{\|w\|\to\infty}\frac{\mathbb P\left(\mathbf H^{A,B_z,\triangle}\right)}{\mathbb P\left(\mathbf H^{0,B_z,\triangle}\right)}\notag\\
\le &\limsup_{\|z\|\to\infty}\limsup_{\|w\|\to\infty}\frac{\mathbb P\left(\mathbf H^{A,B_z,\triangle}\right)}{\mathbb P\left(\mathbf H^{0,B_z,\triangle}\right)}\le \frac {\zeta_A(\lambda)}{1-\delta_{\lambda}}
\end{align}
where $\delta_{\lambda}=O(\lambda^{-1})$. Consider the case $\triangle=\varnothing$ and applying Proposition \ref{twosets}, we have
\[
(1-\delta_{\lambda})\zeta_A(\lambda)\le \mathrm{Gcap}(A)\le \frac {\zeta_A(\lambda)}{1-\delta_{\lambda}},
\]
which implies that $\lim_{\lambda\to\infty}\zeta_A(\lambda)=\mathrm{Gcap}(A)$. Let $\lambda\to\infty$ in \eqref{eq:H zeta lambda} concludes the following proposition.

\begin{prop}\label{prop:three sets}
    For $d\ge 3$ with $d\ne 6$ and any nonempty finite sets $U,V\subset \widetilde{\mathbb Z}^d$, one has
    \begin{equation}\label{eq:far three points}
        \lim_{\|z\|\to\infty}\lim_{\|w\|\to\infty}\frac{\mathbb{P}(U \longleftrightarrows V_z\longleftrightarrows w)}{\mathbb{P}(0 \longleftrightarrows V_z\longleftrightarrows w)}=\mathrm{Gcap}(U).
    \end{equation}
\end{prop}

\subsection{Proof of Theorem \ref{thm:IIChitting}}
\begin{proof}[Proof of Theorem \ref{thm:IIChitting}]
    We first prove \eqref{eq:IIChitting}. By the definition of IIC and Lupu's isomorphism theorem, for any finite set $D\subset \widetilde{\mathbb Z}^d$,
\begin{equation}\label{eq:loop IIC hitting}
\mathbb{P}_{d,\,{\rm IIC}}^z(\mathcal{C}_\infty(z) \cap D \neq \varnothing)=\lim_{\|w\|\to\infty}
\frac{
\mathbb{P}(D \stackrel{\ge 0}{\longleftrightarrow} z\stackrel{\ge 0}{\longleftrightarrow} w)
}{
\mathbb{P}(z \stackrel{\ge 0}{\longleftrightarrow} w)
}=\lim_{\|w\|\to\infty}
\frac{
\mathbb{P}(D \longleftrightarrows z\longleftrightarrows w)
}{
\mathbb{P}(z \longleftrightarrows w)
}.
\end{equation}
Considering cases $D=A$ and $D=\{0\}$ in the above formula, dividing the two equations yields
\[
\lim_{\|z\| \to \infty} \frac{\mathbb{P}_{d,\,{\rm IIC}}^z(\mathcal{C}_\infty(z) \cap A \neq \varnothing)}{\mathbb{P}_{d,\,{\rm IIC}}^z(0 \in \mathcal{C}_\infty(z))} =\lim_{\|z\|\to\infty}\lim_{\|w\|\to\infty}
\frac{
\mathbb{P}(A \longleftrightarrows z\longleftrightarrows w)
}{
\mathbb{P}(0 \longleftrightarrows z\longleftrightarrows w)
}=\mathrm{Gcap}(A).
\]
The last equality is precisely the case $U=A,V=\{0\}$ in Proposition \ref{prop:three sets}.

We next prove the derivative formula \eqref{eq:Gcap derivative}. 
    Applying Proposition \ref{prop:three sets} for the case $U=B,V=\{0\}$ and by translation invariance,
\[  \lim_{\|z\|\to\infty}\lim_{\|w\|\to\infty}\frac{\mathbb{P}(0 \longleftrightarrows B_z\longleftrightarrows w)}{\mathbb{P}(0 \longleftrightarrows z\longleftrightarrows w)}=\lim_{\|z\|\to\infty}\lim_{\|w\|\to\infty}\frac{\mathbb{P}(B \longleftrightarrows -z\longleftrightarrows w-z)}{\mathbb{P}(0 \longleftrightarrows -z\longleftrightarrows w-z)}=\mathrm{Gcap}(B).\]
Combining with Proposition \ref{prop:three sets} when $U=A,V=B$, we obtain
\begin{equation}\label{eq:three sets 2}
\lim_{\|z\|\to\infty}\lim_{\|w\|\to\infty}\frac{\mathbb{P}(A \longleftrightarrows B_z\longleftrightarrows w)}{\mathbb{P}(0 \longleftrightarrows z\longleftrightarrows w)}=\mathrm{Gcap}(A)\mathrm{Gcap}(B).
\end{equation}
Applying \eqref{eq:difference Gcap} and the case $D=\{0\}$ in \eqref{eq:loop IIC hitting}, we complete the proof.
\end{proof}
\section{Bounds for G-Capacity}\label{sec:6}
In this section, we prove Theorem \ref{thm:cap_chain}, which states that for $d\ne 6$, the G-capacity and the \(\alpha_d\)--Bessel-Riesz capacity are comparable for any compact set $A$. For the lower bound, we follow the second moment argument for capacity estimates in \cite[Lemma 6.3]{Asselah2025capacity}, using the three-point estimate to control the second moment. For the upper bound, motivated by the dyadic representation of Euclidean energies in \cite[Lemma 9.20]{morters2010brownian} and \cite[Theorem 3.1]{pemantle1995galton}, we construct a probability measure inductively on a dyadic tree associated with \(A\). The overlap estimates in Lemma~\ref{lem:lowdim-three-target} and
Proposition~\ref{prop:highdim-overlap} bound the interaction energy between different branches of the tree, which allows us to close the resulting energy induction.

\subsection{The lower bound}\label{sec:6.1}
\begin{proof}[Proof of the lower bound in Theorem \ref{thm:cap_chain}]
Let \(A\subset \widetilde{\mathbb Z}^d\) be a nonempty compact set. Fix a probability measure \(\nu\) supported on \(A\), and let
\(\xi\in\widetilde{\mathbb Z}^d\) with \(\|\xi\|\) sufficiently large. Define
\[
Z
:=
\int_A
\,
\frac{
\mathbf 1_{\{a\xleftrightarrow{\ge0}\xi\}}
}{
\mathbb P(a\xleftrightarrow{\ge0}\xi)
}\nu(da).
\]
Then \(Z\ge0\), and by Tonelli's theorem,
\[
\mathbb E [Z]=\int_A
\,
\frac{
\mathbb P(a\xleftrightarrow{\ge0}\xi)
}{
\mathbb P(a\xleftrightarrow{\ge0}\xi)
}\nu(da)=1.
\]
Moreover, \(\{Z>0\}\subset\{A\overset{\geq0}{\longleftrightarrow}\xi\}\). Hence, by the Paley--Zygmund inequality,
\[
\mathbb P(\xi\xleftrightarrow{\ge0}A)
\ge
\mathbb P(Z>0)
\ge
\frac{\mathbb E[Z]^2}{\mathbb E[Z^2]}
=
\frac{1}{\mathbb E[Z^2]}.
\]
For the second moment of $Z$, another application of Tonelli's theorem gives:
\[
\mathbb E[Z^2]
=
\int_{ A}\int_A
\frac{
\mathbb P(a\xleftrightarrow{\ge0}\xi,\,
b\xleftrightarrow{\ge0}\xi)
}{
\mathbb P(a\xleftrightarrow{\ge0}\xi)
\mathbb P(b\xleftrightarrow{\ge0}\xi)
}\nu(da)\nu(db).
\]

We next claim that, uniformly over \(a,b\in A\), for all sufficiently large \(\|\xi\|\),
\[
\mathbb P(a\xleftrightarrow{\ge0}\xi,\,
b\xleftrightarrow{\ge0}\xi)
\lesssim
\|\xi\|^{2-d}
(1+\|a-b\|)^{-\alpha_d}.
\]
For fixed \(a,b\in A\), translate by a lattice endpoint of the cable
containing \(a\), so the translated singleton \(\{a\}\) lies in the unit
box. Apply Proposition~\ref{prop:three-point} to the translated points.
For bounded \(\|a-b\|\), the two-point bound gives the claim directly.
Using \eqref{eq:killed-two-point},
\(
    \mathbb P(a\xleftrightarrow{\ge0}\xi)
    \asymp
    \mathbb P(b\xleftrightarrow{\ge0}\xi)
    \asymp
    \|\xi\|^{2-d}.
\)
Hence,
\[
\mathbb E[Z^2]
\lesssim
\|\xi\|^{d-2}
\int_A\int_A
(1+\|a-b\|)^{-\alpha_d}
\nu(da)\nu(db)=\|\xi\|^{d-2}I_{\alpha_d}(\nu).
\]
Recall the definition of $I_{\alpha_d}(\cdot)$ from Section \ref{subsec:BRcapacity}. Combining the preceding estimates gives
\[
\mathbb P(\xi\xleftrightarrow{\ge0}A)
\gtrsim
\|\xi\|^{2-d}
I_{\alpha_d}(\nu)^{-1}.
\]
Dividing by
\(
    \mathbb P(\xi\xleftrightarrow{\ge0}0)
    \asymp
    \|\xi\|^{2-d}
\)
and then letting \(\|\xi\|\to\infty\), we obtain
\(
\mathrm{Gcap}(A)
\gtrsim
I_{\alpha_d}(\nu)^{-1}.
\)
Taking the supremum over all probability measures \(\nu\) supported on \(A\) yields
\[
    \mathrm{Gcap}(A)
    \gtrsim
    \mathrm{Cap}_{\alpha_d}(A).\qedhere
\]
\end{proof}

\subsection{The upper bound}\label{sec:lowdim-upper}\label{sec:all-dimensional-upper}
We prove the upper bound by constructing
a probability measure $\mu$ on $A$ such that $I_{\alpha_d}(\mu)\lesssim \mathrm{Gcap}(A)^{-1}$. The key (probabilistic) input consists of the overlap
estimates in Lemma~\ref{lem:lowdim-three-target} and
Proposition~\ref{prop:highdim-overlap}; once these estimates are available, the rest of the proof is a deterministic dyadic induction.

First, suppose that $A$ is finite and nonempty. Choose a half-open cube $Q_J=[-2^J,2^J)^d$ with $J\ge 0$, such that $A\subset Q_J$.
For $j=0,1,\ldots,J$, let $\mathcal D_j$ be the partition of $Q_J$
into half-open cubes of radius $2^j$. Precisely,
\begin{equation}
    \mathcal D_j:=\{-2^J\mathbf 1+2^{j+1}k+[0,2^{j+1})^d:k\in \{0,1,\cdots,2^{J-j}-1\}^d\},
\end{equation}
where $\mathbf 1=(1,1,\cdots,1)$. In particular, $\mathcal D_J=\{Q_J\}$ and $\mathcal D_0$ is the family of unit cubes.

We view the union of all families
\[
\mathcal T:=\bigcup_{j=0}^J\mathcal D_j
\]
as a rooted tree. The root is $Q_J$.
If $Q\in\mathcal D_j$ with $j\ge 1$, its children are
\[
\operatorname{Ch}(Q)
:=
\{Q'\in\mathcal D_{j-1}:Q'\subset Q\}.
\]
There are exactly $2^d$ children.
If $Q\neq Q_J$, its parent, denoted by $\operatorname{par}(Q)$,
is the unique cube of the next larger scale that contains $Q$.

For $x\in Q_J$, let $Q_j(x)$ be the unique cube in $\mathcal D_j$
which contains $x$.
For $x,y\in Q_J$, we define the smallest common ancestor of $x$ and $y$ by $Q(x,y):=Q_{j(x,y)}(x)=Q_{j(x,y)}(y)$, where $j(x,y):=\min\{j:Q_j(x)=Q_j(y)\}$. We also write
\(r(x,y):=2^{j(x,y)}\) for its radius.

For a probability measure $\mu\in\mathcal P(A)$, define the tree energy by
\begin{equation}\label{eq:tree energy}
    I_{\mathrm{tr}}(\mu)
:=
\sum_{x,y\in A}
r(x,y)^{-{\alpha_d}{}}\mu(x)\mu(y).
\end{equation}
Recall also the ${\alpha_d}$-energy from Section \ref{subsec:BRcapacity}:
\[
I_{\alpha_d}(\mu)
:=
\sum_{x,y\in A}
(1+\|x-y\|)^{-{\alpha_d}}\mu(x)\mu(y).
\]

We now state the standard equivalence between the ${\alpha_d}$-energy %(Euclidean energy) 
and the tree energy. See Mörters and Peres \cite[Lemma 9.20]{morters2010brownian}; Pemantle and Peres \cite[Theorem 3.1]{pemantle1995galton}) for similar versions in the Brownian motion and the Galton-Watson tree.

\begin{lemma}
\label{lem:tree-alpha-energy}
There exists $C_{\mathrm{en}}=C_{\mathrm{en}}(d)\ge 1$ such that
for every finite $A\subset\widetilde{\mathbb Z}^d$ and $\mu\in\mathcal P(A)$,
\[
C_{\mathrm{en}}^{-1} I_{\alpha_d}(\mu)
\le
I_{\mathrm{tr}}(\mu)
\le
C_{\mathrm{en}} I_{\alpha_d}(\mu).
\]
\end{lemma}

Next, we record the key estimate that will drive the induction, combined with the overlap estimates Lemma \ref{lem:lowdim-three-target} and Proposition \ref{prop:highdim-overlap}.

\begin{lemma}\label{lem:dyadic-energy-deficit}
For every cube $Q$ as above, let $Q_1,\cdots,Q_m$ be its children intersecting $A$. Denote $A_i=Q_i\cap A$, $1\le i\le m$. Then for every family
$\mathcal E\subset\{(i,k):1\leq i<k\leq m\}$,
\begin{equation}\label{eq:all-dim-trace-deficit}
 \sum_{i=1}^m\mathrm{Gcap}(A_i)-\mathrm{Gcap}(A\cap Q)
 \geq2^{1-d}\sum_{(i,k)\in\mathcal E}
 \bigl[\mathrm{Gcap}(A_i)+\mathrm{Gcap}(A_k)
       -\mathrm{Gcap}(A_i\cup A_k)\bigr].
\end{equation}
\end{lemma}
\begin{proof}
Fix a distant lattice vertex
$w$ and let $k_Q(w)$ count the child targets $A_i$ hit by its positive
cluster. Since the child targets partition $A\cap Q$,
$\mathbb E(k_Q(w)-1)_+=\sum_i\mathbb P(w\xleftrightarrow{\ge0}A_i)
-\mathbb P(w\xleftrightarrow{\ge0}A\cap Q)$.
Moreover, $0\leq k_Q(w)\leq2^d$, so
$\binom{k_Q(w)}2\leq2^{d-1}(k_Q(w)-1)_+$. Hence
\begin{equation}\label{eq:all-dim-trace-counting}
 \begin{split}
 &\sum_{(i,k)\in\mathcal E}
 \mathbb P(w\xleftrightarrow{\ge0}A_i,
            w\xleftrightarrow{\ge0}A_k)\\
 &\quad\leq\mathbb E\binom{k_Q(w)}2
 \leq2^{d-1}\left[
 \sum_i\mathbb P(w\xleftrightarrow{\ge0}A_i)
 -\mathbb P(w\xleftrightarrow{\ge0}A\cap Q)\right].
 \end{split}
\end{equation}
Divide by $\mathbb P(w\xleftrightarrow{\ge0}0)$ and let
$\|w\|\to\infty$. By inclusion--exclusion and \eqref{eq:g-cap},
each normalized pair probability converges to
$\mathrm{Gcap}(A_i)+\mathrm{Gcap}(A_k)
-\mathrm{Gcap}(A_i\cup A_k)$, proving the assertion.
\end{proof}

\begin{proof}[Proof of the upper bound in Theorem~\ref{thm:cap_chain}]
First let $A$ be finite and nonempty, and use the dyadic decomposition
above. 
For each nonempty $Q\in\mathcal D_j$, $j\geq1$, let $r=2^j$ and
consider its nonempty child targets $A_1,\ldots,A_m$.
When $3\leq d\leq5$, let $\mathcal E_Q$ contain all pairs $i<k$.
When $d\geq7$, include $(i,k)$ in $\mathcal E_Q$ precisely when both
$\mathrm{Gcap}(A_i)$ and $\mathrm{Gcap}(A_k)$ are at least $r^2$.

Apply Lemma~\ref{lem:lowdim-three-target} in low dimensions and
Proposition~\ref{prop:highdim-overlap} in high dimensions, after a
lattice translation into $\mathbf B(r)$. Combining these estimates
with \eqref{eq:all-dim-trace-deficit} gives a constant $c_0=c_0(d)>0$
such that
\begin{equation}\label{eq:all-dim-active-deficit}
 \sum_i\mathrm{Gcap}(A_i)-\mathrm{Gcap}(A\cap Q)
 \geq c_0r^{-\alpha_d}
 \sum_{(i,k)\in\mathcal E_Q}\mathrm{Gcap}(A_i)\mathrm{Gcap}(A_k).
\end{equation}
For $d\geq7$, every pair outside $\mathcal E_Q$ contains a child
with capacity less than $r^2$. Counting through such a child,
possibly twice, yields
\begin{equation}\label{eq:all-dim-remaining-pairs}
 \begin{split}
 \sum_{\substack{i<k\\(i,k)\notin\mathcal E_Q}}
 \mathrm{Gcap}(A_i)\mathrm{Gcap}(A_k)
 &\leq\left(\sum_i\mathrm{Gcap}(A_i)\right)
       \sum_{i:\,\mathrm{Gcap}(A_i)<r^2}\mathrm{Gcap}(A_i)\\
 &\leq2^dr^2\sum_i\mathrm{Gcap}(A_i).
 \end{split}
\end{equation}
For $3\leq d\leq5$, the left-hand side is zero.

Choose $C_0=C_0(d)\ge \Gcap (\mathbf B(1))$, and such that $C_0c_0\geq2$. Define
$C_j=C_0$ for $3\leq d\leq5$, and
$C_j=C_0+2^{d+1}\sum_{\ell=1}^j2^{\ell(6-d)}$ for $d\geq7$.
Then $C_{\infty}=\lim_{j\to\infty}C_j<\infty$.

We construct inductively, for every nonempty $A\cap Q$ with $Q\in\mathcal D_j$,
a probability measure $\mu_Q$ supported on $A\cap Q$ satisfying
$I_{\mathrm{tr}}(\mu_Q)\leq C_j/\mathrm{Gcap}(A\cap Q)$.
For a unit cube, put all the mass at any point of $A\cap Q$.
Its tree energy is one, and the choice of $C_0$ proves the required
bound. This argument also covers arbitrarily many cable points in
one unit cube.

Suppose that the measures on the children have been constructed, and set
\[\mu_Q=\sum_{i=1}^m
\frac{\mathrm{Gcap}(A_i)}{\sum_{k=1}^m\mathrm{Gcap}(A_k)}\mu_{Q_i}.\]
Pairs within a child contribute at most
$\sum_i\frac{\mathrm{Gcap}(A_i)^2}
{(\sum_k\mathrm{Gcap}(A_k))^2}
\frac{C_{j-1}}{\mathrm{Gcap}(A_i)}
=C_{j-1}/\sum_i\mathrm{Gcap}(A_i)$.
For points in different children, the smallest common ancestor is
$Q$, so the tree kernel equals $r^{-\alpha_d}$. Consequently,
\begin{equation}\label{eq:all-dim-tree-recursion}
 \begin{split}
 I_{\mathrm{tr}}(\mu_Q)
 \leq\frac{C_{j-1}}{\sum_i\mathrm{Gcap}(A_i)}&+\frac{2r^{-\alpha_d}}{(\sum_i\mathrm{Gcap}(A_i))^2}
 \sum_{(i,k)\in\mathcal E_Q}\mathrm{Gcap}(A_i)\mathrm{Gcap}(A_k)\\
 &+\frac{2r^{-\alpha_d}}{(\sum_i\mathrm{Gcap}(A_i))^2}
 \sum_{\substack{i<k\\(i,k)\notin\mathcal E_Q}}
       \mathrm{Gcap}(A_i)\mathrm{Gcap}(A_k).
 \end{split}
\end{equation}
Subadditivity gives $\mathrm{Gcap}(A\cap Q)\leq
\sum_i\mathrm{Gcap}(A_i)$. Together with
\eqref{eq:all-dim-active-deficit} and $C_{j-1}c_0\geq2$, this implies
\begin{equation}\label{eq:all-dim-active-absorption}
 \begin{split}
 &\frac{C_{j-1}}{\mathrm{Gcap}(A\cap Q)}
  -\frac{C_{j-1}}{\sum_i\mathrm{Gcap}(A_i)}
 \geq\frac{2r^{-\alpha_d}
 \sum_{(i,k)\in\mathcal E_Q}\mathrm{Gcap}(A_i)\mathrm{Gcap}(A_k)}
 {(\sum_i\mathrm{Gcap}(A_i))^2}.
 \end{split}
\end{equation}
For $d\geq7$, \eqref{eq:all-dim-remaining-pairs} bounds the
remaining contribution to \eqref{eq:all-dim-tree-recursion} by
$2^{d+1}r^{6-d}/\sum_i\mathrm{Gcap}(A_i)$, which is at most
$(C_j-C_{j-1})/\mathrm{Gcap}(A\cap Q)$ by the definition of $C_j$.
For $3\leq d\leq5$, both the remaining contribution and
$C_j-C_{j-1}$ vanish. Thus
$I_{\mathrm{tr}}(\mu_Q)\leq C_j/\mathrm{Gcap}(A\cap Q)$,
completing the induction.

At the root, the constructed probability measure $\mu$ satisfies
$I_{\mathrm{tr}}(\mu)\leq C_{\infty}/\mathrm{Gcap}(A)$. Combining with Lemma~\ref{lem:tree-alpha-energy}
gives $I_{\alpha_d}(\mu)\leq C'_d/\mathrm{Gcap}(A)$, which implies $\mathrm{Gcap}(A)\le C_d'\mathrm{Cap}_{\alpha_d}(A)$.

Finally, for nonempty compact set $A$, its external boundary $\partial_{\mathrm{ext}}A$ is finite.
A path starting in the unbounded component of the complement of \(A\)
meets \(A\) if and only if it meets \(\partial_{\mathrm{ext}}A\), so
$\mathrm{Gcap}(A)=\mathrm{Gcap}(\partial_{\mathrm{ext}}A)$.
Applying the upper bound for finite set and monotonicity of $\alpha_d$-capacity, we obtain
$\mathrm{Gcap}(A)\leq C\mathrm{Cap}_{\alpha_d}
(\partial_{\mathrm{ext}}A)\leq C\mathrm{Cap}_{\alpha_d}(A)$.
Together with the lower bound proved in Section \ref{sec:6.1}, we complete the proof of
Theorem~\ref{thm:cap_chain} for all $d\geq3$, $d\neq6$.
\end{proof}

\appendix

\section{Existence of the FK-Ising Capacity, etc.}
\label{app:fk-capacity}
In this appendix, we briefly sketch how to adapt the ideas from Section \ref{sec:quickIIC} to define the (point-to-point type) capacity for critical FK-Ising model on $\mathbb{Z}^d$, $d\geq 3$ and planar FK model for $q\in[1,4]$ (note that this covers the critical Bernoulli and FK-Ising cases).

The proof uses the incipient infinite cluster (IIC) and
inclusion--exclusion. The main point is to pass from IIC convergence for cylinder events to convergence for finite-point connectivity events: a path joining two fixed vertices can leave a large box before returning. We control this possibility using the random-current backbone for FK--Ising, open circuits for planar FK, and the BK
inequality for Bernoulli percolation.

\subsection{FK--Ising: statement and the two-point normalization}

Let $\phi_c$ be the infinite-volume critical FK--Ising measure on
$\mathbb Z^d$, $d\geq3$, and write
$\tau(x,y)=\phi_c(x\leftrightarrow y)$ and
$\mu_z^a=\phi_c(\,\cdot\mid a\leftrightarrow z)$.
By \cite[Theorem 1.1]{PanisIIC}, $\mu_z^a$ converges on cylinder
events to a probability measure $\phi_\infty^a$ as
$\|z\|\to\infty$, independently of the direction of $z$.
Throughout this appendix,
$\mathbf B_M=[-M,M]^d\cap\mathbb Z^d$; connection inside a box means
connection in its induced subgraph.
For each nonempty finite set $S$, choose $a_S\in S$ and put
\begin{equation}\label{eq:H_S}
 H_S=\bigcap_{b\in S}\{a_S\leftrightarrow b\}.
\end{equation}

\begin{theorem}\label{thm:fk-capacity}
For every nonempty finite $A\subset\mathbb Z^d$, $d\geq3$,
\begin{equation}\label{eq:fk-capacity-ie}
 \operatorname{Cap}_{\mathrm{FK}}(A)
 :=\lim_{\|z\|\to\infty}\frac{\phi_c(z\leftrightarrow A)}{\tau(0,z)}
 =\sum_{\varnothing\neq S\subset A}
   (-1)^{|S|+1}\phi_\infty^{a_S}(H_S).
\end{equation}
\end{theorem}

In particular, this definition is independent of the choices of
$a_S$. It is monotone in $A$, and
$1\leq\operatorname{Cap}_{\mathrm{FK}}(A)\leq|A|$.
These assertions follow from the defining limit, a singleton lower
bound, the union bound, and the following normalization.

\begin{lemma}\label{lem:fk-fixed-shift}
For each fixed $a\in\mathbb Z^d$,
\begin{equation}\label{eq:fkratio}
 \frac{\tau(a,z)}{\tau(0,z)}\longrightarrow1
 \qquad\text{as }\|z\|\to\infty.
\end{equation}
\end{lemma}
\begin{proof}
Let $\vartheta_a(x)=a-x$. Choose a finite connected,
$\vartheta_a$-invariant edge set containing $0$ and $a$, and let
$F_a$ be the event that all its edges are open. Finite energy gives
$\phi_c(F_a)>0$, while FKG gives
$\mu_z^0(F_a)\geq\phi_c(F_a)$. On $F_a$, the events
$\{0\leftrightarrow z\}$ and $\{a\leftrightarrow z\}$ coincide.
Consequently,
\begin{equation}\label{eq:fk-shift-identity}
 \tau(0,z)\mu_z^0(F_a)=\tau(a,z)\mu_z^a(F_a).
\end{equation}
Since $F_a$ is a cylinder event, $\mu_z^0(F_a)$ converges to
$\phi_\infty^0(F_a)>0$. Reflection invariance and the choice of $F_a$
give $\mu_z^a(F_a)=\mu_{a-z}^0(F_a)$, which has the same limit.
Dividing \eqref{eq:fk-shift-identity} proves the claim.
This argument uses only cylinder-event convergence.
\end{proof}

We recall precisely the backbone identities needed below; see
\cite[Proposition 2.6, Definition 4.5 and Proposition 4.6]{PanisIIC}.
On a finite graph $D=(V,E)$, a current is
$n=(n_e)_{e\in E}\in\mathbb N^E$, with
$w_D(n)=\prod_{e\in E}\beta_c^{n_e}/n_e!$ and source set
$\partial n=\{v:\sum_{e\ni v}n_e\text{ is odd}\}$.
For an even set $S\subset V$, let
$Z_D^S=\sum_{\partial n=S}w_D(n)$ and
$\mathbf P_D^S(n)=w_D(n)\mathbf1_{\{\partial n=S\}}/Z_D^S$.
We write $\mathbf P_D^{xy}$ when $S=\{x,y\}$, $x\neq y$, and
$\tau_D(x,y)=Z_D^{xy}/Z_D^\varnothing$.

Independently of the current, sample Bernoulli edges $\omega_e$ with
parameter $1-e^{-\beta_c}$, and set
$\eta(e)=\mathbf1_{\{n_e>0\}}\vee\omega_e$.
The current-plus-sprinkling identity says that $\eta$ has the free
FK--Ising law on $D$ when $\partial n=\varnothing$, and that law
conditioned on $x\leftrightarrow y$ when $\partial n=\{x,y\}$.
The FK edge parameter is $1-e^{-2\beta_c}$.

Fix a total ordering of edges. Starting from $x$, inspect unexplored
incident edges in this order until finding an odd current, traverse
that edge, and repeat until the first visit to $y$. All inspected
edges are declared explored. The resulting backbone is $\Gamma$,
and $\overline\Gamma$ denotes the full explored edge set.
The backbone never repeats an edge, but may repeat vertices.
Every edge of $\overline\Gamma\setminus\Gamma$ has even current
and is incident to a backbone vertex.
Parity guarantees an unexplored odd edge at every intermediate
vertex, so the procedure terminates at $y$ on a finite graph.
A path is called consistent if it can arise from this procedure.

\begin{lemma}[Backbone decomposition]\label{lem:fk-backbone}
For a consistent backbone $\gamma:x\to y$, set
$\rho_D(\gamma)=\tau_D(x,y)\mathbf P_D^{xy}(\Gamma=\gamma)$.
Then
\begin{equation}\label{eq:fk-backbone-conditional}
\begin{aligned}
 \rho_D(\gamma)&=W_D(\gamma)
 \frac{Z_{D\setminus\overline\gamma}^\varnothing}{Z_D^\varnothing},
 \qquad \sum_{\gamma:x\to y}\rho_D(\gamma)=\tau_D(x,y),\\
 \mathcal L\bigl(n|_{E\setminus\overline\gamma}\mid\Gamma=\gamma\bigr)
 &=\mathbf P_{D\setminus\overline\gamma}^{\varnothing}.
\end{aligned}
\end{equation}
where
$W_D(\gamma)=
 \prod_{e\in\gamma}\sinh(\beta_c)
 \prod_{e\in\overline\gamma\setminus\gamma}\cosh(\beta_c)$.
If $\alpha:x\to u$ and $\beta:u\to y$ are consistent in $D$ and
$D\setminus\overline\alpha$, respectively, and $\alpha$ does not
visit $y$, then
\begin{equation}\label{eq:fk-backbone-chain}
 \rho_D(\alpha\circ\beta)
 =\rho_D(\alpha)\rho_{D\setminus\overline\alpha}(\beta).
\end{equation}
\end{lemma}
\begin{proof}
The event $\{\Gamma=\gamma\}$ prescribes odd current on the traversed
edges and even current on the other explored edges. Conversely,
these prescriptions force the exploration to follow $\gamma$.
The odd edges form a trail with endpoints $x,y$, so their parity
already accounts for both sources. The remaining current is
sourceless.

Summing each explored coordinate over its prescribed parity gives
$\sum_{k\ {\rm odd}}\beta_c^k/k!=\sinh(\beta_c)$ and
$\sum_{k\ {\rm even}}\beta_c^k/k!=\cosh(\beta_c)$. Thus
\[
 \mathbf P_D^{xy}(\Gamma=\gamma)
 =\frac{W_D(\gamma)Z_{D\setminus\overline\gamma}^{\varnothing}}
        {Z_D^{xy}}.
\]
Multiplication by $\tau_D(x,y)$ proves the first identity in
\eqref{eq:fk-backbone-conditional}; summing over the possible backbones
proves the second. The same factorization, with the unexplored
current left unsummed, proves \eqref{eq:fk-backbone-conditional}.
In particular, one must remove every edge of $\overline\gamma$,
including the inspected even edges.

For concatenation, the two explored edge sets are disjoint, and
their union is $\overline{\alpha\circ\beta}$. The factors $W$
multiply, while the intermediate partition function cancels:
\[
 \rho_D(\alpha)\rho_{D\setminus\overline\alpha}(\beta)
 =W_D(\alpha)W_{D\setminus\overline\alpha}(\beta)
   \frac{Z_{D\setminus\overline{\alpha\circ\beta}}^\varnothing}
        {Z_D^\varnothing}
 =\rho_D(\alpha\circ\beta).
\]
The condition that $\alpha$ avoids $y$ ensures that the exploration
does not stop before the cut.
\end{proof}

We use the infinite-volume versions of these identities, obtained
by exhausting the lattice with finite boxes. For fixed sources, the
coupled FK cluster containing the backbone is almost surely finite,
because critical FK--Ising has no infinite cluster
\cite{ADCS}. The exploration therefore stops after finitely many
steps. Equivalently, the estimates below can first be proved in
finite volume and then passed to the limit with all displayed
vertices and radii fixed.

\begin{lemma}[Uniform localization]\label{fklemma}
For fixed $a,b\in\mathbb Z^d$, $d\geq3$,
\begin{equation}\label{uniloc}\tag{UL}
 \lim_{M\to\infty}\limsup_{\|z\|\to\infty}
 \mu_z^a\bigl(a\leftrightarrow b,\,
              a\not\leftrightarrow b\text{ in }\mathbf B_M\bigr)=0.
\end{equation}
\end{lemma}
\begin{proof}
By translation, it is enough to take $a=0$; we retain $a$ in the
formulas. Choose $m$ with $a,b\in\mathbf B_{m-2}$, and take
$M\geq m+2$ and $z\notin\mathbf B_M$. Sample a current with sources
$a,z$ and independent sprinkling as above, so that the resulting
$\eta$ has law $\mu_z^a$.
Write $\Gamma=(x_0=a,e_0,x_1,\ldots,x_\ell=z)$, and define
\[
 T_M=\min\{j:x_j\notin\mathbf B_M\},\qquad
 V_M^-=\{x_0,\ldots,x_{T_M-1}\}.
\]
Let $N_{m,M}$ be the event that, after $T_M$, the backbone visits
a vertex of $\mathbf B_{m+1}\setminus V_M^-$. Also put
$R_m=\{b\leftrightarrow\partial\mathbf B_m
       \text{ using only edges outside }\overline\Gamma\}$ and
$E_{M,b}=\{a\leftrightarrow b,\,
          a\not\leftrightarrow b\text{ in }\mathbf B_M\}$.

We first establish the deterministic inclusion
\begin{equation}\label{d3inc}
 E_{M,b}\subset N_{m,M}\cup R_m.
\end{equation}
Suppose $E_{M,b}$ occurs but $R_m$ does not. After deleting
$\overline\Gamma$, the open cluster $K$ of $b$ lies in
$\mathbf B_m$. Take an $\eta$-open path from $b$ to $a$.
It must use an edge of $\overline\Gamma$, since otherwise it
would stay in $K\subset\mathbf B_M$. Its first such edge has one
endpoint in $K$ and is incident to a backbone vertex
$v\in\mathbf B_{m+1}$. Hence $b$ is connected to $v$ inside
$\mathbf B_{m+1}$. If $v\in V_M^-$, a backbone prefix connects
$a$ to $v$ inside $\mathbf B_M$, contradicting $E_{M,b}$.
Thus $v\notin V_M^-$ and $N_{m,M}$ occurs.

Conditionally on $\Gamma$, the unexplored current is sourceless by
\eqref{eq:fk-backbone-conditional}, and the sprinkling remains
independent. Its FK configuration therefore has free boundary
conditions on the graph with $\overline\Gamma$ deleted. Domain
monotonicity gives
\begin{equation}\label{d3arm}
 \mathbf P(R_m\mid\Gamma)
 \leq\phi_c(b\leftrightarrow\partial\mathbf B_m),
 \qquad
 \mathbf P(R_m)\leq\phi_c(b\leftrightarrow\partial\mathbf B_m).
\end{equation}
Here $\mathbf P$ denotes the joint current and sprinkling law.

It remains to estimate $N_{m,M}$. For
$u\in\mathbf B_{m+1}\setminus\{a\}$, let $N_{m,M}(u)$ be the event that
$u$ is the first vertex of $\mathbf B_{m+1}\setminus V_M^-$
visited after $T_M$. This is the first visit to $u$ in the entire
backbone. Cutting there gives $\Gamma=\alpha\circ\beta$, where
$\alpha:a\to u$ is a consistent backbone that leaves $\mathbf B_M$.
The first-visit condition is essential: a prefix ending at a
previously visited vertex would not be an $a$-to-$u$ backbone.
By \eqref{eq:fk-backbone-chain}, summing over continuations and
then removing the deleted edges only from the upper bound gives
\begin{align*}
 \mathbf P^{az}(N_{m,M}(u))
 &\leq\frac1{\tau(a,z)}
   \sum_{\substack{\alpha:a\to u\\
                    \alpha\cap\mathbf B_M^c\neq\varnothing}}
   \rho(\alpha)\tau_{\mathbb Z^d\setminus\overline\alpha}(u,z)
 \leq\frac{\tau(u,z)}{\tau(a,z)}
   \sum_{\substack{\alpha:a\to u\\
                    \alpha\cap\mathbf B_M^c\neq\varnothing}}\rho(\alpha).
\end{align*}
The sum can be enlarged to all such $a$-to-$u$ backbones;
the continuations of actual prefixes are among those counted.
Writing
$q_M(a,u)=\mathbf P^{au}(\Gamma\cap\mathbf B_M^c\neq\varnothing)$,
the backbone expansion yields
\begin{equation}\label{d3nr}
 \mathbf P^{az}(N_{m,M})
 \leq\sum_{u\in\mathbf B_{m+1}\setminus\{a\}}
       \frac{\tau(a,u)\tau(u,z)}{\tau(a,z)}q_M(a,u).
\end{equation}
Under the coupling with sources $a,u$, a backbone leaving
$\mathbf B_M$ gives an FK connection from $a$ to its boundary.
Therefore
$q_M(a,u)\leq
 \phi_c(a\leftrightarrow\partial\mathbf B_M\mid a\leftrightarrow u)
 \leq\phi_c(a\leftrightarrow\partial\mathbf B_M)/\tau(a,u)$.
Substituting in \eqref{d3nr} gives
\begin{equation}\label{d3nb}
 \mathbf P^{az}(N_{m,M})
 \leq\phi_c(a\leftrightarrow\partial\mathbf B_M)
      \sum_{u\in\mathbf B_{m+1}\setminus\{a\}}
      \frac{\tau(u,z)}{\tau(a,z)}.
\end{equation}
By Lemma~\ref{lem:fk-fixed-shift}, each ratio tends to one.
The sum is finite for fixed $m$, so
\begin{equation}\label{d3nl}
 \limsup_{\|z\|\to\infty}\mathbf P^{az}(N_{m,M})
 \leq|\mathbf B_{m+1}|\phi_c(a\leftrightarrow\partial\mathbf B_M).
\end{equation}

Combining \eqref{d3inc}, \eqref{d3arm} and \eqref{d3nl}, we obtain
\begin{equation}\label{eq:fk-localization-bound}
 \limsup_{\|z\|\to\infty}\mu_z^a(E_{M,b})
 \leq\phi_c(b\leftrightarrow\partial\mathbf B_m)
     +|\mathbf B_{m+1}|\phi_c(a\leftrightarrow\partial\mathbf B_M).
\end{equation}
First send $M\to\infty$ with $m$ fixed, and then send $m\to\infty$.
Both one-arm probabilities vanish by critical nonpercolation
\cite{ADCS}. This proves \eqref{uniloc} in every $d\geq3$.
\end{proof}

\begin{proof}[Proof of Theorem~\ref{thm:fk-capacity}]
For nonempty $S\subset A$, let
$H_{S,M}=\{a_S\leftrightarrow b\text{ in }\mathbf B_M
          \text{ for every }b\in S\}$.
These cylinder events increase to $H_S$. By a union bound and
Lemma~\ref{fklemma},
\[
 \lim_{M\to\infty}\limsup_{\|z\|\to\infty}
 \mu_z^{a_S}(H_S\setminus H_{S,M})=0.
\]
For fixed $M$, cylinder convergence gives
$\mu_z^{a_S}(H_{S,M})\to\phi_\infty^{a_S}(H_{S,M})$.
Use $H_{S,M}\subset H_S$ for the lower bound and
$\mu_z^{a_S}(H_S)\leq\mu_z^{a_S}(H_{S,M})
 +\mu_z^{a_S}(H_S\setminus H_{S,M})$ for the upper bound.
Taking first $\|z\|\to\infty$ and then $M\to\infty$ proves
\begin{equation}\label{eq:finite-connectivity-convergence}
 \mu_z^{a_S}(H_S)\longrightarrow\phi_\infty^{a_S}(H_S).
\end{equation}
Continuity from below is applied here to the fixed probability
measure $\phi_\infty^{a_S}$, after the localization error has been
controlled.

Inclusion--exclusion now gives
\begin{equation}\label{fkinex}
 \frac{\phi_c(z\leftrightarrow A)}{\tau(0,z)}
 =\sum_{\varnothing\neq S\subset A}(-1)^{|S|+1}
   \frac{\tau(a_S,z)}{\tau(0,z)}\mu_z^{a_S}(H_S).
\end{equation}
Indeed, connecting $z$ to every vertex of $S$ is equivalent to
$\{z\leftrightarrow a_S\}\cap H_S$. Apply
\eqref{eq:fkratio} and \eqref{eq:finite-connectivity-convergence}
to each term of the finite sum. This proves
\eqref{eq:fk-capacity-ie}.
\end{proof}

\subsection{Critical planar FK}
\label{r2}

Let $\phi=\phi_{p_c(q),q}$ on $\mathbb Z^2$, with $1\leq q\leq4$,
and define $\tau$ and $\mu_z^a$ as above. We use FKG, the domain
Markov property, and the RSW estimates of \cite{DCST17}.
In particular, annuli of fixed aspect ratio contain an open circuit
with probability bounded below uniformly in the exterior boundary
condition. We first record the point-to-point IIC convergence needed
for the capacity argument.

\begin{lemma}\label{lem:planar-point-IIC}
For each $a\in\mathbb Z^2$, $\mu_z^a$ converges on cylinder events
to a probability measure $\phi_\infty^a$ as $\|z\|\to\infty$.
\end{lemma}
\begin{proof}
We adapt the outside-in coupling of \cite{Hillairet2026IIC}.
Fix $a\in\mathbf B_k$ and
$z_1,z_2\notin\mathbf B_{2R}$, with $R\geq4k$.
Couple configurations of laws $\phi$, $\mu_{z_1}^a$ and
$\mu_{z_2}^a$, denoted by $\omega,\omega^1,\omega^2$.

Reveal edges in the same adaptive order in all three configurations,
using fresh shared uniform variables and the respective conditional
opening probabilities. Suppose their revealed states satisfy
$\omega\leq\omega^i$. Conditional FKG and monotonicity with respect
to prescribed edge states imply, for the next edge $e$,
\[
 \phi(e\text{ open}\mid\omega^i_{\rm rev},\,a\leftrightarrow z_i)
 \geq\phi(e\text{ open}\mid\omega^i_{\rm rev})
 \geq\phi(e\text{ open}\mid\omega_{\rm rev}),\qquad i=1,2.
\]
Shared uniforms preserve the ordering; successive conditional
sampling preserves the marginal laws. Only the underlying FK law
conditioned on revealed edges must satisfy FKG, not $\mu_{z_i}^a$.

Choose the order to explore from outside inward the outermost open
circuit of $\omega$ in $\mathbf B_R\setminus\mathbf B_k$
surrounding $\mathbf B_k$. The standard dual exploration reveals
the circuit and edges in its exterior, without revealing its
interior. If such a circuit $\gamma$ is found, it is open also in
$\omega^1,\omega^2$. In either conditioned configuration, the
conditional law inside $\gamma$ is
\begin{equation}\label{eq:planar-circuit-screening}
 \phi_{\operatorname{Int}(\gamma)}^{\,1}
       (\,\cdot\mid a\leftrightarrow\gamma).
\end{equation}
Indeed, the circuit wires its boundary, and the distant connection
splits into $a\leftrightarrow\gamma$ inside and
$\gamma\leftrightarrow z_i$ outside. The domain Markov property
removes the exterior factor, also after averaging unrevealed
exterior edges. Sample the identical interior laws together.

Consequently, the total variation distance between the restrictions
of $\mu_{z_1}^a$ and $\mu_{z_2}^a$ to edges of $\mathbf B_k$ is
at most the free probability of having no such circuit.
Applying RSW in disjoint annuli and successively conditioning on
the other edges bounds this probability by $C(k/R)^c$.
Thus the restrictions form a Cauchy family as both targets tend
to infinity. Their limits are consistent in $k$ and define
$\phi_\infty^a$.
The construction can be performed first in a finite box with free
boundary conditions and then passed to the infinite-volume limit.
Moreover, $\phi_\infty^a(a\leftrightarrow\partial\mathbf B_M)=1$
for every fixed $M$ containing $a$, so its root cluster is infinite.
\end{proof}

\begin{corollary}\label{cor:planar-fk-capacity}
For critical planar FK with $1\leq q\leq4$ and every nonempty
finite $A\subset\mathbb Z^2$, the limit and formula
\eqref{eq:fk-capacity-ie} hold with $\phi_c$ replaced by $\phi$.
\end{corollary}
\begin{proof}
Lemma~\ref{lem:fk-fixed-shift} applies unchanged, using
Lemma~\ref{lem:planar-point-IIC}. It remains to prove localization.
Fix $a,b\in\mathbf B_m$, $M\geq16(m+1)$ and
$z\notin\mathbf B_{2M}$. Choose disjoint annuli
$\mathbf B_{2r_j}\setminus\mathbf B_{r_j}$ with
$r_j=4^j(m+1)$ and $2r_j<M$; their number is of order
$\log(M/(m+1))$. Let $\mathcal O_j$ be the event that the $j$th
annulus contains an open circuit surrounding $\mathbf B_{r_j}$.

For each fixed exterior configuration compatible with
$a\leftrightarrow z$, the law in that annulus is an FK measure
with induced boundary conditions, further conditioned on an
increasing connection event. Conditional FKG and RSW therefore
give
$\mu_z^a(\mathcal O_j\mid\text{edges outside the annulus})\geq c_0>0$.
Previously imposed circuit failures depend only on edges outside
the next annulus. Repeated conditioning, rather than independence,
therefore gives
\begin{equation}\label{eq:planar-circuit-failure}
 \mu_z^a\Bigl(\bigcap_j\mathcal O_j^c\Bigr)
 \leq(1-c_0)^{\,\#\{j\}}
 \leq C\left(\frac{m+1}{M}\right)^c.
\end{equation}
On $\{a\leftrightarrow b\}$ under $\mu_z^a$, both vertices are
connected to $z$. Their paths must cross every surrounding open
circuit. The initial portions up to that circuit, joined along
it, connect $a$ to $b$ inside $\mathbf B_M$.
Thus
\[
 \mu_z^a(a\leftrightarrow b,\,
          a\not\leftrightarrow b\text{ in }\mathbf B_M)
 \leq C\left(\frac{m+1}{M}\right)^c.
\]
This proves \eqref{uniloc}. The approximation by $H_{S,M}$ and
the finite inclusion--exclusion calculation \eqref{fkinex} now
prove the corollary.
\end{proof}

\subsection{High-dimensional Bernoulli percolation}
\label{rperc}

For a translation-invariant finite-range Bernoulli model whose
underlying lattice graph is connected, write
$\tau(x,y)=\mathbb P_{p_c}(x\leftrightarrow y)$ and
$\mu_z^a=\mathbb P_{p_c}(\,\cdot\mid a\leftrightarrow z)$.
Assume critical nonpercolation, point-to-point IIC convergence on
cylinder events, and the fixed-shift ratio
$\tau(a,z)/\tau(0,z)\to1$. These inputs hold in the usual
mean-field regimes covered by the two-point asymptotic
$\tau(0,z)\sim a_d\|z\|^{2-d}$ and the IIC construction in
\cite{CCHS2025IIC}; see also the setting of
\cite{Asselah2025capacity}. This includes nearest-neighbor
percolation for $d\geq11$ and sufficiently spread-out percolation
for $d>6$. The argument below supplies an
IIC-based proof of the existence of their $p$-capacity.

\begin{corollary}\label{cor:bernoulli-p-capacity}
Under these assumptions, every nonempty finite target satisfies
\begin{equation}\label{eq:bernoulli-capacity-ie}
 \operatorname{pCap}(A)
 :=\lim_{\|z\|\to\infty}
 \frac{\mathbb P_{p_c}(z\leftrightarrow A)}
      {\mathbb P_{p_c}(0\leftrightarrow z)}
 =\sum_{\varnothing\neq S\subset A}
   (-1)^{|S|+1}\mathbb P_{\mathrm{IIC}}^{a_S}(H_S).
\end{equation}
\end{corollary}
\begin{proof}
Only localization needs a different proof. Fix $a,b\in\mathbf B_m$,
$M>m$, $z\notin\mathbf B_M$, and set
$E_M=\{a\leftrightarrow b,\,
        a\not\leftrightarrow b\text{ in }\mathbf B_M\}$.
On $E_M\cap\{a\leftrightarrow z\}$, choose a self-avoiding open
path $\gamma$ from $a$ to $z$. Delete its edges and let $K$ be
the remaining open cluster of $b$. If $K$ leaves $\mathbf B_m$,
it provides a connection from $b$ to $\mathbf B_m^c$ whose edges
are disjoint from $\gamma$.

Otherwise $K\subset\mathbf B_m$ and it meets $\gamma$ at a vertex
$u\in\mathbf B_m$: follow a path from $b$ to $a$ up to its first
edge of $\gamma$. If the prefix of $\gamma$ ending at $u$ stays
in $\mathbf B_M$, it joins the path in $K$ to give the forbidden
connection inside $\mathbf B_M$. Hence that prefix leaves
$\mathbf B_M$. Since $\gamma$ is self-avoiding, this prefix and
the remaining path from $u$ to $z$ have disjoint edges.

Let $\mathcal A_M(a,u)$ be the event that an open path from $a$
to $u$ visits $\mathbf B_M^c$, and let $\circ$ denote disjoint
occurrence with respect to edges. The preceding alternatives give
\begin{equation}\label{eq:bernoulli-localization-inclusion}
 \begin{split}
 E_M\cap\{a\leftrightarrow z\}\subset&
 \bigl(\{b\leftrightarrow\mathbf B_m^c\}
               \circ\{a\leftrightarrow z\}\bigr)
 \bigcup\bigcup_{u\in\mathbf B_m\setminus\{a\}}
       \bigl(\mathcal A_M(a,u)\circ\{u\leftrightarrow z\}\bigr).
 \end{split}
\end{equation}
Apply BK, divide by $\tau(a,z)$, and use
$\mathbb P_{p_c}(\mathcal A_M(a,u))
 \leq\mathbb P_{p_c}(a\leftrightarrow\mathbf B_M^c)$.
FKG gives
$\tau(a,z)\geq\tau(a,u)\tau(u,z)$, and therefore
\begin{equation}\label{eq:bernoulli-localization-bound}
 \mu_z^a(E_M)
 \leq\mathbb P_{p_c}(b\leftrightarrow\mathbf B_m^c)
    +\left(\sum_{u\in\mathbf B_m\setminus\{a\}}\tau(a,u)^{-1}\right)
       \mathbb P_{p_c}(a\leftrightarrow\mathbf B_M^c).
\end{equation}
The coefficient is finite on the underlying connected lattice
graph and does not depend on $M$ or $z$. Critical nonpercolation
allows us to send first $M\to\infty$ and then $m\to\infty$,
proving \eqref{uniloc}. Cylinder-event convergence consequently
extends to $H_S$ by the same finite union bound as before.
The assumed fixed-shift ratio and \eqref{fkinex}, with
$\phi_c$ replaced by $\mathbb P_{p_c}$, prove
\eqref{eq:bernoulli-capacity-ie}.
\end{proof}

\begin{remark}[A weaker version of Theorem~\ref{thm:cap_chain} for
high-dimensional percolation]\label{rem:bernoulli-cap-bounds}
In the setting of Corollary~\ref{cor:bernoulli-p-capacity}, and in the regimes
covered by \cite{Asselah2025capacity}, there exists $C<\infty$ such that,
with $\kappa:=d-4$, every nonempty finite $A\subset\mathbb Z^d$ satisfies
\begin{equation}\label{eq:bernoulli-cap-bounds}
 C^{-1}\mathrm{Cap}_\kappa(A)\le\operatorname{pCap}(A)
 \le C\,\mathrm{Cap}_\kappa(A)(1+\log|A|).
\end{equation}
Although the comparison without the logarithmic factor follows from \cite[Corollary 1.2]{schapira2026highdimensionalcriticalpercolationcritical}, we include this argument, which uses only the capacity bounds for boxes.

For the lower bound, the tree-graph inequality \cite{AizenmanNewman1984},
the estimate $\tau(x,y)\asymp(1+\|x-y\|)^{2-d}$ and convolution give
$\mathbb P_{p_c}(a\leftrightarrow\xi,\,b\leftrightarrow\xi)
\lesssim\|\xi\|^{2-d}(1+\|a-b\|)^{-\kappa}$, uniformly in $a,b\in A$
for sufficiently large $\|\xi\|$. The second-moment argument of
Section~\ref{sec:6.1} then applies.

For the upper bound, monotonicity, subadditivity, translation invariance and
$\operatorname{pCap}(\mathbf B_r)\lesssim r^\kappa$
\cite[Proposition~1.6, Theorem~1.8]{Asselah2025capacity} imply
$\operatorname{pCap}(A)\lesssim\sum_jr_j^\kappa$
for every cover $A\subset\bigcup_j(x_j+\mathbf B_{r_j})$ with $r_j\ge1$.
Put $n:=|A|$, $c_A:=\mathrm{Cap}_\kappa(A)$ and
$K:=\lceil\kappa^{-1}\log_2(2n)\rceil$, and let $\mu_A$ minimize the energy.
Since $c_A\le n$, we have $2^{-K\kappa}\le(2c_A)^{-1}$.
Lemma~\ref{lem:potential} and dyadic decomposition therefore give
$c_A^{-1}\le U_{\mu_A}(x)
\le2^\kappa\sum_{k=0}^K2^{-k\kappa}\mu_A(x+\mathbf B_{2^k})
+(2c_A)^{-1}$ for every $x\in A$.
Thus some $k_x\le K$ satisfies
$\mu_A(x+\mathbf B_{2^{k_x}})
\ge2^{-\kappa-1}2^{k_x\kappa}/((K+1)c_A)$.
Select these boxes greedily in decreasing order of radius, discarding
intersecting boxes. The selected boxes $Q_j=x_j+\mathbf B_{r_j}$ are
disjoint and their concentric triples cover $A$, so
$\operatorname{pCap}(A)\lesssim\sum_jr_j^\kappa
\lesssim(K+1)c_A\sum_j\mu_A(Q_j)
\lesssim c_A(1+\log n)$.

An analogue of Proposition~\ref{prop:highdim-overlap} for critical percolation
would remove the logarithmic loss through the dyadic induction of
Section~\ref{sec:all-dimensional-upper}.
\end{remark}

\phantomsection
\addcontentsline{toc}{section}{References}
\bibliographystyle{plain}
\bibliography{ref}

\begin{thebibliography}{10}

\bibitem{ADCS}
Michael Aizenman, Hugo Duminil-Copin, and Vladas Sidoravicius.
\newblock Random currents and continuity of {Ising} model's spontaneous
  magnetization.
\newblock {\em Communications in Mathematical Physics}, 334(2):719--742, 2015.

\bibitem{AizenmanNewman1984}
Michael Aizenman and Charles~M. Newman.
\newblock Tree graph inequalities and critical behavior in percolation models.
\newblock {\em Journal of Statistical Physics}, 36(1--2):107--143, 1984.

\bibitem{Asselah2025capacity}
Amine Asselah, Bruno Schapira, and Perla Sousi.
\newblock Capacity in high dimensional percolation.
\newblock {\em arXiv preprint arXiv:2509.21253}, 2025.

\bibitem{Asselah2025derivative}
Amine Asselah, Bruno Schapira, and Perla Sousi.
\newblock Derivative formula for capacities.
\newblock {\em arXiv preprint arXiv:2511.01424}, 2025.

\bibitem{BiGaoNolinQian2025}
Yijie Bi, Yifan Gao, Pierre Nolin, and Wei Qian.
\newblock Arm events in critical planar loop soups.
\newblock {\em arXiv preprint arXiv:2509.25024}, 2025.

\bibitem{bingham1989regular}
Nicholas~H. Bingham, Charles~M. Goldie, and Jef~L. Teugels.
\newblock {\em Regular Variation}, volume~27 of {\em Encyclopedia of
  Mathematics and its Applications}.
\newblock Cambridge University Press, 1989.

\bibitem{bricmont1987percolation}
Jean Bricmont, Joel~L. Lebowitz, and Christian Maes.
\newblock Percolation in strongly correlated systems: The massless {Gaussian}
  field.
\newblock {\em Journal of Statistical Physics}, 48(5--6):1249--1268, 1987.

\bibitem{CaiDing2024incipient}
Zhenhao Cai and Jian Ding.
\newblock Incipient infinite clusters and volume growth for {Gaussian} free
  fields and loop soups on metric graphs.
\newblock {\em arXiv preprint arXiv:2412.05709}, 2024.

\bibitem{cai2024high}
Zhenhao Cai and Jian Ding.
\newblock One-arm exponent of critical level-set for metric graph {Gaussian}
  free field in high dimensions.
\newblock {\em Probability Theory and Related Fields}, 191:1035--1120, 2025.

\bibitem{CCHS2025IIC}
Shirshendu Chatterjee, Pranav Chinmay, Jack Hanson, and Philippe Sosoe.
\newblock Robust construction of the incipient infinite cluster in high
  dimensional critical percolation.
\newblock {\em arXiv preprint arXiv:2502.10882}, 2025.

\bibitem{DingCai2026quasi}
Jian Ding and Zhenhao Cai.
\newblock Quasi-multiplicativity and regularity for metric graph {Gaussian}
  free fields.
\newblock {\em Communications in Mathematical Physics}, 407:256, 2026.

\bibitem{ding2020percolation}
Jian Ding and Mateo Wirth.
\newblock Percolation for level-sets of {Gaussian} free fields on metric
  graphs.
\newblock {\em The Annals of Probability}, 48(3):1411--1435, 2020.

\bibitem{drewitz2022cluster}
Alexander Drewitz, Alexis Pr{\'e}vost, and Pierre-Fran\c{c}ois Rodriguez.
\newblock Cluster capacity functionals and isomorphism theorems for {Gaussian}
  free fields.
\newblock {\em Probability Theory and Related Fields}, 183(1--2):255--313,
  2022.

\bibitem{drewitz2023critical}
Alexander Drewitz, Alexis Pr{\'e}vost, and Pierre-Fran\c{c}ois Rodriguez.
\newblock Critical exponents for a percolation model on transient graphs.
\newblock {\em Inventiones Mathematicae}, 232(1):229--299, 2023.

\bibitem{drewitz2023arm}
Alexander Drewitz, Alexis Pr{\'e}vost, and Pierre-Fran\c{c}ois Rodriguez.
\newblock Arm exponent for the {Gaussian} free field on metric graphs in
  intermediate dimensions.
\newblock {\em The Annals of Probability}, 54(2):644--668, 2026.

\bibitem{DCST17}
Hugo Duminil-Copin, Vladas Sidoravicius, and Vincent Tassion.
\newblock Continuity of the phase transition for planar random-cluster and
  {Potts} models with {$1\leq q\leq4$}.
\newblock {\em Communications in Mathematical Physics}, 349(1):47--107, 2017.

\bibitem{feng2024intermediate}
Zhou Feng.
\newblock Intermediate dimensions under self-affine codings.
\newblock {\em Mathematische Zeitschrift}, 307(1):21, 2024.

\bibitem{gao2026criticalonearmprobabilitiesmetricgraph}
Yifan Gao.
\newblock Critical one-arm probabilities for metric-graph loop soups in
  dimensions {$d\geq3$}.
\newblock {\em arXiv preprint arXiv:2611.06298}, 2026.

\bibitem{Hillairet2026IIC}
Malo Hillairet.
\newblock Short, quantitative construction of the {IIC} in planar percolation.
\newblock {\em arXiv preprint arXiv:2509.18852}, 2025.

\bibitem{hopf1963inequality}
Eberhard Hopf.
\newblock An inequality for positive linear integral operators.
\newblock {\em Journal of Mathematics and Mechanics}, 12(5):683--692, 1963.

\bibitem{LawlerLimic2010}
Gregory~F. Lawler and Vlada Limic.
\newblock {\em Random Walk: A Modern Introduction}, volume 123 of {\em
  Cambridge Studies in Advanced Mathematics}.
\newblock Cambridge University Press, 2010.

\bibitem{lupu2016loop}
Titus Lupu.
\newblock From loop clusters and random interlacements to the free field.
\newblock {\em The Annals of Probability}, 44(3):2117--2146, 2016.

\bibitem{lupu2018random}
Titus Lupu and Wendelin Werner.
\newblock The random pseudo-metric on a graph defined via the zero-set of the
  {Gaussian} free field on its metric graph.
\newblock {\em Probability Theory and Related Fields}, 171(3--4):775--818,
  2018.

\bibitem{morters2010brownian}
Peter M{\"o}rters and Yuval Peres.
\newblock {\em Brownian Motion}, volume~30 of {\em Cambridge Series in
  Statistical and Probabilistic Mathematics}.
\newblock Cambridge University Press, 2010.

\bibitem{nourdin2019berry}
Ivan Nourdin, Giovanni Peccati, and Xiaochuan Yang.
\newblock {Berry--Esseen} bounds in the {Breuer--Major CLT} and {Gebelein}'s
  inequality.
\newblock {\em Electronic Communications in Probability}, 24(34):1--12, 2019.

\bibitem{PanisIIC}
Romain Panis.
\newblock The incipient infinite cluster of the {FK--Ising} model in dimensions
  {$d\geq 3$} and the susceptibility of the high-dimensional {Ising} model.
\newblock {\em Probability Theory and Related Fields}, 194:2055--2097, 2026.

\bibitem{pemantle1995galton}
Robin Pemantle and Yuval Peres.
\newblock {Galton--Watson} trees with the same mean have the same polar sets.
\newblock {\em The Annals of Probability}, 23(3):1102--1124, 1995.

\bibitem{schapira2026highdimensionalcriticalpercolationcritical}
Bruno Schapira.
\newblock High-dimensional critical percolation and critical branching random
  walks are intersection equivalent.
\newblock {\em arXiv preprint arXiv:2610.37133}, 2026.

\bibitem{sznitman2010vacant}
Alain-Sol Sznitman.
\newblock Vacant set of random interlacements and percolation.
\newblock {\em Annals of Mathematics}, 171(3):2039--2087, 2010.

\bibitem{random}
Michael Taylor.
\newblock Random fields: Stationarity, ergodicity, and spectral behavior.
\newblock Online notes,
  \url{https://mtaylor.web.unc.edu/wp-content/uploads/sites/16915/2018/04/rndfcn.pdf}.

\bibitem{vanDenBerg1996Poisson}
J.~van~den Berg.
\newblock A note on disjoint-occurrence inequalities for marked {Poisson} point
  processes.
\newblock {\em Journal of Applied Probability}, 33(2):420--426, 1996.

\bibitem{vanDenBergKesten1985}
J.~van~den Berg and H.~Kesten.
\newblock Inequalities with applications to percolation and reliability.
\newblock {\em Journal of Applied Probability}, 22(3):556--569, 1985.

\bibitem{Werner2025switching}
Wendelin Werner.
\newblock A switching identity for cable-graph loop soups and {Gaussian} free
  fields.
\newblock {\em arXiv preprint arXiv:2502.06754}, 2025.

\bibitem{zhu2016critical}
Qingsan Zhu.
\newblock On the critical branching random walk {I}: Branching capacity and
  visiting probability.
\newblock {\em arXiv preprint arXiv:1611.10324}, 2016.

\end{thebibliography}

\end{document}